\documentclass[11pt,a4paper]{article}
\usepackage[T1]{fontenc}
\usepackage{lmodern,amsmath,amssymb,amsthm,mathtools}
\usepackage[a4paper,top=25mm,bottom=25mm,left=28mm,right=28mm,headheight=14pt,headsep=7mm]{geometry}
\usepackage{microtype,booktabs,array,enumitem,fancyhdr}
\usepackage[dvipsnames]{xcolor}
\usepackage[bookmarksnumbered,bookmarksdepth=2,colorlinks=true,linkcolor=MidnightBlue,citecolor=MidnightBlue,urlcolor=MidnightBlue]{hyperref}
\hypersetup{
 pdftitle={Global classical solutions and uniform boundedness for the two-species SKT system},
 pdfauthor={Xueli Bai; Hongjun Guo; Maolin Zhou},
 pdfsubject={Global classical solvability and uniform density bounds for the SKT system},
 pdfkeywords={SKT system, cross-diffusion, global classical solutions, uniform boundedness, entropy estimates}
}
\newtheorem{theorem}{Theorem}[section]
\newtheorem{lemma}[theorem]{Lemma}
\newtheorem{proposition}[theorem]{Proposition}
\numberwithin{equation}{section}
\newcommand{\R}{\mathbb R}
\newcommand{\eps}{\varepsilon}
\newcommand{\dv}{\operatorname{div}}
\newcommand{\sy}{\operatorname{sym}}
\newcommand{\av}[2]{\langle #1\rangle_{#2}}
\newcommand{\nav}[3]{\|#1\|_{#2,#3}}
\newcommand{\secname}[1]{Section~\ref{#1}}
\newcommand{\appname}[1]{Appendix~\ref{#1}}
\newcommand{\dd}{\,\mathrm d}
\newcommand{\Nres}{\mathcal R_{\lambda_{\rm R}}}
\DeclareMathOperator{\tr}{tr}
\makeatletter
\renewcommand*\l@section[2]{\addpenalty{-250}\vskip 3.3pt
  \begingroup\bfseries\@dottedtocline{1}{0em}{2em}{#1}{#2}\endgroup}
\renewcommand*\l@subsection{\@dottedtocline{2}{2em}{3.2em}}
\makeatother
\setlist[enumerate]{leftmargin=*,topsep=4pt,itemsep=3pt}
\title{Global classical solutions and uniform boundedness\\
for the two-species SKT system}
\author{Xueli Bai$^{1}$\qquad Hongjun Guo$^{2}$\qquad Maolin Zhou$^{3}$}
\date{}
\begin{document}
\maketitle
\thispagestyle{plain}
\vspace{-1.8em}
\begin{center}
\small
$^1$School of Mathematics and Statistics,\\
Northwestern Polytechnical University, Xi'an, China\\[4pt]
$^2$School of Mathematical Sciences, Tongji University, Shanghai, China\\[4pt]
$^3$Chern Institute of Mathematics, Nankai University, Tianjin, China
\end{center}

\begin{abstract}
We consider the two-species Shigesada--Kawasaki--Teramoto system on a smooth
bounded domain in an arbitrary finite spatial dimension, with positive linear
diffusion, nonnegative self- and cross-diffusion coefficients, and competitive
Lotka--Volterra reactions with strictly positive intraspecific damping.
For smooth compatible nonnegative initial data, we prove global existence and
uniqueness of classical solutions and obtain bounds for both densities that are
uniform in time. The nonlinear diffusion coefficients may vanish.
The proof combines entropy estimates and characteristic comparison functions
with a first-maximum rescaling argument. In pure cross-diffusion, the density
difference and the sum of the pressures are controlled on different time
scales. A common scalar pressure limit and oscillation decay exclude unbounded
density peaks. A supporting-line construction in the state plane yields
regularity near every finite terminal time and permits classical continuation.
\end{abstract}



\clearpage
{\fontsize{9.5}{11.05}\selectfont\tableofcontents\par}
\clearpage

\section{Introduction and main result}\label{s:main}

The Shigesada--Kawasaki--Teramoto system \cite{SKT} describes two interacting
populations whose diffusion rates depend on both densities. Its cross-diffusion
terms couple the equations through their highest-order derivatives.
We establish global classical solvability and time-uniform density bounds in
every finite spatial dimension for the coefficients specified below, including
vanishing self-diffusion and vanishing cross-diffusion.

\subsection{The equations and the assumptions}
Let $\Omega\subset\R^n$ be a smooth bounded domain, where $n\ge1$ is a fixed integer.
The original densities are $u_1(x,t)$ and $u_2(x,t)$, for $x\in\bar\Omega$ and $t\ge0$.
For $i=1,2$, define the diffusion pressure and the reaction term by
\begin{align}
 P_i^{\rm orig}(u_1,u_2)&=u_i(d_i+a_{i1}u_1+a_{i2}u_2),\nonumber\\
 f_i^{\rm orig}(u_1,u_2)&=u_i(r_i-b_{i1}u_1-b_{i2}u_2).\label{e:data}
\end{align}
All coefficients are constants. Throughout the paper we assume
\begin{equation}
 d_1,d_2>0,\qquad a_{ij}\ge0,\qquad r_i\in\R,\qquad
 b_{11},b_{22}>0,\qquad b_{12},b_{21}\ge0.\label{e:range}
\end{equation}
The coefficients $a_{ii}$ describe self-diffusion, whereas $a_{ij}$ with $i\ne j$
describe cross-diffusion. The coefficients $b_{ii}$ describe competition within each species.
Thus $a_{ii}=0$ is allowed, but $b_{ii}=0$ is not included in the assumptions.

The Shigesada--Kawasaki--Teramoto system \cite{SKT} is
\begin{equation}
 \begin{cases}
 (u_i)_t=\Delta P_i^{\rm orig}(u_1,u_2)+f_i^{\rm orig}(u_1,u_2),
       &x\in\Omega,\ t>0,\\
 \partial_\nu P_i^{\rm orig}(u_1,u_2)=0,
       &x\in\partial\Omega,\ t>0,\\
 u_i(x,0)=u_{i,0}(x),&x\in\bar\Omega,
 \end{cases}\qquad i=1,2.\label{e:pde}
\end{equation}
Here $\Delta$ acts on the whole pressure, including the product $u_1u_2$, and
$\nu$ is the outward unit normal. The initial functions $u_{i,0}$ are smooth and
nonnegative, and satisfy $\partial_\nu P_i^{\rm orig}(u_{1,0},u_{2,0})=0$.
If the domain has more than one connected component, the argument is applied to each component.

\subsection{Previous results}
The local theory of normally parabolic systems provides a starting point for
the Cauchy problem and continuation criteria \cite{Amann}. Global solvability
requires additional estimates: the diffusion matrix is generally nonsymmetric,
and the cross-diffusion terms prevent a direct componentwise application of
the scalar maximum principle. Existing results exploit several different
features of the system, including triangular structure, entropy dissipation,
equal linear diffusion rates, or smallness assumptions.

Early global results in two-dimensional domains were obtained by Yagi
\cite{Yagi1993} under restrictions on the diffusion coefficients.
Lou, Ni and Wu \cite{LNW1998} proved global classical solvability in two
dimensions for the triangular system, in which one cross-diffusion coefficient
vanishes. Hoang, Nguyen and Phan \cite{HNP} subsequently treated arbitrary
dimensions when the equation containing cross-diffusion also has positive
self-diffusion: in the notation of \eqref{e:data}, their assumptions include
$a_{21}=0$ and $a_{11}>0$, after a possible interchange of the species.
Their argument uses gradient estimates for a scalar equation to control the
coupling. For the fully coupled system without self-diffusion, Lou and Winkler
\cite{LouWinkler2015} proved global classical solvability and time-uniform
boundedness on smooth bounded convex domains in dimensions $n\le3$, assuming
$d_1=d_2$.

The triangular case without self-diffusion has also seen recent progress.
Bouton, Desvillettes and Dietert \cite{BDD2025} construct global strong
solutions on smooth bounded domains in dimensions up to four for competitive
Lotka--Volterra reactions with positive competition coefficients. Here we use
Theorem~1 of version~2 of their preprint. Their model has pressures
$(d_1+a_{12}u_2)u_1$ and $d_2u_2$, so the result does not require positive
self-diffusion. Bertolino \cite{Bertolino2026} develops refined blow-up criteria
for triangular systems on the flat torus and applies them to obtain global
strong solutions for two species with logistic-type reactions in dimensions
$n\le2$. For generalized SKT systems, Le \cite{Le2022} obtains strong-solution
results under coercivity and further structural hypotheses on the diffusion
and reaction terms. Such coercivity assumptions are distinct from the normal
parabolicity used in the local theory.

A complementary approach constructs global solutions with weaker regularity.
Chen and J\"ungel \cite{ChenJungel2004} use an entropy structure to obtain
global weak solutions of the two-species population model in dimensions up to
three, under their coefficient assumptions. Their later work
\cite{ChenJungel2006} treats weak solutions without
self-diffusion, using discrete entropy estimates and weak compactness.
The general entropy framework of J\"ungel \cite{Jungel2015} identifies conditions
under which entropy variables yield existence and, for suitable bounded state
domains, bounded weak solutions. The latter boundedness conclusion is not
automatic for the usual SKT state space $[0,\infty)^2$.
Desvillettes, Lepoutre, Moussa and Trescases \cite{DLMT2015} combine entropy
and duality estimates to construct weak or very weak solutions for nonlinear cross-diffusion
pressures. Chen, Daus and J\"ungel \cite{CDJ2018} extend the population-system
existence theory to multiple species under detailed-balance or weak
cross-diffusion conditions. More recently, Chen, Liu, Lou and Wang
\cite{CLLW2024} obtain weak solutions under a translation condition on the
diffusion coefficients that includes detailed balance as a special case.
These weak-solution results and the classical-solution results above address
different regularity questions.

Recent work also clarifies perturbative existence and stability.
Desvillettes and Moussa \cite{DesvillettesMoussa2025} obtain global bounded
solutions for sufficiently small data in suitable norms on the flat torus
in arbitrary dimension, for a class of polynomial cross-diffusion systems
without reaction terms. Bansaye, Moussa and Mu\~noz-Hern\'andez
\cite{BMH2025} develop duality estimates for conservative pure cross-diffusion
systems, proving stability and conditional uniqueness of bounded solutions
under a smallness condition, together with a random-walk approximation.
Neither setting is identical to the arbitrary-data Neumann problem with
competition considered here.

Table~\ref{tab:literature} records representative settings and conclusions.
It distinguishes global existence from time-uniform boundedness and keeps
the boundary conditions and reaction assumptions visible.
\begin{table}[htbp]
\centering\small
\renewcommand{\arraystretch}{1.16}
\begin{tabular}{@{}>{\raggedright\arraybackslash}p{.23\linewidth}
                   >{\raggedright\arraybackslash}p{.43\linewidth}
                   >{\raggedright\arraybackslash}p{.27\linewidth}@{}}
\toprule
Reference & Setting & Conclusion\\
\midrule
Yagi \cite{Yagi1993} & Two dimensions; restrictions on diffusion coefficients. & Global regular solutions.\\[3pt]
Lou--Ni--Wu \cite{LNW1998} & Two dimensions; triangular diffusion. & Global classical solutions.\\[3pt]
Hoang--Nguyen--Phan \cite{HNP} & Arbitrary dimension; $a_{21}=0$, $a_{11}>0$. & Global smooth solutions.\\[3pt]
Lou--Winkler \cite{LouWinkler2015} & $n\le3$; convex domain; pure cross-diffusion; $d_1=d_2$. & Global classical solutions and uniform bounds.\\[3pt]
Entropy methods \cite{ChenJungel2004,ChenJungel2006,DLMT2015,CDJ2018,CLLW2024} & The respective dimensional, entropy and diffusion hypotheses. & Global weak or very weak solutions.\\[3pt]
Bouton--Desvillettes--Dietert \cite{BDD2025} & $n\le4$; triangular system without self-diffusion; competitive reactions. & Global strong solutions.\\[3pt]
Desvillettes--Moussa \cite{DesvillettesMoussa2025} & Arbitrary dimension; small data; periodic domain; no reaction. & Global bounded solutions.\\
\bottomrule
\end{tabular}
\caption{Selected existence and boundedness results for the SKT system and
related cross-diffusion systems. The assumptions differ between rows.}
\label{tab:literature}
\end{table}

The result below concerns the full two-species system \eqref{e:pde} with
arbitrary nonnegative nonlinear diffusion coefficients satisfying
\eqref{e:range}. It allows arbitrary smooth compatible nonnegative data,
unequal linear diffusion rates, and smooth bounded domains without convexity.
The bounds are uniform in time, while higher regularity is established near
each proposed finite endpoint in order to continue the classical solution.

\subsection{Main result}
By a classical solution we mean a solution with continuous second spatial derivatives and
a continuous first time derivative for $t>0$, satisfying the equations and boundary conditions
pointwise and converging continuously to its initial values. Let $T_{\max}$ be its maximal
classical existence time. We write
$\|u_i(\cdot,t)\|_\infty=\max_{x\in\bar\Omega}|u_i(x,t)|$.

\begin{theorem}\label{t:main}
Under \eqref{e:range}, for every integer $n\ge1$ and every initial pair specified above,
the nonnegative classical solution of \eqref{e:pde} is unique and satisfies
\[
 T_{\max}=\infty,\qquad
 \sup_{t\ge0}\bigl(\|u_1(\cdot,t)\|_\infty+
                         \|u_2(\cdot,t)\|_\infty\bigr)\le C<\infty.
\]
The constant $C$ may depend on $n$, $\Omega$, all fixed coefficients, and the initial data.
It is independent of time.
\end{theorem}

The assertion concerns the two densities in $L^\infty$.
It allows arbitrary nonnegative self-diffusion and cross-diffusion coefficients and arbitrary
sizes of the initial data. It does not assert that the same constant works for every choice
of coefficients or for every dimension. Higher derivatives will be estimated near each fixed
finite time in order to continue the classical solution.

The positive within-species competition is needed for a general time-uniform conclusion.
For example, take spatially constant initial values $u_{1,0}=u_{2,0}=1$ and choose
$b_{11}=0$, $r_1=2$, and $r_2=b_{12}=b_{21}=b_{22}=1$.
Then $u_2'=u_2(1-u_1-u_2)\le u_2(1-u_2)$, so $u_2\le1$.
Consequently $u_1'=(2-u_2)u_1\ge u_1$ and $u_1(t)\ge e^t$.
Both densities nevertheless exist at every finite time, since $u_1'\le2u_1$.

\subsection{Structure of the proof}
We first bound the densities on the whole interval of classical existence.
We then show that this bound excludes a finite maximal time.

Suppose both cross-diffusion coefficients are positive. In the fixed units
of \secname{s:pre} the quadratic pressures are $\alpha u^2+uv$ and
$uv+\gamma v^2$, where $\alpha=a_{11}/a_{21}$ and $\gamma=a_{22}/a_{12}$.
At the first time $u+v$ reaches a large level $M$, put
$U=u/M$, $V=v/M$ and $S=U+V$. Unless an invariant region already bounds the densities, we
show that, after a possible interchange of the species,
\[
 V=kU+o(1)\quad\text{uniformly up to this time}.
\]
Here $o(1)$ tends to zero as $M\to\infty$, and $k$ is fixed by the coefficients. When $k=0$ the second density
disappears in this scaling. When $k>0$ the two densities occur in a fixed
proportion. In both cases the sum of the normalized pressures is
$a_0 S^2+o(1)$ with $a_0=(\alpha+k)/(1+k)>0$.

\begin{center}
\small
\renewcommand{\arraystretch}{1.18}
\begin{tabular}{@{}p{.31\linewidth}p{.50\linewidth}r@{}}
\toprule
Coefficients & Estimate used & Section\\
\midrule
$a_{12}a_{21}=0$ & A scalar estimate bounds both densities. & \ref{s:tri}\\
\midrule
$\alpha,\gamma\ge1$ & An invariant region bounds both densities. & \ref{ss:invariant}\\
$\alpha=\gamma=0$ & The difference $U-V$ tends to zero. & \ref{s:pureslow}--\ref{s:purepoint}\\
$\alpha+\gamma>0$, $\gamma<1$ &
Compare $V$ with $kU$, $k=(1-\alpha)_+/(1-\gamma)$. & \ref{s:moment}--\ref{s:negative}\\
\bottomrule
\end{tabular}
\end{center}
The last three rows assume $a_{12}a_{21}>0$. If both $\alpha$ and $\gamma$
are below one in the last row, we use the comparison in both orders.

In \secname{s:positivepeak} the equation for $S$ has a scalar limit.
Constancy of this limit controls the mean oscillation of the pressure.
A local estimate then controls its value at the first maximum, contradicting
the mass bound. The scalar estimates are proved in Appendices~\ref{ap:tools}
and~\ref{ap:ancient}. Finally, \secname{s:restart} proves classical continuation
for all positive cross coefficients.

\section{Notation, local solutions, and estimates used throughout}\label{s:pre}

This section fixes the notation and establishes the estimates used for every parameter
range. The change of density units below is made only once. The later division by a large
level $M$ is a separate operation.

\subsection{Conventions and a fixed change of density units}
The letters $x,t$ denote physical position and time. Differentiation in the two density
variables is denoted by $D$, whereas $\nabla$ and $\Delta$ denote spatial derivatives.
For a scalar function of the densities, $Dh$ is a row vector and $D^2h$ is its Hessian.
For a real matrix $\mathsf C$, write
$\sy\mathsf C=(\mathsf C+\mathsf C^{\mathsf T})/2$.
The matrix $I_2$ is the two-by-two identity. Set
\[
 d_{\min}=\min(d_1,d_2),\qquad d_{\max}=\max(d_1,d_2),\qquad
 \delta_d=d_1-d_2.
\]
Constants $C,c>0$ in inequalities may change from one occurrence to the next.
A subscript records a dependence that must be tracked. The notation $f\asymp g$ means
$cg\le f\le Cg$ for fixed positive constants. For symmetric matrices these
inequalities refer to quadratic forms. Along a sequence, $o(1)$ denotes a
quantity tending to zero. We also fix the continuous entropy function
\[
 \ell(z)=z\log z-z\quad(z>0),\qquad \ell(0)=0.
\]

Define the positive unit factors by
\[
 (\kappa_1,\kappa_2)=
 \begin{cases}
 (a_{21},a_{12}),&a_{12}a_{21}>0,\\
 (1,1),&a_{12}a_{21}=0,
 \end{cases}
 \qquad
 X=(u,v)^{\mathsf T}=(\kappa_1u_1,\kappa_2u_2)^{\mathsf T}.
\]
Thus $u,v$ are the densities in the new, fixed units. Set
$P=(P_1,P_2)^{\mathsf T}$ and $f=(f_1,f_2)^{\mathsf T}$, where
\begin{equation}
 \begin{aligned}
 P_i(X)&=\kappa_iP_i^{\rm orig}(u/\kappa_1,v/\kappa_2),
 &\widehat b_{ij}&=b_{ij}/\kappa_j,\\
 f_i(X)&=\kappa_if_i^{\rm orig}(u/\kappa_1,v/\kappa_2)
 =X_i(r_i-\widehat b_{i1}u-\widehat b_{i2}v).
 \end{aligned}\label{e:units}
\end{equation}
The equations become $X_t=\Delta P(X)+f(X)$ and $\partial_\nu P(X)=0$.
In every parameter range, define
\[
 A(X)=DP(X),\qquad D_{\rm lin}=\operatorname{diag}(d_1,d_2),\qquad
 P_0(X)=P(X)-D_{\rm lin}X.
\]
The vector $P_0$ is the quadratic part of the pressure. Its entries are homogeneous
quadratic polynomials, so $P_0(X-\bar X)$ is meaningful even when a component of
$X-\bar X$ is negative.

When $a_{12}a_{21}>0$, the change of units gives
\begin{equation}
 \begin{aligned}
 P_1&=d_1u+\alpha u^2+uv,&P_2&=d_2v+uv+\gamma v^2,\\
 \alpha&=a_{11}/a_{21},&\gamma&=a_{22}/a_{12}.
 \end{aligned}\label{e:normalized}
\end{equation}
This choice makes the mixed quadratic pressure disappear when the equations are
subtracted. The coefficients $\alpha,\gamma$ remain arbitrary nonnegative numbers.

\subsection{Positivity of the diffusion eigenvalues}
For the pressures in \eqref{e:normalized},
\begin{align}
 A(X)&=\begin{pmatrix}d_1+2\alpha u+v&u\\v&d_2+u+2\gamma v\end{pmatrix},\nonumber\\
 \det A&=d_1d_2+d_1(u+2\gamma v)+d_2(2\alpha u+v)
          +2\alpha u^2+4\alpha\gamma uv+2\gamma v^2.\label{e:A}
\end{align}
For $u,v\ge0$, the trace and determinant are positive and the discriminant is
$(A_{11}-A_{22})^2+4uv\ge0$. Both eigenvalues are therefore real and strictly positive.
If a cross coefficient is zero, the matrix is triangular and its positive diagonal
entries give the same conclusion.

On each compact set of nonnegative states the eigenvalues have a common positive lower
bound. Their real parts stay positive on a small open neighborhood of that set. This is
the normal parabolicity needed for local existence, including initial states on an axis.
Invertibility of $A$ gives
\[
 \partial_\nu P=A(X)\partial_\nu X=0
 \quad\Longleftrightarrow\quad \partial_\nu X=0.
\]

We also record an eigenvalue comparison. Let $\mathsf C$ be a real two-by-two matrix
with nonnegative off-diagonal entries, with eigenvalues
$\lambda_-(\mathsf C)\le\lambda_+(\mathsf C)$. They are
\[
 \lambda_\pm(\mathsf C)=\frac12\left(
 \mathsf C_{11}+\mathsf C_{22}
 \pm\sqrt{(\mathsf C_{11}-\mathsf C_{22})^2+4\mathsf C_{12}\mathsf C_{21}}\right).
\]
If $\mathsf C_{12}\mathsf C_{21}>0$, differentiation shows that each eigenvalue is
nondecreasing in either diagonal entry. If the product is zero, the same statement
follows by taking the minimum and maximum of the diagonal entries. Adding a scalar
multiple of $I_2$ shifts both eigenvalues by that scalar. Hence, for every
$\delta_{\rm lin}\ge0$,
\begin{equation}
 \lambda_\pm(\mathsf C)+\delta_{\rm lin}d_{\min}
 \le\lambda_\pm(\mathsf C+\delta_{\rm lin}D_{\rm lin})
 \le\lambda_\pm(\mathsf C)+\delta_{\rm lin}d_{\max}.\label{e:eigenorder}
\end{equation}
For $\mathsf C=DP_0(X)$, the trace and determinant are nonnegative on the quadrant,
so its smaller eigenvalue is nonnegative. Thus the linear diffusion supplies a positive
lower bound even where the quadratic diffusion has a zero eigenvalue.

\subsection{Local existence and uniqueness}
We use the local theory of normally parabolic systems with homogeneous
Neumann conditions \cite{Amann}. We check the boundary condition and the
regularity at time zero, since uniqueness is asserted for solutions that
are only assumed to converge continuously to the initial values.

For the phase space, choose $p_{\rm loc}>n$ and $n/p_{\rm loc}<s_{\rm loc}<1$. Then
$n/p_{\rm loc}<s_{\rm loc}<(1+1/p_{\rm loc})\wedge(2-n/p_{\rm loc})$,
as in \cite[Theorem 14.4]{Amann}.
Let $\mathcal D_{\rm st}$ be the open state domain of normal ellipticity containing the
nonnegative quadrant. With Neumann data this regularity has phase space
$W_{p_{\rm loc}}^{s_{\rm loc}}(\Omega;\mathbb R^2)$ with values in
$\mathcal D_{\rm st}$, without a boundary-trace
constraint. The reaction is independent of the gradient and the boundary
datum is zero. The coefficients and boundary are smooth. Thus
\cite[Theorem~14.6 and Corollary~14.7]{Amann} give smoothness on each
compact time interval in $(0,T_{\max})$ up to the spatial boundary.

\paragraph{The boundary condition for a frozen matrix.}
Fix $A$ with eigenvalues of positive real part and define
\[
 \mathsf B_{\rm loc}=\int_0^\infty
       e^{-\rho A^{\mathsf T}}e^{-\rho A}\dd\rho.
\]
This matrix is positive definite. Integration of the derivative of its integrand gives
$A^{\mathsf T}\mathsf B_{\rm loc}+\mathsf B_{\rm loc}A=I_2$.
For a tangential frequency $\xi\in\R^{n-1}$, let $\psi_{\rm bd}(y)$ be a decaying
mode on $y\ge0$ satisfying
\[
 \lambda_{\rm sp}\psi_{\rm bd}
   =A(\psi_{\rm bd}''-|\xi|^2\psi_{\rm bd}),\qquad
 \psi_{\rm bd}'(0)=0,
\]
where $\operatorname{Re}\lambda_{\rm sp}\ge0$.
Multiply by $\psi_{\rm bd}^*\mathsf B_{\rm loc}$, integrate, and take real parts.
There is no boundary term, and
\[
 (\operatorname{Re}\lambda_{\rm sp})
   \int_0^\infty\psi_{\rm bd}^*\mathsf B_{\rm loc}\psi_{\rm bd}\dd y
 +\frac12\int_0^\infty
    (|\psi_{\rm bd}'|^2+|\xi|^2|\psi_{\rm bd}|^2)\dd y=0.
\]
It follows that $\psi_{\rm bd}'=0$, so decay gives $\psi_{\rm bd}=0$.
This verifies the complementing boundary condition, including repeated eigenvalues.

\paragraph{Regularity at time zero.}
Write $X^0=X(\cdot,0)$ and $A^0=A(X^0)$. We give the short argument
that the solution has bounded gradient near time zero. Put
$\mathcal N(Y)=f(Y)+\sum_iD^2P_0[\partial_iY,\partial_iY]$.
For $X=X^0+Z$ the equation becomes
\[
 (\partial_t-A^0\Delta)Z
 =A(X)\Delta X^0+[A(X)-A^0]\Delta Z+\mathcal N(X).
\]
The initial and Neumann data for $Z$ are zero. For $0<\beta<1$, the
linear parabolic Schauder estimate \cite{LSU} bounds the solution
operator from $C^{\beta,\beta/2}$ to $C^{2+\beta,1+\beta/2}$ uniformly
on $[0,t_0]$, $t_0\le1$. Indeed, the boundary condition was checked
above, and one can extend the forcing constantly after $t_0$ on a fixed
interval. For $Z(\cdot,0)=0$, interpolation gives
\[
 \|(Z,\nabla Z)\|_{C^{\beta,\beta/2}}
 \le Ct_0^\delta\|Z\|_{C^{2+\beta,1+\beta/2}}
 \qquad(\delta>0).
\]
Here both functions on the left vanish initially, and their higher
H\"older norms are bounded by the norm on the right. On a fixed ball
of radius $R$ the right side of the equation is therefore Lipschitz in
$Z$ with constant $C_Rt_0^\delta$. In particular the coefficient of
$\Delta Z$ is small in $C^{\beta,\beta/2}$. Choose $R$ greater than twice
the norm of the linear solution for the forcing at $Z=0$, then take
$t_0$ small. The resulting contraction gives a solution with bounded
gradient. It belongs to the local phase space and hence agrees with the
solution above.

\paragraph{Uniqueness when only the initial values converge continuously.}
Let $X$ be the solution just constructed, let $\widetilde X$ be another classical
solution with the same data, and set $\delta X=\widetilde X-X$.
Choose the preceding matrix at $A=A(X(x,0))$ and call it $\mathsf B_{\rm loc}(x)$.
It is smooth in $x$. To check this, the linear map
$\mathsf H\mapsto A^{\mathsf T}\mathsf H+\mathsf H A$ has trivial kernel. Indeed, if its value is
zero, then $e^{-\rho A^{\mathsf T}}\mathsf H e^{-\rho A}$ is independent of $\rho$
and tends to zero, so $\mathsf H=0$. The map is therefore invertible and its inverse depends smoothly on $A$.

Both $\mathsf B_{\rm loc}$ and its inverse are bounded. Uniform convergence to the
initial values therefore implies
\[
 \sy\bigl(\mathsf B_{\rm loc}(x)A(\widetilde X(x,t))\bigr)\ge I_2/4
\]
for small positive $t$. The flux difference is
\[
 A(\widetilde X)\nabla\delta X
       +[A(\widetilde X)-A(X)]\nabla X.
\]
Test the difference equation by $\mathsf B_{\rm loc}(x)\delta X$ on an interval
starting at $t_1>0$. The first flux gives at least
$\tfrac14\int_\Omega|\nabla\delta X|^2$.
The derivatives of $\mathsf B_{\rm loc}$, the second flux, and the reactions contribute
at most $C\int_\Omega(|\delta X||\nabla\delta X|+|\delta X|^2)$.
Only the bounded gradient of $X$ and the Lipschitz dependence of $A,f$ on the state
are used here. Young's inequality yields
\[
 \frac{\mathrm d}{\mathrm dt}
    \int_\Omega(\delta X)^{\mathsf T}\mathsf B_{\rm loc}\delta X
 \le C\int_\Omega(\delta X)^{\mathsf T}\mathsf B_{\rm loc}\delta X.
\]
Integrate and let $t_1\downarrow0$. The starting difference tends uniformly to zero,
so Gronwall's inequality gives equality near time zero. Restarting at a common positive
time gives uniqueness on the whole common existence interval.

\subsection{Nonnegativity and the mass estimate}
Return temporarily to the original units. The local problem is posed on an open
neighborhood of the compact initial state range. Normal parabolicity persists on
such a neighborhood by continuity, before nonnegativity is proved.
Fix $0<T<T_{\max}$. The solution and its first spatial derivatives are bounded on
$\bar\Omega\times[0,T]$ by local theory for smooth compatible data near
time zero and by classical regularity away from zero. Put
\[
 \begin{aligned}
 \mathfrak a_i&=d_i+\sum_{j=1}^2a_{ij}u_j,&
 \mathfrak c_i&=r_i-\sum_{j=1}^2b_{ij}u_j,\\
 \mathfrak d_i&=d_i+2a_{ii}u_i+\sum_{j\ne i}a_{ij}u_j,&
 \boldsymbol{\mathfrak b}_i&=\sum_{j\ne i}a_{ij}\nabla u_j.
 \end{aligned}
\]
Then $P_i^{\rm orig}=u_i\mathfrak a_i$, $f_i^{\rm orig}=u_i\mathfrak c_i$, and
\[
 \nabla P_i^{\rm orig}
       =\mathfrak d_i\nabla u_i+u_i\boldsymbol{\mathfrak b}_i.
\]
In particular, the self-diffusion gradient is included in the principal coefficient
$\mathfrak d_i$.

Choose $\delta_{\rm neg}>0$ so small that
\[
 \left(2a_{ii}+\sum_{j\ne i}a_{ij}\right)\delta_{\rm neg}
          \le d_i/2\qquad(i=1,2).
\]
Stop at the first time $t_{\rm neg}\le T$ at which some density reaches
$-\delta_{\rm neg}$, setting $t_{\rm neg}=T$ if there is no such time.
Uniform continuity and the nonnegative initial data give $t_{\rm neg}>0$.
Up to this time, $u_i\ge-\delta_{\rm neg}$, so $\mathfrak d_i\ge d_i/2$ and
$|\boldsymbol{\mathfrak b}_i|+|\mathfrak c_i|\le C_T$.
Set $w_i=(-u_i)_+$. On an interval beginning at $t_1>0$, test the $i$th equation
by $-w_i$. The negative-part chain rule and the zero pressure flux give
\[
 \frac12\frac{\mathrm d}{\mathrm dt}\int_\Omega w_i^2
       +\int_\Omega\mathfrak d_i|\nabla w_i|^2
 =-\int_\Omega w_i\boldsymbol{\mathfrak b}_i\cdot\nabla w_i
       +\int_\Omega\mathfrak c_iw_i^2.
\]
The test is justified by Lipschitz truncation, or by smooth convex approximations
to the squared negative part. Young's inequality yields
\[
 \frac12\frac{\mathrm d}{\mathrm dt}\int_\Omega w_i^2
       +\frac{d_i}{4}\int_\Omega|\nabla w_i|^2
       \le C_T\int_\Omega w_i^2.
\]
The constant is independent of $t_1$. Gronwall's inequality and
$\|w_i(t_1)\|_2\to0$ as $t_1\downarrow0$ show that $w_i=0$ up to $t_{\rm neg}$.
No density can therefore reach $-\delta_{\rm neg}$. The estimate applies up to $T$,
and $u_1,u_2\ge0$ there. Since $T<T_{\max}$ was arbitrary, nonnegativity holds
throughout the classical interval. This argument uses no second-derivative bound
at time zero.

Now $\mathfrak a_i\ge d_i$. On any compact positive-time slab the scalar expansion
\[
 (u_i)_t=\mathfrak a_i\Delta u_i
       +2\nabla\mathfrak a_i\cdot\nabla u_i
       +(\Delta\mathfrak a_i+\mathfrak c_i)u_i
\]
has bounded coefficients and is uniformly parabolic. Invertibility of the pressure
Jacobian on the nonnegative quadrant also gives $\partial_\nu u_i=0$.
For any prescribed $0<t<T_{\max}$, an initially present species has, by continuity, a positive
value somewhere at a time $s\in(0,t)$. On the connected component under consideration,
the strong minimum principle and the boundary point lemma on $[s,t]$ therefore give
$u_i(\cdot,t)>0$ on $\bar\Omega$.

An absent species remains absent by uniqueness. For the remaining scalar density,
comparison gives
\[
 \|u_i(\cdot,t)\|_\infty
 \le\max\{\|u_{i,0}\|_\infty,(r_i)_+/b_{ii}\},
\]
where $z_+=\max(z,0)$. Its bounded pressure equation is uniformly parabolic and can be
continued by scalar regularity, as in \secname{s:tri}. Henceforth both species are
assumed to be initially present.

In the fixed units, define
\[
 s=u+v,\qquad m_s(t)=\int_\Omega s(x,t)\dd x,
 \qquad r_+=\max(0,r_1,r_2),\qquad
 b_*=\min(\widehat b_{11},\widehat b_{22})>0.
\]
Spatial integration removes the diffusion by the zero-flux condition. Since
$u^2+v^2\ge s^2/2$, Cauchy--Schwarz gives
\[
 m_s'+\tfrac12b_*\int_\Omega s^2\le r_+m_s,
 \qquad \int_\Omega s^2\ge m_s^2/|\Omega|.
\]
With $m_{\rm bd}=\max\{m_s(0),2|\Omega|r_+/b_*\}$, the derivative is negative above
$m_{\rm bd}$, so $m_s\le m_{\rm bd}$. On $I=[t_a,t_b]\subset[0,T_{\max})$,
\[
 \tfrac12b_*\int_I\!\int_\Omega s^2
 \le m_s(t_a)-m_s(t_b)+r_+\int_I m_s(t)\dd t
 \le m_{\rm bd}(1+r_+|I|).
\]
We have proved
\begin{equation}
 \sup_{t<T_{\max}}m_s(t)\le C,\qquad
 \int_I\!\int_\Omega s^2\le C
 \quad\bigl(I\subset[0,T_{\max}),\ |I|\le1\bigr).\label{e:mass}
\end{equation}
The constants are independent of the position of $I$ on the time axis. Whole-domain
integrals without a spatial subscript are over $\Omega$.

\subsection{The scalar resolvent}
For $\lambda_{\rm R}>0$, write $\Delta_N$ for the Neumann Laplacian and define
\begin{equation}
 \begin{aligned}
 w_{\rm R}=\Nres f_{\rm R}
   &=(\lambda_{\rm R}-\Delta_N)^{-1}f_{\rm R},\\
 \lambda_{\rm R}w_{\rm R}-\Delta w_{\rm R}&=f_{\rm R}\quad\hbox{in }\Omega,
 \qquad \partial_\nu w_{\rm R}=0\quad\hbox{on }\partial\Omega.
 \end{aligned}\label{e:resolvent}
\end{equation}
The input $f_{\rm R}$ is a scalar function, not the reaction vector $f$.
The maximum principle gives $\Nres f_{\rm R}\ge0$ for nonnegative input and
$\Nres1=1/\lambda_{\rm R}$. The subscript R distinguishes this parameter from
diffusion eigenvalues and scalar heat rates. Its value is fixed within each
argument and is specified when the resolvent is used.

\subsection{First large maxima and the two time scales}
Suppose $s$ is unbounded on $[0,T_{\max})$. Choose $M_j\to\infty$ and let $t_j$
be the first time when $\max_{\bar\Omega}s=M_j$. At some $x_j\in\bar\Omega$,
\[
 s(x_j,t_j)=M_j,
 \qquad 0\le s(x,t)\le M_j\quad(0\le t\le t_j).
\]
Every fixed shorter classical interval is bounded, so $t_j$ eventually exceeds each
fixed $t<T_{\max}$. For one index $j$, abbreviate $M=M_j$, $\eps=M^{-1}$ and set
\[
 U=u/M,\quad V=v/M,\quad Z=(Z_1,Z_2)^{\mathsf T}=(U,V)^{\mathsf T},
 \quad S=U+V=s/M,\quad W=U-V.
\]
Then $0\le S\le1$ before the selected time and $S(x_j,t_j)=1$.
Lower-case densities refer to the fixed units, and upper-case densities have been divided by $M$.

In fast time $\tau=Mt$, physical time is $t=\tau/M$ and
$\partial_\tau=M^{-1}\partial_t$. Dividing pressures and reactions by $M^2$ gives
\begin{equation}
 \begin{aligned}
 \partial_\tau Z&=\Delta P^\eps(Z)+F(Z),\\
 P^\eps(Z)&=M^{-2}P(MZ)=P_0(Z)+\eps D_{\rm lin}Z,\\
 F_i(Z)&=M^{-2}f_i(MZ)
      =Z_i(\eps r_i-\widehat b_{i1}U-\widehat b_{i2}V).
 \end{aligned}\label{e:fast}
\end{equation}
In particular $|F_i(Z)|\le CZ_i$ on $S\le1$ for $M\ge1$.
The identities hold for every fixed positive $M$. The first-maximum construction
provides the bound $S\le1$.

\begin{center}\small
\renewcommand{\arraystretch}{1.15}
\begin{tabular}{@{}p{.28\linewidth}p{.63\linewidth}@{}}
\toprule
Notation & Meaning throughout the proof\\
\midrule
$u_1,u_2$ & Densities in the original equation.\\
$u,v$, $X$, $s$ & Densities in fixed units, their vector, and their sum.\\
$M$, $\eps$ & A proposed large level and its reciprocal.\\
$U,V$, $Z$, $S,W$ & Densities divided by $M$, their vector, sum, and difference.\\
$P,f$, $P^\eps,F$ & Pressures and reactions before and after division by $M^2$.\\
$t$, $\tau=Mt$ & Physical time and fast time.\\
$\bar X$, $\bar Z$ & Mean state vectors, with the averaging set specified.\\
\bottomrule
\end{tabular}
\end{center}

\subsection{Boundary coordinates, averages, and local cylinders}
All local arguments include boundary points. In boundary normal coordinates reflect
the densities evenly, joining two copies of the domain along the boundary. The operator is
\[
 Lh=J^{-1}\partial_i(JG^{ij}\partial_jh).
\]
Repeated spatial indices are summed. The volume density $J$ and inverse metric
$G=(G^{ij})$ are Lipschitz after reflection. Both $J$ and $J^{-1}$ are bounded and $G$ is uniformly
positive definite. Normal and tangential directions are orthogonal at the interface.
The two boundary fluxes cancel in integration by parts. In these coordinates
$|\nabla h|^2=G^{ij}\partial_i h\,\partial_j h$. A smooth Neumann function
has a $C^2$ even extension, since its normal derivative and all tangential
derivatives of that trace vanish on the interface.

At center $x'$ and scale $\rho$, put $y=(x-x')/\rho$ and
\[
 J_\rho(y)=J(x'+\rho y),\qquad G_\rho(y)=G(x'+\rho y),\qquad
 L_\rho h=J_\rho^{-1}\partial_{y_i}
             (J_\rho G_\rho^{ij}\partial_{y_j}h).
\]
If $h(y)=h^{\rm phys}(x'+\rho y)$, then
$(L_\rho h)(y)=\rho^2(Lh^{\rm phys})(x'+\rho y)$.
As $\rho\to0$, these coefficients converge along a subsequence to constants on bounded
sets. Their first derivatives in $y$ are $O(\rho)$.
A fixed linear spatial change makes the limit operator $\Delta$.
Along sequences we use $J_j,G_j$ for the rescaled coefficients.

Use finitely many charts, each with a smaller chart inside it. Centers lie in the smaller
charts, and all sufficiently small cylinders and subdivisions use the same coordinates.
The geometric constants are consequently uniform in the center.

Let $D_r(x)$ be the coordinate cube of half-side $r$ about $x$.
For a physical top $(x,t)$, define
\begin{equation}
 \begin{aligned}
 Q_r^{\rm phys}(x,t)&=D_r(x)\times(t-r^2,t),\\
 Q_r^{\rm fast}(x,t)&=D_r(x)\times(t-r^2/M,t).
 \end{aligned}\label{e:boxes}
\end{equation}
The second cylinder has time length $r^2$ in $\tau$.
We write $Q_r$ when the equation fixes the time variable, and $I_r$ for its time interval.
Every local rescaled time will be specified when introduced.

Spatial integrals in a chart use $J(x)\dd x$. For a spatial or space-time set $E$ of
positive measure, put
\[
 \av{h}{E}=|E|^{-1}\int_Eh,
 \qquad \nav{h}{p}{E}=\left(|E|^{-1}\int_E|h|^p\right)^{1/p}.
\]
Thus $\nav{h}{p}{E}$ is a normalized norm. In an average, the factor $M$ from
$\mathrm d\tau=M\dd t$ cancels. Fix a nonzero nonnegative smooth bump
supported in $D_1(0)$. Translate and dilate it to $D_\rho(x')$, then
divide by its integral with respect to $J\dd x$. The resulting weight
$\varphi_\rho$ has integral one, depends continuously on $\rho>0$, and satisfies
\[
 \|\varphi_\rho\|_\infty\le C\rho^{-n},\qquad
 \|L\varphi_\rho\|_\infty\le C\rho^{-n-2}.
\]
The corresponding averages of a continuous function extend continuously
to $\rho=0$ with value at the center. An ancient solution is defined for
all negative times. For $0<\beta<1$, set
\[
 [h]_{\beta;Q}
 =\sup_{\substack{(x,t),(x',t')\in Q\\(x,t)\ne(x',t')}}
 \frac{|h(x,t)-h(x',t')|}
      {( |x-x'|+|t-t'|^{1/2})^\beta}.
\]
This H\"older seminorm uses exponent $\beta$ in space and $\beta/2$ in time.
The notation $C^{2+\beta,1+\beta/2}$ means that the function, its spatial
derivatives through order two, and its first time derivative are bounded,
and that the second spatial derivatives and the first time derivative have
the corresponding parabolic H\"older seminorms.

\subsection{A local pressure estimate}
\begin{lemma}\label{l:pressure}
Let $X$ solve the fixed system on a cylinder $Q$, possibly meeting the smooth
Neumann boundary. Suppose
\[
 \|X\|_{L^\infty(Q)}+[X]_{\beta;Q}\le B,
 \qquad 0<\beta<1,
\]
and $DP$ is uniformly normally parabolic on the state range. On each inner
cylinder $Q'$ separated from the artificial lateral sides and the lower time face,
\[
 \|P(X)\|_{C^{2+\beta,1+\beta/2}(Q')}
       +\|X\|_{C^{2+\beta,1+\beta/2}(Q')}\le C.
\]
The cylinders may have the same open upper face. The constant depends on $B$,
the fixed equation, geometry, parabolicity bounds and cylinder separation.
\end{lemma}
\begin{proof}
The pressure satisfies
\begin{equation}
 P_t=A(X)\Delta P+A(X)f(X),\qquad \partial_\nu P=0.
 \label{e:schauder}
\end{equation}
At a frozen state, the matrix $\mathsf B_{\rm loc}$ from the local boundary
calculation satisfies
\[
 A^{\mathsf T}\mathsf B_{\rm loc}+\mathsf B_{\rm loc}A=I_2.
\]
Conjugation by the constant matrix $\mathsf B_{\rm loc}^{1/2}$ gives
strong parabolicity in a neighborhood of the frozen state. By the
H\"older bound the size of the corresponding cylinders can be chosen
uniformly. The complementing condition was checked above. We apply the
system Schauder estimate \cite{LSU,Amann} on the original smooth side of
each boundary chart, before reflection. A covering gives
\[
 \|P\|_{C^{2+\beta,1+\beta/2}(Q')}
 \le C\bigl(\|P\|_{L^\infty(Q)}
                 +\|A(X)f(X)\|_{C^{\beta,\beta/2}(Q)}\bigr)\le C_B.
\]
The chain rule then yields
\[
 \partial_iX=A^{-1}\partial_iP,\quad
 \partial_{ij}X=A^{-1}\bigl(\partial_{ij}P
                 -D^2P[\partial_iX,\partial_jX]\bigr),\quad
 X_t=A^{-1}P_t.
\]
The inverse and its state derivatives are bounded on this range. Estimates below
any earlier upper face have the same constant, proving the open-top assertion.
\end{proof}
This lemma concerns a fixed normally parabolic equation. Its constant need not
remain bounded for $P^\eps$ as $\eps\downarrow0$.

\subsection{From summable oscillations to a point value}
\begin{lemma}\label{l:telescoping}
Let $\rho_i=\vartheta^i\rho_0$, $0<\vartheta<1$, and $\Lambda\ge0$.
Suppose $\omega_i\ge0$, $m_i\to m_*$, and
\[
 \omega_{i+1}\le\tfrac12\omega_i+C\Lambda\rho_i^2,
 \qquad |m_{i+1}-m_i|\le C(\omega_i+\Lambda\rho_i^2).
\]
Then
\[
 |m_*-m_0|\le C_\vartheta(\omega_0+\Lambda\rho_0^2).
\]
\end{lemma}
\begin{proof}
Summing the recurrence and then the mean differences gives
\begin{equation}
 \sum_{i=0}^N\omega_i
 \le2\omega_0+2C\Lambda\sum_{i=0}^{N-1}\rho_i^2
 \le2\omega_0+\frac{2C\Lambda\rho_0^2}{1-\vartheta^2}.
 \label{e:sums}
\end{equation}
Let $N\to\infty$.
\end{proof}
For spatial or backward space-time means of a continuous function, $m_*$ is the
center value. In a large-maximum argument, this limit is taken for fixed $j$ before we let $j\to\infty$. We use $\Lambda=M$ in slow time and
$\Lambda=1$ in fast time.

\subsection{A scalar limit for the sum of the pressures}
Suppose $a_{12}a_{21}>0$. Two steps of the proof use the same compactness
argument. In pure cross-diffusion the limiting difference $U-V$ is
independent of fast time. Later we will know the proportion of the two densities.
The following lemma covers both situations.

\begin{lemma}\label{l:fastsum}
Let $M_j\to\infty$, $\eps_j=M_j^{-1}$ and $\rho_j\to0$. In the coordinates
$y=(x-x'_j)/\rho_j$ and $\widehat\tau=M_j(t-t'_j)/\rho_j^2$, suppose that
the solutions are defined on every fixed compact cylinder in
$\R^n\times(-\infty,0)$ for all sufficiently large $j$.
Let $Z_j=(U_j,V_j)^{\mathsf T}$ be the rescaled positive solutions of
\eqref{e:fast}, with $S_j=U_j+V_j\le1$. Write
$P_{\rm sum}^\eps=P_1^\eps+P_2^\eps$. Suppose for a constant $a_0>0$
and a bounded measurable function $b_{\rm fr}=b_{\rm fr}(y)$ that
\begin{equation}
 R_j=P_{\rm sum}^{\eps_j}(Z_j)-a_0(S_j^2-b_{\rm fr}^2)
       \longrightarrow0\quad\text{in }L^1_{\rm loc}.
 \label{e:sumhyp}
\end{equation}
Then along a subsequence $S_j$ converges strongly in $L^2_{\rm loc}$ to
$\sqrt{b_{\rm fr}^2+4Q_{\rm fr}}$, where $Q_{\rm fr}$ is a nonnegative
constant. In particular the sum of the pressures tends to a constant.
\end{lemma}
\begin{proof}
Suppress $j$ and write $P_{\rm sum}^\eps=P_{\rm sum}^\eps(Z)$.
The rescaled equation is
$\partial_{\widehat\tau}Z=L_\rho P^\eps(Z)+\rho^2F(Z)$.
With gradient squares taken in the chart metric, the chain rule gives
\begin{align*}
 \partial_{\widehat\tau}[\ell(U)+\ell(V)]
 &=L_\rho K_f-\mathcal D_f+\rho^2(F_1\log U+F_2\log V),\\
 K_f&=\ell(UV)+\eps[d_1\ell(U)+d_2\ell(V)]
       +\alpha(U^2\log U-U^2/2)+\gamma(V^2\log V-V^2/2),\\
 \mathcal D_f&=4|\nabla\sqrt{UV}|^2+2\alpha|\nabla U|^2
       +2\gamma|\nabla V|^2
       +\eps[d_1|\nabla U|^2/U+d_2|\nabla V|^2/V].
\end{align*}
The active densities are positive before passage to the limit. The entropy
potentials extend continuously to the axes, and they, the pressures, and
$F_i\log Z_i$ are bounded on $U,V\ge0$, $S\le1$.
Testing with an inner cutoff and transferring $L_\rho$ to that cutoff bounds
$\iint\mathcal D_f$ on smaller fixed cylinders. It follows that both
pressure gradients are bounded locally in $L^2$. For the product use
$\nabla(UV)=2\sqrt{UV}\nabla\sqrt{UV}$, for each square use the term
with its own coefficient, and for the linear pressures use the terms
carrying $\eps$. For instance, $\|\eps\nabla U\|_{L^2}\le C\sqrt\eps$
on each inner cylinder since $U\le1$. The sum equation gives a local
$L^2_{\widehat\tau}H^{-1}$ bound on $\partial_{\widehat\tau}S$.
In coordinates this bound holds first for $J_\rho S$ and then for $S$,
since $J_\rho$ and its reciprocal are uniformly Lipschitz.

Here is the compactness argument. Let $\delta_h$ be a spatial or
temporal translation difference on a fixed inner cylinder $Q$. Take
a nonnegative smooth cutoff $\chi$ equal to one on $Q$ and supported in
a slightly larger cylinder $Q'$ containing all small translates of its support.
Since $(a-b)(a^2-b^2)\ge |a-b|^3$ for $a,b\ge0$ and $0\le S\le1$,
\eqref{e:sumhyp} gives
\[
 \begin{aligned}
 a_0\iint_Q|\delta_h S|^3
 &\le\iint\chi\,\delta_h S\,\delta_h P_{\rm sum}^\eps
   +C\big(\|\delta_h b_{\rm fr}^2\|_{L^1(Q')}+\|R_j\|_{L^1(Q')}\big)\\
 &\le C|h|+C\|\delta_h b_{\rm fr}^2\|_{L^1(Q')}+o(1).
 \end{aligned}
\]
For spatial translations use the $L^2$ gradient bound for the pressure.
For time translations integrate the derivative bound to obtain
$\|\delta_h S\|_{L^2H^{-1}}\le C|h|$ and use duality with
$\chi\,\delta_h P_{\rm sum}^\eps$, whose $L^2H^1_0$ norm is bounded.
The middle term tends to zero by continuity of translations in local
$L^1$ and vanishes for time translations. The translation criterion and
a diagonal extraction give $S_j\to S_*$ strongly in local $L^2$.

Set $Q_{\rm fr}=(S_*^2-b_{\rm fr}^2)/4$. The nonnegative pressures
$P_{\rm sum}^{\eps_j}(Z_j)$ converge in local $L^1$ to $4a_0 Q_{\rm fr}$,
so $Q_{\rm fr}\ge0$ and the gradient bound gives
$\nabla Q_{\rm fr}\in L^2_{\rm loc}$. In the weak sum equation, move
$L_\rho$ onto the test function. The source tends to zero with $\rho^2$.
After the fixed linear change making the limiting metric Euclidean, we get
\begin{equation}
 \partial_{\widehat\tau}\sqrt{b_{\rm fr}^2+4Q_{\rm fr}}
       =4a_0\Delta Q_{\rm fr}. \label{e:frozen}
\end{equation}
In time $\tau_{\rm fr}=2a_0\widehat\tau$ this is the equation of
Lemma~\ref{l:frozen} in \appname{ap:ancient}. That lemma proves constancy.
\end{proof}

\section{When a cross-diffusion coefficient is zero}\label{s:tri}

Assume $a_{12}a_{21}=0$. Interchange the species, together with their coefficients, so
that $a_{21}=0$. Since $(\kappa_1,\kappa_2)=(1,1)$ in this case, the working densities
are the original densities. Set
\[
 A_u=a_{11},\qquad A_v=a_{22},\qquad \chi=a_{12}.
\]
The pressures are
\[
 P_1=u(d_1+A_u u+\chi v),\qquad P_2=v(d_2+A_v v),
 \qquad A_u,A_v,\chi\ge0.
\]
The second equation has no cross-diffusion. We first bound $v$ and then use its equation to control $u$. We use one spatial scale that depends
on $A_u$ and on the proposed maximum. This allows the same argument
for every $A_u\ge0$. Global smooth solutions for triangular systems
under self-diffusion assumptions were obtained in \cite{HNP}. We give the estimates
needed here directly, including the case $A_u=0$.

\subsection{The bounded density and its gradient}
Write $v_0=v(\cdot,0)$. At a spatial maximum of $v$, the scalar
diffusion cannot increase that maximum, and $f_2\le v(r_2-b_{22}v)$. Hence
\[
 0\le v\le K_v:=\max\{\|v_0\|_\infty,(r_2)_+/b_{22}\}.
\]
Assume for contradiction that $u$ first reaches levels $M\to\infty$ at points
$(x_j,t_j)$. In this section the level $M$ is taken for $u$ alone, so
$u\le M$ before $t_j$ and $u(x_j,t_j)=M$.
Fix $t_0>0$ with $4t_0<T_{\max}$. Then $t_j>3t_0$ for large $j$.

We need a gradient bound for $v$ with a precise dependence on $M$.
Near a point with time in $[2t_0,t_j]$, use spatial unit $\rho=M^{-1/2}$ and
time unit $\rho^2=M^{-1}$. Denote the resulting variables by $y,\theta$.
The source in the equation for $v$ is $\rho^2f_2$, and
\[
 |\rho^2f_2|\le C\rho^2(1+M)\le C.
\]
The scalar divergence coefficient $d_2+2A_vv$ lies between fixed positive constants.
Scalar H\"older estimates with bounded source therefore give a uniform H\"older
bound on a smaller cylinder \cite{LSU}.

To obtain a gradient, use the pressure $P_2=d_2v+A_vv^2$ itself. In the new variables,
\[
 \partial_\theta P_2=(d_2+2A_vv)(L_\rho P_2+\rho^2f_2).
\]
Its leading coefficient is now H\"older continuous, and the source is bounded.
The local $W^{2,1}_p$ estimate for $p>n+2$, followed by parabolic Sobolev embedding,
bounds $\nabla_yP_2$ \cite{LSU}. The space $W^{2,1}_p$ controls spatial derivatives
through order two and one time derivative in $L^p$.
Divide by $d_2+2A_vv$ and return to physical coordinates to obtain
\begin{equation}
 \sup_{\bar\Omega\times[2t_0,t_j]}|\nabla v|\le C\sqrt M.\label{e:trigrad}
\end{equation}
The reflected coordinates from \secname{s:pre} give the same estimate at the boundary.

\subsection{A small local mean at the first maximum}
Set $a=d_1+A_uu+\chi v$, so $P_1=au$. Fix $\lambda_{\rm R}>0$ so small that
$\lambda_{\rm R} A_u<b_{11}$. Since $v\le K_v$, the reaction satisfies
\[
 f_1+\lambda_{\rm R}au
 \le (|r_1|+\lambda_{\rm R}(d_1+\chi K_v))u
                  -(b_{11}-\lambda_{\rm R}A_u)u^2\le C_0.
\]
Regard $a(x,t)$ as a given coefficient on $[t_0,t_j]$ and solve
\[
 z_t=\Delta(az)-\lambda_{\rm R}az+C_0,\qquad
 \partial_\nu(az)=0,\qquad z(\cdot,t_0)=u(\cdot,t_0).
\]
On this compact classical interval the scalar equation is uniformly parabolic
and all its coefficients in expanded form are bounded. Scalar comparison gives
$0\le u\le z$. Here $\partial_\nu a=0$ by the individual Neumann conditions,
so the comparison is with homogeneous Neumann data.
No bound on derivatives of $a$ uniform in $j$ is needed for comparison.

For $w_{\rm R}=\Nres z$ as in \eqref{e:resolvent}, the equation becomes
\[
 (w_{\rm R})_t-a\Delta w_{\rm R}+\lambda_{\rm R}a w_{\rm R}
 =C_0/\lambda_{\rm R},\qquad \partial_\nu w_{\rm R}=0.
\]
Indeed, $\Nres(\Delta-\lambda_{\rm R})(az)=-az$.
Since $a\ge d_1$, comparison with a constant gives
\[
 0\le w_{\rm R}\le
 \max\{\|\Nres u(t_0)\|_\infty,C_0/(\lambda_{\rm R}^2d_1)\}.
\]

Put
\[
 \mu=1+A_uM,\qquad \rho=c_0\sqrt{\mu/M},\qquad U=u/M.
\]
Choose $c_0>0$ so small that the doubled cubes of radius $\rho$ remain in
our charts for all sufficiently large $M$. At each time in $[2t_0,t_j]$,
use a nonnegative cutoff $\phi$ equal to one on $D_\rho(x_j)$, supported in
$D_{2\rho}(x_j)$ and satisfying $|L\phi|\le C\rho^{-2}$. Since $\int L\phi=0$,
\[
 \int u\phi\le\int z\phi
 =\lambda_{\rm R}\int w_{\rm R}\phi
       -\int(w_{\rm R}-w_{\rm R}(x_j,t))L\phi.
\]
Thus, with $\operatorname{osc}_D h=\sup_D h-\inf_D h$,
\[
 \av{U}{D_\rho(x_j)}
 \le \frac CM+\frac C\mu
       \operatorname{osc}_{D_{2\rho}(x_j)} w_{\rm R}(\cdot,t)
 \longrightarrow0
\]
uniformly in these times. In fact, failure of convergence would force $\mu$
to stay bounded along a subsequence, since $w_{\rm R}$ is bounded.
Then $d_1\le a\le C+\mu$ on the whole preceding interval $[t_0,t_j]$.
The Krylov--Safonov estimate \cite{KS} on fixed cylinders gives a uniform
spatial H\"older bound for $w_{\rm R}$ at $t\ge2t_0$, up to $t_j$.
The reflected operator has bounded geometric drift in nondivergence form.
Since $\rho\to0$ on this subsequence, the oscillation tends to zero,
a contradiction.

\subsection{Excluding the maximum by one scalar iteration}
Take $y=(x-x_j)/\rho$ and $\theta=M(t-t_j)$. On $Q_1$ we have $0\le U\le1$ and
\[
 U_\theta=J_\rho^{-1}\dv_y\!\big[J_\rho
   (\mathsf A_{\rm sc}\nabla_y U+\boldsymbol b_{\rm sc})\big]+g_{\rm sc},
\]
where
\[
 \mathsf A_{\rm sc}=\frac{d_1+\chi v+2A_uMU}{c_0^2\mu}G_\rho,\qquad
 \boldsymbol b_{\rm sc}=\frac{\chi U}{c_0^2\mu}G_\rho\nabla_yv,\qquad
 g_{\rm sc}=\frac{f_1}{M^2}.
\]
On $U>1/2$, the numerator in the scalar factor of $\mathsf A_{\rm sc}$ lies
between $d_1+A_uM$ and $C\mu$. Thus the matrix is bounded and uniformly
elliptic there. Also $|\boldsymbol b_{\rm sc}|\le C/\sqrt\mu$ by
\eqref{e:trigrad}, since $\rho\sqrt M=c_0\sqrt\mu$, and $|g_{\rm sc}|\le C$.
The preceding mean estimate implies $|\{U>1/2\}\cap Q_1|\to0$.

Here is the iteration. For $i\ge0$, define
\[
 r_i^{\rm cut}=\tfrac12+2^{-i-1},\qquad
 k_i^{\rm lev}=\tfrac34-2^{-i-2},\qquad
 E_i^{\rm cut}=\{U>k_i^{\rm lev}\}\cap Q_{r_i^{\rm cut}}.
\]
Choose $\chi_i$ equal to one on the next cylinder and zero on the sides and bottom,
with $|\nabla\chi_i|\le C2^i$ and $|\partial_\theta\chi_i|\le C4^i$.
Test by $\chi_i^2(U-k_i^{\rm lev})_+$ and put
$H_i^{\rm cut}=\chi_i(U-k_i^{\rm lev})_+$.
Ellipticity controls the gradient term. Young's inequality absorbs the terms containing
$\nabla\chi_i$ and $\boldsymbol b_{\rm sc}$, leaving at most $C4^i|E_i^{\rm cut}|$.
The time cutoff and source have the same bound because the truncated density is at most one.
Thus
\[
 \sup_\theta\int (H_i^{\rm cut})^2
 +\iint\bigl(|\nabla H_i^{\rm cut}|^2+(H_i^{\rm cut})^2\bigr)
 \le C4^i|E_i^{\rm cut}|.
\]
Spatial Sobolev interpolation gives
\[
 \iint|H_i^{\rm cut}|^{2+4/n}
 \le C\left(\sup_\theta\int (H_i^{\rm cut})^2\right)^{2/n}
       \iint\bigl(|\nabla H_i^{\rm cut}|^2+(H_i^{\rm cut})^2\bigr).
\]
For $n=1,2$ this is the corresponding Gagliardo--Nirenberg inequality.
On $E_{i+1}^{\rm cut}$, the truncated function is at least $2^{-i-3}$.
With $\delta_{\rm DG}=2/n>0$, we obtain
\[
 |E_{i+1}^{\rm cut}|
 \le C_1C_2^i|E_i^{\rm cut}|^{1+\delta_{\rm DG}},\qquad C_2>1.
\]
If $|E_0^{\rm cut}|\le C_1^{-1/\delta_{\rm DG}}C_2^{-1/\delta_{\rm DG}^2}$,
induction bounds $|E_i^{\rm cut}|$ by this threshold times $C_2^{-i/\delta_{\rm DG}}$.
Thus for all sufficiently large $j$ the measure tends to zero as $i\to\infty$.
Continuity gives $U\le3/4$ on the closed half cylinder, contradicting $U(0,0)=1$.

\subsection{Continuation in the triangular case}
Both densities are now bounded. Near a fixed finite endpoint, the preceding estimates
on fixed cylinders give H\"older bounds for $v$ and its gradient.
The equation for $u$ has scalar coefficient $d_1+2A_uu+\chi v$ between positive
constants, bounded divergence flux $\chi u\nabla v$, and bounded source.
Scalar divergence-form regularity gives a H\"older bound for $u$ \cite{LSU}.

Lemma~\ref{l:pressure} now gives, for some $\beta_{\rm sc}>0$,
\[
 \|P\|_{C^{2+\beta_{\rm sc},1+\beta_{\rm sc}/2}}
 +\|(u,v)\|_{C^{2+\beta_{\rm sc},1+\beta_{\rm sc}/2}}\le C
\]
on a smaller late interval. The resulting classical trace satisfies the Neumann
condition and restarts the local solution. This proves
Theorem~\ref{t:main} whenever at least one cross coefficient is zero.

\section{The product and the difference in pure cross-diffusion}\label{s:pureslow}
Assume throughout this section and the next that $a_{12}a_{21}>0$ and
$\alpha=\gamma=0$ in \eqref{e:normalized}. Thus $uv$ is the only nonlinear
term in either pressure. We argue by contradiction, using the first hitting
levels $M=M_j\to\infty$ from \secname{s:pre}. In the units fixed by \eqref{e:units}, recall that
$U=u/M$, $V=v/M$, $S=U+V$, and $\eps=M^{-1}$, so $0\le S\le1$
up to the first hitting time $t_j$.

We estimate the difference and the product separately. Set
\[
 W=U-V,\qquad q=UV.
\]
In this section $q$ denotes this normalized product. Define also
\[
 \begin{gathered}
 d_0=\frac{d_1+d_2}{2},\qquad d_\Delta=\frac{\delta_d}{2},\qquad
 \Pi=2q+\eps(d_0S+d_\Delta W),\\
 F_{\rm sum}=F_1+F_2,\qquad F_{\rm dif}=F_1-F_2.
 \end{gathered}
\]
The function $\Pi$ is the sum of the two normalized pressures. The identity
$2q=(S^2-W^2)/2$ will let us recover $S$ once $W$ and $\Pi$ are controlled.
Adding and subtracting the equations gives
\begin{align}
 S_t&=L(d_0S+d_\Delta W+2Mq)+M F_{\rm sum},&
 W_t&=L(d_0W+d_\Delta S)+M F_{\rm dif},
                                                        \label{e:slowe}\\
 S_\tau&=L\Pi+F_{\rm sum},&
 W_\tau&=\eps L(d_0W+d_\Delta S)+F_{\rm dif}.
                                                        \label{e:purefast}
\end{align}
The first line uses physical time $t$ and the second uses fast time $\tau=Mt$.

For clarity, a further spatial magnification by a factor $\rho^{-1}$ uses one
of two local time variables. At a prescribed top $(x',t')$, they are
\[
 \theta=\frac{t-t'}{\rho^2},\qquad
 \widehat\tau=\frac{M(t-t')}{\rho^2}.
\]
A unit interval in $\theta$ has physical length $\rho^2$, whereas a unit
interval in $\widehat\tau$ has length $\rho^2/M$. These are the two
box lengths in \eqref{e:boxes}. The reaction terms are
therefore multiplied by $M\rho^2$ and $\rho^2$, respectively. On the fast
scale the product is the principal diffusing quantity. A constant product
does not determine the two densities, so we shall also use the slow equation
for $W$. In particular, we retain the term $d_\Delta LS$ when $d_1\ne d_2$.

\subsection{A small spatial mean at a suitable radius}
We first choose an outer radius at which the normalized total density has a
small mean. This estimate will provide the starting radius for the argument
in \secname{s:purepoint}.

Using the function $\ell$ defined in \secname{s:pre}, set
\[
 h_{\log}=\ell(u)+\ell(v)+2,\qquad
 K_{\log}=\ell(uv)+d_1\ell(u)+d_2\ell(v)+1+d_1+d_2.
\]
Both functions are nonnegative, because $\ell(z)\ge-1$ for $z\ge0$.
At a positive time both species are positive. Multiply their equations by
$\log u$ and $\log v$. The two product terms then have the common multiplier
$\log(uv)$. Since $\nabla\ell(uv)=\log(uv)\nabla(uv)$, the product rule yields
\[
 (h_{\log})_t=\Delta K_{\log}-\frac{|\nabla(uv)|^2}{uv}
       -d_1\frac{|\nabla u|^2}{u}-d_2\frac{|\nabla v|^2}{v}
       +f_1\log u+f_2\log v.
\]
Choose a sufficiently small resolvent parameter $\lambda_{\rm R}>0$. There is a
constant $C$ such that, for all nonnegative states,
\[
 \lambda_{\rm R} K_{\log}+h_{\log}+f_1\log u+f_2\log v\le C.
\]
Here products involving a zero density are understood by continuity. To
verify this inequality for large states, put $z_{\max}=\max(u,v)$. The
reaction contribution from this larger density is at most
$-b_*z_{\max}^2\log z_{\max}/2$ when $z_{\max}$ is large. If the other density
is at least one, its own self-limitation bounds its contribution above. If
it is below one, its contribution is at most $C(1+z_{\max})$, using
$z|\log z|\le1/e$ for $0<z\le1$. Finally,
\[
 h_{\log}\le C\bigl(1+z_{\max}\log(e+z_{\max})\bigr),\qquad
 K_{\log}\le C\bigl(1+z_{\max}^2\log(e+z_{\max})\bigr).
\]
The negative quadratic logarithmic term absorbs these expressions after
$\lambda_{\rm R}$ is chosen small. Increasing $C$ handles the remaining bounded
states.

Apply the Neumann resolvent \eqref{e:resolvent} to
\[
 (h_{\log})_t+h_{\log}\le\Delta K_{\log}-\lambda_{\rm R} K_{\log}+C,
 \qquad H_{\rm R}=\Nres h_{\log}.
\]
Because $\partial_\nu K_{\log}=0$,
$\Nres(\Delta K_{\log})=\lambda_{\rm R}\Nres K_{\log}-K_{\log}$. The resolvent
terms cancel, and we obtain
\[
 (H_{\rm R})_t+H_{\rm R}+K_{\log}\le C/\lambda_{\rm R}.
\]
Positivity of the resolvent and scalar comparison give $0\le H_{\rm R}\le C$ for
all times. The calculation may first be integrated from a positive time. Uniform convergence of $h_{\log}$ to its initial value then allows that time
to decrease to zero.

Testing $(\lambda_{\rm R}-L)H_{\rm R}=h_{\log}$ with the spatial cutoff used in
\secname{s:tri} gives
$\int_{D_r}h_{\log}\le Cr^{n-2}$. At the total density $s=u+v$, the convex
function $s\log(e+s)$ is at most $C(1+h_{\log})$ since one of the densities is
at least $s/2$. Jensen's inequality therefore gives
\[
 \av{s}{D_r}\log\bigl(e+\av{s}{D_r}\bigr)\le Cr^{-2}.
\]
If the mean exceeds $r^{-1}$, its logarithm is at least $\log(1/r)$.
If it does not, the following estimate holds after increasing $C$. Thus,
uniformly in the center and time,
\[
 \av{s}{D_r}\le\frac{C}{r^2\log(e/r)}.
\]
We now fix the outer radius
\begin{equation}
 r_{\log}=M^{-1/2}[\log(e+M)]^{-1/4},\qquad
 Mr_{\log}^2\to0,\qquad
 \sup_{x,\,0\le t\le t_j}\av{S(t)}{D_{r_{\log}}(x)}\to0.
                                                        \label{e:outerpure}
\end{equation}
Indeed, the last mean is at most
$C/[Mr_{\log}^2\log(e/r_{\log})]=O((\log(e+M))^{-1/2})$.
The first limit makes the reaction negligible
on slow boxes of this size, and the second supplies the small outer mean.

\subsection{Compactness on the slow and fast time scales}
Fix $0<t_a<t_b<T_{\max}$. Consider any sequence of centers $(x',t')$ with
$t_a\le t'\le t_j$ and radii $0<\rho\le2r_{\log}$. In the corresponding
chart use $y=(x-x')/\rho$ and $\theta=(t-t')/\rho^2$.
As $j\to\infty$, these rescaled charts contain every fixed spatial cube,
and their past time intervals have length at least $t_a/\rho^2\to\infty$.
We can consequently extract limits on all of $\R^n\times(-\infty,0)$.
Moreover, $M\rho^2\to0$ by \eqref{e:outerpure}.

\paragraph{Step 1. A slow entropy controls both gradients.}
The diffusion matrix in the $\theta$ equation is
\[
 A_{\rm s}=\begin{pmatrix}d_1+MV&MU\\MV&d_2+MU\end{pmatrix}.
\]
Define the slow entropy and its flux potential by
\[
 h_{\rm s}=\tfrac12W^2+\eps[d_2\ell(U)+d_1\ell(V)],
\]
\[
 k_{\rm s}=\tfrac12(d_1U^2+d_2V^2)+d_2V\ell(U)+d_1U\ell(V)
          +\eps d_1d_2[\ell(U)+\ell(V)].
\]
Direct differentiation gives $Dh_{\rm s}A_{\rm s}=Dk_{\rm s}$ and
\begin{equation}
 D^2h_{\rm s}\,A_{\rm s}
 =(d_1U+d_2V+\eps d_1d_2)\operatorname{diag}(1/U,1/V).
                                                        \label{e:slowH}
\end{equation}
For example, the upper off-diagonal entry is
$(1+\eps d_2/U)MU-d_2-MU=0$. The first component of the flux derivative is
$d_1W+d_2V\log U+d_1V\log V+\eps d_1d_2\log U$.
Although derivatives of $\ell$ are singular at zero, $h_{\rm s}$ and
$k_{\rm s}$ themselves remain bounded at the axes. Also $Dh_{\rm s}F$ is
bounded on $U+V\le1$, because $|F_i|\le CZ_i$.

Let $L_\rho$ be the scaled spatial operator from \secname{s:pre}. The chain
rule gives
\[
 \partial_\theta h_{\rm s}
 =L_\rho k_{\rm s}-\mathcal D_{\rm s}+M\rho^2Dh_{\rm s}F,
\]
where $\mathcal D_{\rm s}$ is the sum of the quadratic forms
\eqref{e:slowH} applied to the spatial derivatives, with the chart metric.
The two diagonal entries in \eqref{e:slowH} are at least $d_1$ and $d_2$.
Integrate this identity against a nonnegative spatial cutoff on a fixed
rescaled time interval, and move $L_\rho$ onto the cutoff. The endpoint
entropy terms, flux integral, and reaction integral are bounded. Hence
$\nabla U$ and $\nabla V$ are bounded in $L^2$ on every compact cylinder.

Equation \eqref{e:slowe} now bounds $\partial_\theta W$ locally in
$L^2_\theta H^{-1}_y$, where $H^{-1}$ is the dual of $H^1_0$ on an interior
spatial box. The rescaled volume density and its inverse are uniformly
bounded Lipschitz multipliers. Parabolic compactness \cite{Simon} therefore
gives, after passage to a subsequence,
\[
 W_j\longrightarrow W_*\quad\hbox{strongly in }L^2_{\rm loc}
       (\R^n\times(-\infty,0)).
\]
One can see this compactness by first smoothing in space. The smoothing
error is bounded by the smoothing radius times the gradient norm. The
time derivative bound makes the smoothed family compact in time.
At this stage $W_*=W_*(y,\theta)$ may still depend on both variables.

\paragraph{Step 2. Freeze a typical slow time.}
For $\theta_0<0$, introduce the translated fast time
\[
 \tau_{\rm loc}=M_j(\theta-\theta_0)
                =\widehat\tau-M_j\theta_0.
\]
For almost every $\theta_0$, a common subsequence satisfies, on each fixed
spatial box and every finite interval $-T_{\rm loc}<\tau_{\rm loc}<0$,
\begin{equation}
 W_j(y,\theta_0+\tau_{\rm loc}/M_j)\longrightarrow W_*(y,\theta_0)
                   \quad\hbox{strongly in }L^2_{y,\tau_{\rm loc}}.
                                                        \label{e:typ}
\end{equation}
To justify the assertion at almost every fixed $\theta_0$, first integrate
the squared difference also in $\theta_0$ on a compact interval. Insert
$W_*(y,\theta_0+\tau_{\rm loc}/M_j)$ between the two functions. The resulting
terms tend to zero by strong $L^2$ convergence and continuity of translations
in $L^2$. Choose a subsequence with summable errors and use a countable
exhaustion of spatial boxes and time intervals. This gives \eqref{e:typ}
on a single full-measure set of slow times.

\paragraph{Step 3. Constancy of the fast product limit.}
Apply Lemma~\ref{l:fastsum} in the translated fast time
$\tau_{\rm loc}$. Indeed
\[
 P_{\rm sum}^\eps=\tfrac12(S^2-W^2)+\eps(d_1U+d_2V).
\]
Thus \eqref{e:typ} gives \eqref{e:sumhyp} with $a_0=1/2$ and
$b_{\rm fr}(y)=W_*(y,\theta_0)$. The rescaled domains exhaust the past
because $t'\ge t_a$ and $\rho^2\to0$. Along a further subsequence
$4q_j=S_j^2-W_j^2\to4Q_{\rm fr}$ in local $L^2$, where $Q_{\rm fr}$
is constant in space and fast time. It may depend on $\theta_0$ and
the subsequence. We shall use only its spatial constancy.

\subsection{The slow limit is constant}
We first transfer spatial constancy of the fast product limit back to slow
time. For a fixed spatial cube $D_R$, define
\[
 e_{q,j}(\theta)=
 \av{|q_j(\cdot,\theta)-\av{q_j(\cdot,\theta)}{D_R}|^2}{D_R}.
\]
At every slow time $\theta_0$ for which \eqref{e:typ} holds, compactness and constancy
of every fast product limit give
\[
 \int_{-1}^0e_{q,j}(\theta_0+\tau_{\rm loc}/M_j)\dd\tau_{\rm loc}\to0.
\]
If this failed, a further convergent subsequence would have a nonzero
spatial variation, contradicting \eqref{e:frozen} and
Lemma~\ref{l:frozen}. The thin strip omitted near the fast top contributes
at most its length times a uniform bound.

Integrate the last convergence in $\theta_0$ on a compact interval
$I\subset(-\infty,0)$. The translates of $I$ differ from $I$ by measure at
most $2/M_j$. Dominated convergence yields
$\int_Ie_{q,j}(\theta)\dd\theta\to0$. Consequently, if
\[
 \bar q_j(\theta)=\av{q_j(\cdot,\theta)}{D_1},
\]
then $q_j-\bar q_j\to0$ in $L^2(D_R\times I)$ for every $R\ge1$.
This follows by comparing the means on $D_1$ and $D_R$.

We need only a relation between the spatial gradients of the slow
limits. Write $S_j\rightharpoonup S_*$ locally in $L^2_\theta H^1_y$,
using \eqref{e:slowH}. For a spatial translation set
$\delta_h g(y,\theta)=g(y+h,\theta)-g(y,\theta)$. The identity
$S_j=\sqrt{W_j^2+4q_j}$ gives
\[
 |\delta_h S_j|\le|\delta_h W_j|+2\sqrt{|\delta_h q_j|}.
\]
For fixed $h$ the last term tends to zero in local $L^2$, since
$\delta_h\bar q_j=0$. The first term on the right converges strongly.
Testing the two signed inequalities against nonnegative functions yields
$|\delta_h S_*|\le|\delta_h W_*|$ almost everywhere.

Take $h=te$ and divide by $t>0$. The difference quotients converge in
local $L^2$ as $t\downarrow0$. First for rational vectors $e$ and then
by density, we obtain on a common set of full measure
\[
 |e\cdot\nabla S_*|\le |e\cdot\nabla W_*|\qquad(e\in\R^n).
\]
Thus $\nabla S_*=\chi_*\nabla W_*$ with $|\chi_*|\le1$. Indeed, test
directions orthogonal to $\nabla W_*$ and then its own direction.
Take $\chi_*=(\nabla S_*\cdot\nabla W_*)/|\nabla W_*|^2$ where the
denominator is positive and zero elsewhere. No convergence of
$\bar q_j$ in slow time is needed.

Passing to the limit in \eqref{e:slowe} and making the fixed linear
spatial change, we find
\[
 \partial_\theta W_*=\dv\bigl((d_0+d_\Delta\chi_*)\nabla W_*\bigr),
 \qquad d_{\min}\le d_0+d_\Delta\chi_*\le d_{\max}.
\]
The reaction disappears because $M_j\rho_j^2\to0$.

Apply the scalar interior H\"older estimate \cite{Moser,LSU} to this bounded
ancient solution on cylinders of radius $R$. On a fixed inner cylinder the
oscillation is at most $CR^{-\nu_{\rm slow}}\|W_*\|_\infty$, for some
$\nu_{\rm slow}>0$. Letting $R\to\infty$ shows that $W_*$ is constant. We retain
the notation $W_*$ for this constant value.

\subsection{Convergence at a prescribed top time}
Space-time convergence alone does not imply convergence on a specified
time slice. We now supply this step, first for $W$ and then for the two
densities.

Let $\eta_{\rm cut}\ge0$ be a smooth compactly supported spatial cutoff.
Subtract $W_*$ times the slow difference equation from the slow entropy
identity, and add the constant $W_*^2/2$ to the entropy. Define
\[
 E_{W,j}(\theta)=\int\eta_{\rm cut}
 \{\tfrac12(W_j-W_*)^2+
       \eps[d_2\ell(U_j)+d_1\ell(V_j)]\}J_j\dd y.
\]
The resulting flux potential is
$k_{\rm s}-W_*(d_0W+d_\Delta S)$, which is bounded. Since dissipation is
nonnegative,
\[
 E_{W,j}(\theta)\le E_{W,j}(\theta_1)
    +C_{\eta_{\rm cut}}(1+M\rho^2)(\theta-\theta_1)
       \quad(\theta_1<\theta\le0).
\]
For fixed $h>0$, strong convergence provides times
$\theta_{1,j}\in[-2h,-h]$ with $E_{W,j}(\theta_{1,j})\to0$.
The terms carrying $\eps$ vanish uniformly. Thus, for any sequence
$h_j\downarrow0$, we may first let $j\to\infty$ and then $h\downarrow0$ to
obtain
\begin{equation}
 \sup_{-h_j\le\theta\le0}
       \int_{D_R}|W_j-W_*|^2J_j\dd y\to0
       \quad\hbox{for every fixed }R.
                                                        \label{e:topW}
\end{equation}
Choose $h_j=K/M_j$ for each fixed $K>0$. This controls the last $K$ units of
fast time below the prescribed top. Since
$P_{\rm sum}^\eps=(S^2-W^2)/2+\eps(d_1U+d_2V)$, \eqref{e:topW}
gives \eqref{e:sumhyp} with $a_0=1/2$ and $b_{\rm fr}=W_*$.
Lemma~\ref{l:fastsum} therefore gives, after extraction,
\[
 (U_j,V_j)^{\mathsf T}\longrightarrow Z_{\rm top}
   =(Z_{{\rm top},1},Z_{{\rm top},2})^{\mathsf T}
\]
strongly on fast cylinders below the top, where $Z_{\rm top}$ is a constant
nonnegative vector.

To recover the densities at the top, take a smooth spatial test function
$\phi$. Move $L_\rho$ onto $\phi$ in each fast equation. Boundedness of the
pressure and source gives a bound $C_\phi$ for the time derivative of
$\int Z_{i,j}\phi J_j\dd y$. Averaging over $[-h,0]$, then letting
$j\to\infty$ and $h\downarrow0$, gives weak convergence at time zero to
$Z_{{\rm top},i}$.

The fast entropy upgrades this to strong convergence. Strong convergence
below the top and uniform continuity of $\ell$ on $[0,1]$ provide a time in
$[-2h,-h]$ at which the cutoff integral of $\ell(U_j)+\ell(V_j)$ differs
by $o(1)$ from the corresponding integral of
$\ell(Z_{{\rm top},1})+\ell(Z_{{\rm top},2})$. The entropy can increase by at most
$C_{\eta_{\rm cut}}h$ between that time and zero. For each positive
$Z_{{\rm top},i}$, the inequality $\ell''(z)=1/z\ge1$ on $(0,1]$ gives
\[
 \ell(z)-\ell(Z_{{\rm top},i})-\log(Z_{{\rm top},i})(z-Z_{{\rm top},i})
       \ge\tfrac12(z-Z_{{\rm top},i})^2.
\]
For a zero $Z_{{\rm top},i}$, weak convergence and $0\le Z_{i,j}^2\le Z_{i,j}$
already imply strong convergence, including convergence of its entropy
integral. Subtract the linear terms for the positive components, take the
upper limit, and send $h\downarrow0$. Both densities converge strongly in
local $L^2$ at the prescribed top.

\paragraph{Uniform small oscillation on all small boxes.}
The preceding argument permits arbitrary centers, radii, and top times in
the stated ranges. Fix any finite $p_{\rm osc}\ge2$. There are numbers
$\omega_j\downarrow0$ such that, for every $x\in\bar\Omega$,
$0<r\le2r_{\log}$, and $t_a\le t'\le t_j$,
\begin{equation}
 \nav{(S,W)(\cdot,t')-\av{(S,W)(\cdot,t')}{D_r(x)}}{p_{\rm osc}}{D_r(x)}
       \le\omega_j. \label{e:spbmo}
\end{equation}
For a pair of functions we sum the two component norms. If this failed,
a sequence of violating slices would admit the constant limits just proved.
Boundedness upgrades strong $L^2$ convergence to convergence in each fixed
finite $L^{p_{\rm osc}}$. This proves \eqref{e:spbmo}. In the next section
all tops lie after $t_b$, so for large $j$ their subboxes lie after $t_a$.

\section{Pure cross-diffusion and the density difference}\label{s:purepoint}
Our aim in this section is to prove $W=o(1)$ uniformly. The estimate for
the total density will be proved in \secname{s:positivepeak}.

For a scalar function on a physical or fast box $Q_r=D_r\times I_r$, put
\begin{equation}
 \begin{aligned}
 O_x(z,r)&=\nav{z-\av{z(\cdot,t)}{D_r}}{p_{\rm osc}}{Q_r},\\
 O_t(z,r)&=\nav{z-\av{z(x,\cdot)}{I_r}}{p_{\rm osc}}{Q_r},\\
 O(z,r)&=\nav{z-\av z{Q_r}}{p_{\rm osc}}{Q_r}.
 \end{aligned}                                                   \label{e:oscdef}
\end{equation}
Fix $p_{\rm osc}>\max(2,n)/\nu_0$, where $\nu_0$ is from Lemma~\ref{l:lin}.
Estimate \eqref{e:spbmo} holds for this exponent.
We apply Lemma~\ref{l:telescoping} at each fixed $j$ after establishing
summability of the oscillations.

\paragraph{A spatial estimate in physical time.}
The following argument covers all $d_1,d_2>0$. On
$Q_r=Q_r^{\rm phys}(x,t')$, with $t'\ge t_b$ and $r\le r_{\log}$, use the smooth means
\[
 \bar S(t)=\int_{D_r}S\varphi_rJ\dd x,\qquad
 \bar W(t)=\int_{D_r}W\varphi_rJ\dd x.
\]
Write $\mathcal O_{\rm s}(r)=O_x(S,r)+O_x(W,r)$ and let $e_{\rm s}(t)$ be
the sum of the normalized spatial $L^{p_{\rm osc}}$ deviations from these means. Then
\[
 \nav{e_{\rm s}}{p_{\rm osc}}{I_r}\le C\mathcal O_{\rm s}(r),
 \qquad e_{\rm s}(t)\le C\omega_j.
\]
Testing \eqref{e:slowe} with $\varphi_r$ and subtracting the pressure at the mean
state gives
\begin{equation}
 |\bar W'|\le Cr^{-2}e_{\rm s}(t)+CM,\qquad
 |\bar S'|\le CMr^{-2}e_{\rm s}(t)+CM.                 \label{e:meander}
\end{equation}
Here $\int L\varphi_r=0$ and the pressure differences are Lipschitz on the bounded
normalized state range. If $|\bar W(t')|\ge\delta_W>0$, then uniformly for $t\in I_r$,
\[
 |\bar W(t)-\bar W(t')|\le C\omega_j+CMr^2=o(1),\qquad
 \bar S(t)\ge|\bar W(t)|\ge\delta_W/2.
\]

In the coordinates $Y_{\rm c}=(S,W)^{\mathsf T}$, the pressure derivative at
$\bar Y_{\rm c}=(\bar S,\bar W)^{\mathsf T}$ and its exact remainder are
\[
 B_r(t)=
 \begin{pmatrix}d_0+M\bar S&d_\Delta-M\bar W\\d_\Delta&d_0\end{pmatrix},
 \qquad R_r=\frac{(S-\bar S)^2-(W-\bar W)^2}{2}.
\]
The nonlinear remainder in the equation is $(MLR_r,0)^{\mathsf T}$.
In the original $(U,V)$ coordinates this matrix is
$D_{\rm lin}+M DP_0(\bar U,\bar V)$, where
$\bar U=(\bar S+\bar W)/2$ and $\bar V=(\bar S-\bar W)/2$.
The quadratic part of the matrix has nonnegative off-diagonal entries
and eigenvalues $0,M\bar S$. Similarity and \eqref{e:eigenorder} give
\[
 d_{\min}\le\lambda_-\le d_{\max},\qquad
 M\bar S+d_{\min}\le\lambda_+\le M\bar S+d_{\max}.
\]
Take the left eigenvectors
\[
 \begin{gathered}
 l_+=(1,\chi_+),\qquad
 \chi_+=\frac{d_\Delta-M\bar W}{\lambda_+-d_0},\\
 l_-=(-\chi_-,1),\qquad
 \chi_-=\frac{d_\Delta}{d_0+M\bar S-\lambda_-}.
 \end{gathered}
\]
The denominators and the gap $\lambda_+-\lambda_-$ are at least
$c_{\delta_W}M$ for large $M$. The entries of $B_r$ and their state
derivatives are $O(M)$, so differentiation of the characteristic
polynomial gives $|D\lambda_\pm|\le C_{\delta_W}M$. The row matrix
and its inverse are bounded, and the quotient rule gives
\[
 |\chi_+|+|D\chi_+|\le C_{\delta_W},\qquad
 |\chi_-|+|D\chi_-|\le C_{\delta_W}/M,
 \qquad
 \frac{|l_+'|}{\lambda_+}+\frac{|l_-'|}{\lambda_-}
       \le C_{\delta_W}(\omega_j/r^2+1).
\]
The derivatives $D$ here are with respect to $(\bar S,\bar W)$.
When $d_\Delta=0$, these formulas give
$\lambda_+=d_0+M\bar S$, $\lambda_-=d_0$,
$l_+=(1,-\bar W/\bar S)$ and $l_-=(0,1)$.

For either row $l=l_\pm$ with eigenvalue $\lambda=\lambda_\pm$,
\[
 (\partial_t-\lambda L)(lY_{\rm c})
 =Ml_1LR_r+l'(Y_{\rm c}-\bar Y_{\rm c})+l'\bar Y_{\rm c}
       +Ml(F_{\rm sum},F_{\rm dif})^{\mathsf T}.
\]
Remove the spatially constant primitive of $l'\bar Y_{\rm c}$.
Lemma~\ref{l:quad}, applied on each spatial slice, gives
$\nav{R_r}{p_{\rm osc}}{Q_r}\le C\omega_j\mathcal O_{\rm s}(r)$.
Since $M|l_1|/\lambda$ is bounded, \eqref{e:forcing} gives this same bound for its
particular solution. For the next source solve
$L\psi_{\rm ell}=l'(Y_{\rm c}-\bar Y_{\rm c})$ with zero boundary values on $D_r$.
The elliptic estimate and \eqref{e:forcing} bound its particular solution by
\[
 Cr^2\nav{(|l'|/\lambda)e_{\rm s}}{p_{\rm osc}}{I_r}
 \le C_{\delta_W}(\omega_j+r^2)\mathcal O_{\rm s}(r).
\]
The bounded reaction contributes at most $C_{\delta_W}Mr^2$ by time integration.
Subtract these particular solutions and apply the spatial estimate of
Lemma~\ref{l:lin} to each homogeneous remainder. The bounded change of basis and
restriction to the smaller box give
\begin{equation}
 \mathcal O_{\rm s}(\vartheta r)
 \le\big[C_{\delta_W}\vartheta^{\nu_0-2/p_{\rm osc}}
       +C_{\delta_W,\vartheta}(\omega_j+r^2)\big]\mathcal O_{\rm s}(r)
       +C_{\delta_W,\vartheta}Mr^2.                   \label{e:slowdec}
\end{equation}

Let $m_{W,r}$ denote the smooth mean of $W$ at radius $r$.
At a common time, the difference of the two means at radii $r,\vartheta r$
and the smaller spatial deviation are bounded by $C_\vartheta e_{\rm s}(t)$.
Insert a time $t_1\in I_{\vartheta r}$, use \eqref{e:meander} at both radii,
and average in $t_1$. Since
\[
 \int_{I_{\vartheta r}}e_{\rm s}(t)\dd t
 \le r^2\vartheta^{2-2/p_{\rm osc}}
                 \nav{e_{\rm s}}{p_{\rm osc}}{I_r},
\]
we obtain
\[
 |m_{W,\vartheta r}(t')-m_{W,r}(t')|
       \le C_\vartheta[\mathcal O_{\rm s}(r)+Mr^2].
\]
Suppose $|W(x,t')|\ge2\delta_W$ along a subsequence.
Such tops lie after $t_b$ for large $j$, since the unscaled solution is bounded
on $[0,t_b]$. The outer mean tends to zero by \eqref{e:outerpure}.
Starting from radius zero, take the first $r_W\le r_{\log}$ such that
$|m_{W,r_W}(t')|=\delta_W$. Every smaller radius satisfies the preceding
threshold condition. Choose $\vartheta$ and then $j$ so that the coefficient in
\eqref{e:slowdec} is at most $1/2$. Lemma~\ref{l:telescoping}, with $\Lambda=M$, yields
\[
 |W(x,t')-m_{W,r_W}(t')|
 \le C_{\delta_W,\vartheta}
             [\mathcal O_{\rm s}(r_W)+Mr_W^2]\longrightarrow0.
\]
This contradicts the lower bound $\delta_W$, because
$\mathcal O_{\rm s}(r_W)\le C\omega_j$ and $Mr_{\log}^2\to0$.
As $\delta_W>0$ was arbitrary,
\begin{equation}
 \eta_j^*:=\sup_{\bar\Omega\times[0,t_j]}|W|\longrightarrow0.
                                                        \label{e:Wsmall}
\end{equation}

Thus \eqref{e:ratio} below holds with $k=1$. For pure cross-diffusion
the next step is \secname{s:positivepeak}.

\section{Integral estimates when a square term is present}\label{s:moment}
Assume both cross coefficients are positive. For the moment estimates
in this section and the small-mass argument in \secname{s:window},
assume $\alpha+\gamma>0$ and order the species so that $\gamma>0$.
If $\alpha,\gamma\ge1$, one can proceed directly to Section~\ref{ss:invariant}.
The bounded-state calculation \eqref{e:shifted} and its local consequence
will also be used when $\alpha=\gamma=0$. Use the fixed densities
$X=(u,v)^{\mathsf T}$ and put $s=u+v$, $S_0=1+s$, $w=u-v$. We prove \eqref{e:moments} with constants uniform over all time
intervals of length at most one.

\subsection{Quadratic entropy and bounded states}
Set
\[
 \mathsf H_0=\begin{pmatrix}1+2\alpha&-1\\-1&1+2\gamma\end{pmatrix},
 \qquad q_2=\tfrac12X^{\mathsf T}\mathsf H_0X.
\]
Then $\det\mathsf H_0=2\alpha+2\gamma+4\alpha\gamma>0$ and
\begin{equation}
 \sy(\mathsf H_0DP_0)
 =2\operatorname{diag}\bigl(\alpha[(1+2\alpha)u+v],
                           \gamma[u+(1+2\gamma)v]\bigr).
 \label{e:quad}
\end{equation}
For $0<\eta_{\log}<\min(1,d_1,d_2)$, let
\[
 g_{\eta_{\log}}(z)=(z+\eta_{\log})\log(z+\eta_{\log})-(z+\eta_{\log}),
 \quad B_{\eta_{\log}}=\operatorname{diag}((u+\eta_{\log})^{-1},
                                         (v+\eta_{\log})^{-1}).
\]
The identity $\det\sy N=\det N-(N_{12}-N_{21})^2/4$ gives
\begin{equation}
 \det\sy(B_{\eta_{\log}}A)
 =\frac{\displaystyle\det A-
     \frac{\eta_{\log}^2(u-v)^2}{4(u+\eta_{\log})(v+\eta_{\log})}}
        {(u+\eta_{\log})(v+\eta_{\log})}.
 \label{e:shifted}
\end{equation}
Its numerator is at least
\[
 d_1d_2+(d_{\min}-\eta_{\log}/4)s>0.
\]
Thus $\sy(B_{\eta_{\log}}A)>0$, uniformly on compact state sets. This
calculation also holds for $\alpha=\gamma=0$.

Choose $L_{\rm ent}$ and then $C_{\rm ent}$ large, and put
\[
 h_2=q_2+L_{\rm ent}[g_{\eta_{\log}}(u)+g_{\eta_{\log}}(v)]+C_{\rm ent}\ge0.
\]
In $\sy(\mathsf H_0A)$ the linear part has diagonal entries
$(1+2\alpha)d_1,(1+2\gamma)d_2$ and off-diagonal entry $-(d_1+d_2)/2$.
For large $s$ the second entry in \eqref{e:quad} grows at least as $cs$.
Thus, by Young's inequality, the first diagonal entry absorbs the mixed
term at a fixed cost in the second direction. Use \eqref{e:shifted} on
the remaining compact set. This gives
\[
 D^2h_2\asymp I_2,\qquad 1+h_2\asymp S_0^2,\qquad
 \sy(D^2h_2 A)\ge c\operatorname{diag}(1+\alpha s,S_0).
\]

\subsection{A common entropy above order two}
Choose $0<\kappa<\min(1,\gamma)$ small, put $\beta=\gamma-\kappa/2$
and set $H=w+4v=u+3v$. For small $\sigma>0$ use
\[
 \widehat h_{\sigma,\alpha}
 =\frac{(w^2+\kappa v^2)^{1+\sigma/2}}{2+\sigma}
   +(\alpha u^2+\beta v^2)H^\sigma,\qquad
 h_{2+\sigma}=\widehat h_{\sigma,\alpha}+K_\sigma h_2.
\]
The homogeneous term equals $q_2$ at $\sigma=0$. Its Hessian on the compact
section $H=1$ converges uniformly to the positive matrix $\mathsf H_0$ in
the original coordinates. Homogeneity gives
$D^2\widehat h_{\sigma,\alpha}\asymp H^\sigma I_2$ away from zero.
For $\sigma>0$ the angular factor extends smoothly to a neighborhood of the
closed quadrant on the unit circle, so the homogeneous term admits a $C^2$
extension at zero. With $K_\sigma\ge1$ we have
\[
 1+h_{2+\sigma}\asymp S_0^{2+\sigma},
 \qquad D^2h_{2+\sigma}\asymp S_0^\sigma I_2 .
\]
We claim that, for a suitable $K_\sigma$,
\begin{equation}
 \begin{aligned}
 \Gamma_\sigma
 &=\sum_i(\partial_iX)^{\mathsf T}D^2h_{2+\sigma}A\partial_iX
       \ge c_\sigma\mathcal D_\sigma,\\
 \mathcal D_\sigma
 &=S_0^\sigma\left[
       (1+\alpha S_0+v^2/S_0)|\nabla w|^2+S_0|\nabla v|^2\right].
 \end{aligned}\label{e:weighted}
\end{equation}
The term $v^2/S_0$ controls the mixed flux in \secname{s:window} even when $\alpha=0$.

\paragraph{The estimate without self-diffusion of the first species.}
In $(w,v)$ coordinates the quadratic and linear diffusion matrices are
\[
 B_\alpha=
 \begin{pmatrix}2\alpha u&2\alpha u-2\gamma v\\
                 v&w+2(1+\gamma)v\end{pmatrix},\qquad
 D_{wv}=\begin{pmatrix}d_1&d_1-d_2\\0&d_2\end{pmatrix}.
\]
These are obtained by applying the same linear change to the states and
the pressures. Write $\mathsf H_{\sigma,\alpha}$ for the Hessian of
$\widehat h_{\sigma,\alpha}$ in these coordinates and
$\mathsf S_{\sigma,\alpha}=\sy(\mathsf H_{\sigma,\alpha}B_\alpha)$.
Work first on $H=1$ with $\alpha=0$. For
$(h_{ij})=\mathsf H_{\sigma,0}$ in $(w,v)$ the diagonal entries are
$1+O(\sigma)$ and $2\gamma+O(\sigma)$. The mixed entry equals
\[
 h_{wv}=\sigma v\left[
   \kappa w(w^2+\kappa v^2)^{\sigma/2-1}
     +\beta\big(2w+4(1+\sigma)v\big)\right].
\]
The last parenthesis is at least $2/3$ since $w\ge-v$ and $H=1$.
The first summand can be negative only for $w<0$, where $v\ge1/4$,
$w^2+\kappa v^2\le1$ and
$\kappa|w|/(w^2+\kappa v^2)\le\sqrt{\kappa}/(2v)\le2\sqrt\kappa$.
Choose $\kappa$ small enough to obtain
$c\sigma v\le h_{wv}\le C\sigma v$, with the upper constant allowed to
depend on this fixed $\kappa$.

With $a_*=w+2(1+\gamma)v\asymp1$, the entries of
$\mathsf S_{\sigma,0}$ satisfy
\[
 \begin{aligned}
 (\mathsf S_{\sigma,0})_{11}&=vh_{wv}\ge c\sigma v^2,\\
 (\mathsf S_{\sigma,0})_{22}&=a_*h_{vv}-2\gamma vh_{wv}\ge c,\\
 2(\mathsf S_{\sigma,0})_{12}
 &=v(h_{vv}-2\gamma h_{ww})+a_*h_{wv}=O(\sigma v).
 \end{aligned}
\]
By Young's inequality, for small $\sigma$ the quadratic form on
$(\xi,\eta)=(\delta w,\delta v)$ is bounded below by
$c(\sigma v^2\xi^2+\eta^2)$.

\paragraph{Adding self-diffusion of the first species.}
Still on $H=1$, the difference
$\mathsf S_{\sigma,\alpha}-\mathsf S_{\sigma,0}$ is polynomial in $\alpha$
with smooth dependence on $\sigma$. At $\sigma=0$, \eqref{e:quad}
identifies its quadratic form exactly. Since $\delta u=\xi+\eta$, we get
\[
 (\xi,\eta)(\mathsf S_{\sigma,\alpha}-\mathsf S_{\sigma,0})
     (\xi,\eta)^{\mathsf T}
 =2\alpha[(1+2\alpha)u+v](\xi+\eta)^2
    +O(\alpha\sigma)(\xi^2+\eta^2).
\]
The error bound follows by differentiating in $\sigma$ on the compact
section, for the fixed coefficients. Since $u+v\ge1/3$ there and
$\xi^2\le2(\xi+\eta)^2+2\eta^2$, the new positive term and a fraction
of $c\eta^2$ absorb the error for small $\sigma$.
Scaling back gives a lower bound
\[
 cH^{1+\sigma}
 \left[\left(\alpha+\sigma v^2/H^2\right)\xi^2+\eta^2\right]
 \quad(H>0)
\]
for the quadratic part. The linear part
$\sy(\mathsf H_{\sigma,\alpha}D_{wv})$ has first diagonal entry
$d_1(\mathsf H_{\sigma,\alpha})_{11}\ge cH^\sigma$
and other entries $O(H^\sigma)$. Completing the mixed square costs at most
$CH^\sigma\eta^2$, absorbed for large $H$. On the remaining compact set
increase $K_\sigma$ using the estimate for $h_2$. This proves
\eqref{e:weighted} for $0<\sigma<\sigma_0$.

\paragraph{Mass interpolation and integration.}
For $z=u$ or $v$, $p_{\rm int}>1$ and $\eta_{\rm int}>0$, the mass bound implies
\begin{equation}
 \int z^{p_{\rm int}}
 \le\eta_{\rm int}\int|\nabla z^{p_{\rm int}/2}|^2
                      +C_{\eta_{\rm int},p_{\rm int}}.
 \label{e:ehr}
\end{equation}
Indeed, failure gives $N_j=\|z_j^{p_{\rm int}/2}\|_2\to\infty$ and
$\varphi_j=z_j^{p_{\rm int}/2}/N_j$ with
\[
 \|\varphi_j\|_2=1,\quad \|\nabla\varphi_j\|_2^2\le\eta_{\rm int}^{-1},
 \quad\int\varphi_j^{2/p_{\rm int}}=N_j^{-2/p_{\rm int}}\int z_j\to0.
\]
Rellich compactness and Fatou's lemma give a zero $L^2$ limit of norm one,
a contradiction in every finite dimension.

For $f_{\rm quad}=f-\operatorname{diag}(r_1,r_2)X$,
\[
 \partial_u\widehat h_{\sigma,\alpha}(1,0)=1+(2+\sigma)\alpha,\qquad
 f_{\rm quad}(1,0)=(-\widehat b_{11},0)^{\mathsf T}.
\]
Continuity and homogeneity therefore give
$D\widehat h_{\sigma,\alpha} f_{\rm quad}\le-cu^{3+\sigma}$
when $v\le\delta_{\rm cone}u$ for a sufficiently small $\delta_{\rm cone}>0$.
The remaining terms are $O(1+s^{2+\sigma}+s^3)$, and outside this cone
$s\le(1+\delta_{\rm cone}^{-1})v$. Consequently
\[
 Dh_{2+\sigma} f\le-c'u^{3+\sigma}+C(1+v^{3+\sigma}).
\]
In particular, only the $v$ moment needs interpolation. Since
$|\nabla v^{(3+\sigma)/2}|^2\le C\mathcal D_\sigma$, testing by
$Dh_{2+\sigma}$ and using \eqref{e:ehr} with $p_{\rm int}=3+\sigma$
absorbs the positive term. To retain a multiple of $\int s^{3+\sigma}$
on the left, apply the same absorption to one extra $\int v^{3+\sigma}$
on the right. Since $h_{2+\sigma}\le C(1+s^{3+\sigma})$, this yields
\[
 \left(\int h_{2+\sigma}\right)'
 +c\int h_{2+\sigma}+c'\int(\Gamma_\sigma+s^{3+\sigma})\le C.
\]
An integrating factor followed by integration over $|I|\le1$ yields
\begin{equation}
 \sup_{t<T_{\max}}\int_\Omega s^{2+\sigma}
 +\sup_{\substack{I\subset[0,T_{\max})\\|I|\le1}}
        \int_I\!\int_\Omega(\Gamma_\sigma+s^{3+\sigma})\le C_\sigma.
 \label{e:moments}
\end{equation}
In particular we have the following bound in either order of the species
whenever $\alpha+\gamma>0$,
\begin{equation}
 \sup_{t<T_{\max}}\int_\Omega s^2+
 \sup_{\substack{I\subset[0,T_{\max})\\|I|\le1}}\int_I\!\int_\Omega|\nabla X|^2\le C .
 \label{e:symmetric}
\end{equation}
Indeed the left side is invariant under interchange, and
\eqref{e:weighted} controls $|\nabla X|^2$ in the order used to prove
\eqref{e:moments}.

\section{Uniform local bounds when one species has small mass}\label{s:window}
Assume first that $\gamma>0$ as in \secname{s:moment}. A negative
moment of one density can grow without bound if that species disappears.
We shall use such moments only while its mass stays above a fixed
threshold. From \eqref{e:moments} we obtain a bound for both densities
when that mass is small, and a positive lower bound for the selected
density at entry. The local estimate below also has a bounded-state
version for arbitrary $\alpha,\gamma\ge0$.

\subsection{From small local oscillation to a pointwise bound}
For the first assertion assume $\gamma>0$ and fix
$0<\sigma<\sigma'<\min(1,\sigma_0)$.
The estimates \eqref{e:moments} hold with either exponent. The second
assertion uses neither exponent.
For a physical backward box $Q_r$, let
\[
 \bar X=(\bar u,\bar v)^{\mathsf T}=\av{X}{Q_r}.
\]
The comparison state $\bar X$ is constant on this box.
Write $d_X=|X-\bar X|$. Define
\[
 \mathcal E_{\bar X}(X)
  =d_X^2+d_X^{2+\sigma}
     +\bigl(|v-\bar v|^2+\alpha d_X^2\bigr)d_X^{1+\sigma}
\]
and set
\[
 \mathfrak e(r)=\left(r^2+\av{\mathcal E_{\bar X}(X)}{Q_r}\right)^{1/2}.
\]
The higher powers in this definition control the flux terms generated by
a spatial cutoff. The term $r^2$ accounts for the rescaled reaction.
The notation $\mathfrak e(r)$ is a local oscillation quantity and is unrelated to
the normalization parameter $\varepsilon=1/M$.

\begin{lemma}\label{l:smallmean}
Suppose $\gamma>0$. For every mean bound $B_{\rm mean}<\infty$
there are constants
$\delta_{\rm osc}(B_{\rm mean})>0$ and $C_{\rm osc}(B_{\rm mean})<\infty$
such that
\[
 |\bar X|\le B_{\rm mean},\qquad
 \mathfrak e(r)\le\delta_{\rm osc}(B_{\rm mean})
 \quad\Longrightarrow\quad
 \|X\|_{L^\infty(Q_{r/4})}
       +r^{1/2}[X]_{1/2;Q_{r/4}}
       \le C_{\rm osc}(B_{\rm mean}).
\]
The constants may also depend on the fixed coefficients, domain,
dimension, and exponent $\sigma$.

If $s\le B_{\rm st}$ is already known on $Q_r$, the same conclusion holds
for all $\alpha,\gamma\ge0$, with constants depending on $B_{\rm st}$,
when $\mathfrak e(r)$ is replaced by
\begin{equation}
 E_{\rm bd}(r)=\bigl(r^2+\nav{X-\bar X}2{Q_r}^{\,2}\bigr)^{1/2}.
 \label{e:bdosc}
\end{equation}
This second assertion requires no moment estimate.
\end{lemma}

For clarity, the seminorm in this statement is the parabolic H\"older
seminorm with exponent $1/2$ and denominator
$(|x-x'|+|t-t'|^{1/2})^{1/2}$.
We first prove an energy estimate and an improvement on a smaller
concentric box. We then iterate the improvement at every point of
$Q_{r/4}$.

\paragraph{Step 1. Local energy relative to the mean.}
The relative entropy is
\[
 \mathcal H_{\rm rel}(X;\bar X)
   =h_{2+\sigma}(X)-h_{2+\sigma}(\bar X)
                    -Dh_{2+\sigma}(\bar X)(X-\bar X).
\]
Taylor's formula and the Hessian bounds in \secname{s:moment} give
\[
 c|X-\bar X|^2
 \le\mathcal H_{\rm rel}(X;\bar X)
 \le C_{B_{\rm mean}}
       \bigl(|X-\bar X|^2+|X-\bar X|^{2+\sigma}\bigr)
 \le C'_{B_{\rm mean}}\mathcal E_{\bar X}(X).
\]
Rescale the box to unit size in space and to unit length in backward
time. Thus $y$ is the spatial coordinate divided by $r$, and
$\theta$ is physical time measured from the top of the box and divided
by $r^2$. We write $X$ for the rescaled density within this calculation.
Its equation is
$X_\theta=L_rP(X)+r^2f(X)$.

Let $\chi_{\rm loc}$ be a smooth cutoff that vanishes on the spatial
sides and at the bottom of the unit box. Test the equation by
$[Dh_{2+\sigma}(X)-Dh_{2+\sigma}(\bar X)]\chi_{\rm loc}^2$.
After integration by parts, the terms are the time derivative of the
relative entropy, the dissipation
$\chi_{\rm loc}^2\Gamma_\sigma$ with rescaled spatial derivatives,
the time-cutoff term, and the spatial-cutoff term containing the row
\[
 \mathcal F_{\rm loc}
   =[Dh_{2+\sigma}(X)-Dh_{2+\sigma}(\bar X)]A(X).
\]
On any bounded state set,
$|\mathcal F_{\rm loc}|\le C_{B_{\rm mean}}|X-\bar X|$ and
$|[Dh_{2+\sigma}(X)-Dh_{2+\sigma}(\bar X)]f(X)|
 \le C_{B_{\rm mean}}|X-\bar X|$.
The constants here also depend on the chosen bounded set.
For large $s$ we work in the coordinates $(w,v)$ of \secname{s:moment}.
Let $R_w,R_v$ denote the differences of the entropy derivatives at
$X$ and at $\bar X$ in these coordinates. The explicit entropy gives
\[
 |R_w|\le C_{B_{\rm mean}} S_0^{1+\sigma},\qquad
 |R_v|\le C_{B_{\rm mean}} S_0^\sigma(1+v+\alpha S_0).
\]
Indeed, at fixed $w$, the derivative of the first homogeneous term
is $\kappa v(w^2+\kappa v^2)^{\sigma/2}$. The derivative of the second
is bounded by $CS_0^\sigma(v+\alpha S_0)$, and the shifted logarithms
contribute $O(\log(2+s))=O_\sigma(S_0^\sigma)$.
In these coordinates the flux row is $(R_w,R_v)(B_\alpha+D_{wv})$, so
\[
 \begin{aligned}
 |(\mathcal F_{\rm loc})_w|
  &\le (d_1+2\alpha u)|R_w|+v|R_v|
   \le C_{B_{\rm mean}} S_0^\sigma(S_0+v^2+\alpha S_0^2),\\
 |(\mathcal F_{\rm loc})_v|
  &\le C(1+v+\alpha S_0)|R_w|+CS_0|R_v|
   \le C_{B_{\rm mean}} S_0^{1+\sigma}(1+v+\alpha S_0).
 \end{aligned}
\]
Dividing the squares by the respective weights of \eqref{e:weighted}
costs at most
\[
 C_{B_{\rm mean}}(S_0^{2+\sigma}+v^2 S_0^{1+\sigma}+\alpha S_0^{3+\sigma})
 \le C'_{B_{\rm mean}}\mathcal E_{\bar X}(X),
\]
since $S_0\asymp d_X$ at large states and
$v^2\le2|v-\bar v|^2+2B_{\rm mean}^2$.

For the reaction, the negative $u^{3+\sigma}$ term obtained in
\secname{s:moment} absorbs the subtracted term
$Dh_{2+\sigma}(\bar X)f(X)=O_{B_{\rm mean}}(1+s^2)$ in the cone
$v\le\delta_{\rm cone}u$. Outside that cone,
$v^2s^{1+\sigma}$ controls $s^{3+\sigma}$.
Combining bounded and large states, the positive part of the relative
reaction is at most
$C_{B_{\rm mean}}(|X-\bar X|+\mathcal E_{\bar X}(X))$.

Apply Young's inequality to absorb half the gradient terms. Define the
normalized deviation
$Y_{\rm osc}=(X-\bar X)/\mathfrak e(r)$.
For each smaller concentric box $Q'$ in the rescaled coordinates,
with spatial base $D'$, the energy inequality yields
\begin{equation}
 \sup_\theta\int_{D'}|Y_{\rm osc}|^2
  +\mathfrak e(r)^{-2}\iint_{Q'}
          \mathcal D_\sigma(X,\nabla_yX)
       \le C_{B_{\rm mean},Q'} .                        \label{e:locmom}
\end{equation}
The metric in the chart is comparable to the Euclidean metric, so it
changes only the fixed constants. The cutoff errors are controlled by
$\iint\mathcal E_{\bar X}/\mathfrak e(r)^2$.
The term linear in $|X-\bar X|$ from the reaction contributes at most
$C_{B_{\rm mean}}r^2/\mathfrak e(r)$. Since $\mathfrak e(r)\ge r$, this quantity is bounded
and tends to zero when $\mathfrak e(r)\to0$.

\paragraph{The bounded-state version of Step 1.}
If $s\le B_{\rm st}$, use
$h_{\rm bd}=g_{\eta_{\log}}(u)+g_{\eta_{\log}}(v)$ in the relative
entropy. By \eqref{e:shifted}, $D^2h_{\rm bd}\asymp I_2$ and
$\sy(D^2h_{\rm bd}A)\ge cI_2$ on this range, including the axes.
The relative entropy is comparable to $d_X^2$. The spatial cutoff
error is at most $C\chi_{\rm loc} d_X|\nabla_y X||\nabla_y\chi_{\rm loc}|$
and the reaction costs at most $Cr^2\chi_{\rm loc}^2d_X$.
Thus \eqref{e:locmom} holds with $\mathcal D_\sigma=|\nabla_y X|^2$
and $E_{\rm bd}$ in place of $\mathfrak e$. In the common argument
below we use the notation $\mathfrak e$ for the appropriate quantity.

\paragraph{Step 2. The equation obtained when the oscillation tends to zero.}
Consider a sequence of boxes with
$\mathfrak e_j=\mathfrak e(r_j)\to0$ and $|\bar X_j|\le B_{\rm mean}$.
Pass to a subsequence for which $\bar X_j\to\bar X_\infty$.
Let $X_j$ denote the rescaled densities and
$Y_{{\rm osc},j}=(X_j-\bar X_j)/\mathfrak e_j$.
The exact quadratic expansion of the pressure gives
\[
 (Y_{{\rm osc},j})_\theta
  =L_{r_j}\bigl[A(\bar X_j)Y_{{\rm osc},j}
                         +\mathfrak e_jP_0(Y_{{\rm osc},j})\bigr]
       +(r_j^2/\mathfrak e_j)f(X_j).
\]
By \eqref{e:locmom}, the quadratic error
$\mathfrak e_jP_0(Y_{{\rm osc},j})$ tends to zero locally in $L^1$.
Also
$|f(X_j)|\le C(1+|\bar X_j|^2+\mathfrak e_j^2|Y_{{\rm osc},j}|^2)$,
and $r_j^2/\mathfrak e_j\le \mathfrak e_j\to0$. Thus the reaction term tends to zero
locally in $L^1$.

To make the time compactness explicit, fix an integer
$k_{\rm test}>n/2+2$ and move $L_{r_j}$ onto smooth spatial test
functions. Their images have supremum norm controlled by their
$H^{k_{\rm test}}$ norm, uniformly in $j$.
Here we use the uniformly Lipschitz chart coefficients.
If $J_j$ is the rescaled volume density, then
$\partial_\theta(J_jY_{{\rm osc},j})$ is bounded locally in
$L^1_\theta H^{-k_{\rm test}}_y$.
Equation \eqref{e:locmom} bounds $J_jY_{{\rm osc},j}$ locally in
$L^2_\theta H^1_y\cap L^\infty_\theta L^2_y$.
Apply \cite[Corollary~4]{Simon} with time exponent $2$ and spatial spaces
$H^1(D')\Subset L^2(D')\hookrightarrow H^{-k_{\rm test}}(D')$, using interior
spatial cutoffs. This criterion allows the $L^1$ bound for the time
derivatives. Since $J_j$ converges uniformly to a positive constant,
$Y_{{\rm osc},j}$ itself converges strongly in local $L^2$ to a limit
$Y_{{\rm osc},*}$.

The $L^\infty_\theta L^2_y$ bound makes the contribution of a thin
time strip near the top uniformly small, so this convergence is also
valid on inner spatial boxes up to the open top.

Move both spatial derivatives onto the test function when passing to
the limit in the equation. The first derivatives of the rescaled
metric are $O(r_j)$. After a fixed linear spatial coordinate change,
the limiting equation is
\[
 (Y_{{\rm osc},*})_\theta
       =A(\bar X_\infty)\Delta Y_{{\rm osc},*}.
\]
Use $h=h_{2+\sigma}$ in the first assertion and $h=h_{\rm bd}$ in the
second. Conjugation by $D^2h(\bar X_\infty)^{1/2}$ makes the symmetric
part of the matrix positive definite by \eqref{e:weighted} or
\eqref{e:shifted}, respectively. Interior derivative estimates are uniform
on the prescribed set of means.
One way to see this is to apply the energy estimate to spatial
difference quotients of every order. The equation then gives the
time derivatives, and Sobolev embedding gives pointwise derivative
bounds. In particular,
\[
 \nav{Y_{{\rm osc},*}
             -\av{Y_{{\rm osc},*}}{Q_\vartheta}}{2}{Q_\vartheta}
       \le C_{B_{\rm mean}}\vartheta
                  \qquad(0<\vartheta<1/8).
\]

\paragraph{Step 3. Vanishing of the higher powers after normalization.}
For \eqref{e:bdosc} there are no higher powers, so we go directly to
Step~4. For the first assertion, strong $L^2$ convergence alone does
not pass all the terms in
$\mathcal E_{\bar X}$ to the limit. We now use \eqref{e:locmom} to
control their large-state tails.
In this paragraph write $X=X_j$ and $\bar X=\bar X_j$.
Apply the same argument to each of the three functions
\[
 g_{\rm tail}=d_X^{1+\sigma/2},\qquad
 g_{\rm tail}=(v-\bar v)d_X^{(1+\sigma)/2},\qquad
 g_{\rm tail}=\sqrt{\alpha}\,d_X^{(3+\sigma)/2}.
\]
Fix $K_{\rm tail}>2B_{\rm mean}+2$.
On $|X-\bar X|>K_{\rm tail}$ the square of the gradient of each
chosen function is bounded by $C_{B_{\rm mean}}\mathcal D_\sigma$.
Indeed, $|\nabla_y d_X|\le C(|\nabla_y w|+|\nabla_y v|)$, so the two
pure powers use $S_0^\sigma(1+\alpha S_0)|\nabla_y X|^2\le C\mathcal D_\sigma$.
For the mixed expression, differentiation gives two contributions
bounded by
\[
 Cs^{1+\sigma}|\nabla_yv|^2
   +C(v^2+B_{\rm mean}^2)s^{\sigma-1}
                     (|\nabla_yw|^2+|\nabla_yv|^2).
\]
The factor $v^2/(1+s)$ in \eqref{e:weighted} controls the mixed term.

Multiply $g_{\rm tail}$ by an inner spatial cutoff and by a smooth
state cutoff that is zero for $|X-\bar X|\le K_{\rm tail}$ and one
for $|X-\bar X|\ge2K_{\rm tail}$. Denote the product by
$\widetilde g_{\rm tail}$.
Equation \eqref{e:locmom} implies
\[
 \iint|\nabla_y\widetilde g_{\rm tail}|^2\le C\mathfrak e_j^2,
 \qquad \iint|\widetilde g_{\rm tail}|^2\le C\mathfrak e_j^2.
\]
For the first inequality, the derivative of the state cutoff is
supported where $g_{\rm tail}$ is bounded, and the derivative of the
spatial cutoff costs at most $C\iint g_{\rm tail}^2\le C\mathfrak e_j^2$.
On each inner time slice, Chebyshev's inequality and the supremum
bound in \eqref{e:locmom} give
$|\operatorname{supp}\widetilde g_{\rm tail}|
 \le C_{K_{\rm tail}}\mathfrak e_j^2$.

Choose a Sobolev exponent $p_{\rm S}>2$ such that
$H^1\hookrightarrow L^{p_{\rm S}}$ on the fixed spatial cube.
H\"older's inequality on the support, followed by the Sobolev
inequality, gives
\[
 \mathfrak e_j^{-2}\iint|\widetilde g_{\rm tail}|^2
 \le C(C_{K_{\rm tail}}\mathfrak e_j^2)^{1-2/p_{\rm S}}
       \mathfrak e_j^{-2}\iint
          \bigl(|\nabla_y\widetilde g_{\rm tail}|^2
                       +|\widetilde g_{\rm tail}|^2\bigr)
 \longrightarrow0 .
\]
For $n>2$ take $p_{\rm S}=2n/(n-2)$. For $n\le2$ one may take
$p_{\rm S}=4$.
On the complementary set $|X-\bar X|\le2K_{\rm tail}$,
$g_{\rm tail}^2/\mathfrak e_j^2$ is bounded by
$C|Y_{{\rm osc},j}|^2$ times a bounded positive power of
$|X-\bar X|$ that tends to zero in measure.
Strong $L^2$ convergence makes $|Y_{{\rm osc},j}|^2$ uniformly
integrable. Thus this complementary contribution also tends to zero.
Each higher-power term in $\mathcal E_{\bar X}$, divided by $\mathfrak e_j^2$,
therefore has vanishing integral on a smaller box.

\paragraph{Step 4. Improve the oscillation and iterate.}
On $Q_\vartheta$, the new mean differs from $\bar X_j$ by
\[
 \delta\bar X_j
      =\av{X_j-\bar X_j}{Q_\vartheta},
 \qquad |\delta\bar X_j|=O_\vartheta(\mathfrak e_j).
\]
The quadratic term is handled by strong $L^2$ convergence. For the
additional powers in the first assertion, use, for $p_{\rm pow}>2$,
$|\xi-\delta\bar X_j|^{p_{\rm pow}}
 \le2^{p_{\rm pow}-1}(|\xi|^{p_{\rm pow}}
                         +|\delta\bar X_j|^{p_{\rm pow}})$.
For the mixed term, use the bound
\[
 C\bigl(|v-\bar v_j|^2+|\delta\bar X_j|^2\bigr)
   \bigl(|X_j-\bar X_j|^{1+\sigma}
                        +|\delta\bar X_j|^{1+\sigma}\bigr).
\]
The mean of $|X_j-\bar X_j|^2$ is $O_\vartheta(\mathfrak e_j^2)$.
Since $1+\sigma<2$, the mean of $|X_j-\bar X_j|^{1+\sigma}$ is
$O_\vartheta(\mathfrak e_j^{1+\sigma})$. Thus the additional mixed terms
are $O_\vartheta(\mathfrak e_j^{1+\sigma})$ after division by
$\mathfrak e_j^2$. In either assertion, Step~2 and the contribution
$\vartheta^2 r_j^2$ of the radius now yield
\[
 \limsup_{j\to\infty}
       \frac{\mathfrak e(\vartheta r_j)^2}{\mathfrak e(r_j)^2}
       \le(1+C_{B_{\rm mean}}^2)\vartheta^2 .
\]
Choose $\vartheta$ so small that the right side is strictly less
than $\vartheta$. A contradiction argument then supplies a threshold
below which
$\mathfrak e(\vartheta r)\le\vartheta^{1/2}\mathfrak e(r)$.

Use this threshold first with mean bound $B_{\rm mean}+1$.
Consecutive means differ by at most $C_\vartheta \mathfrak e(r)$.
If the initial error is sufficiently small, the geometric sum of
these differences stays below one, so every new mean remains in
the set $|\bar X|\le B_{\rm mean}+1$ and the iteration continues.
At each point of $Q_{r/4}$ start with the backward box of radius $r/4$,
which lies in $Q_r$. The shift of its mean is at most $C\mathfrak e(r)$
by volume comparison. The same change-of-mean estimates bound its
starting error by $C\mathfrak e(r)$. We take the original threshold
small enough to include this initial shift in the sum above.
Iteration and summation give, for $0<\rho\le r/4$,
\[
 |X(x,t)-\av{X}{Q_\rho(x,t)}|+
 \nav{X-\av{X}{Q_\rho(x,t)}}2{Q_\rho(x,t)}
 \le C\mathfrak e(r)(\rho/r)^{1/2}.
\]
For intermediate radii compare with the next larger radius in the
iteration, whose volume is at most $C_\vartheta$ times as large.
For nearby points take $\rho$ twice their parabolic distance and
compare the two means on the intersection, which occupies a fixed
fraction of each box. At larger distances use the supremum bound.
This proves both assertions of
Lemma~\ref{l:smallmean}.

\subsection{Time intervals on which negative moments can be started}
We resume the ordering $\gamma>0$ of \secname{s:moment}.
Let $z$ be either active species, so $z=u$ or $z=v$ and
$z>0$ at positive times. Write
$m_z(t)=\int_\Omega z(x,t)\dd x$.
We first consider $T_{\max}=\infty$.
We will prove that there are fixed constants
$\delta_z>0$, $C_z<\infty$, and $l_z>0$ with the following properties for $t\ge4$.
\begin{enumerate}
 \item If $m_z(t)\le\delta_z$, both densities have supremum and
 parabolic H\"older bounds at most $C_z$ on
 $[t-1/4,t+1/4]$.
 \item If $m_z(t)=\delta_z/2$, then
 $\min_{\bar\Omega}z(\cdot,t)\ge l_z$.
 \item On every component interval of
 $\{t>4:m_z(t)>\delta_z/2\}$,
 $\int_\Omega(-\log z)_+\le C_z$, with the same constant for all
 such intervals.
\end{enumerate}
Assertion 1 controls the times of small mass. Assertion 2 provides
the pointwise lower bound at an entry time. Assertion 3 is the
integral estimate used to absorb the negative moments later.

\paragraph{Step 1. A logarithmic estimate.}
Write the scalar equation for the selected species as
$z_t=\Delta(a_zz)+c_zz$.
Here, explicitly,
\[
 \begin{array}{ll}
 a_u=d_1+\alpha u+v,&
 c_u=r_1-\widehat b_{11}u-\widehat b_{12}v,\\
 a_v=d_2+u+\gamma v,&
 c_v=r_2-\widehat b_{21}u-\widehat b_{22}v .
 \end{array}
\]
Thus $a_z\ge d_{\min}$, $|c_z|\le C(1+s)$, and
$\nabla a_z$ is a fixed linear combination of $\nabla u,\nabla v$.
The uniform spatial second moment also gives $|m_z'|\le C$.
Set
$L_z(t)=\int_\Omega-\log z(x,t)\dd x$.
At every positive time, differentiation and integration by parts
give
\begin{equation}
 \begin{split}
 L_z'
   &=-\int_\Omega a_z|\nabla\log z|^2
       -\int_\Omega\nabla a_z\cdot\nabla\log z
       -\int_\Omega c_z\\
   &\le-\tfrac12d_{\min}\int_\Omega|\nabla\log z|^2
               +g_{\log}(t).
 \end{split}                                             \label{e:log}
\end{equation}
The nonnegative function $g_{\log}$ can be chosen as
$C(1+\int_\Omega|\nabla X|^2)$ after using the mass bound.
By \eqref{e:moments}, its integral on every interval of length at
most one has a uniform bound.

Suppose on some interval that $m_z\ge\mu_{\rm mass}>0$.
Let
$E_z=\{x:z(x,t)\ge\mu_{\rm mass}/(2|\Omega|)\}$.
The mass of $z$ outside $E_z$ is at most $\mu_{\rm mass}/2$.
Cauchy--Schwarz and the spatial second-moment bound therefore give
a positive lower bound for $|E_z|$.
The function $h_{z,-}=(-\log z)_+$ is bounded on $E_z$.
Poincar\'e's inequality gives
\[
 |E_z|^{1/2}
       \bigl(\av{h_{z,-}}{\Omega}-\sup_{E_z}h_{z,-}\bigr)_+
 \le\|h_{z,-}-\av{h_{z,-}}{\Omega}\|_{L^2}
 \le C\|\nabla h_{z,-}\|_{L^2}.
\]
Since $L_z\le\int_\Omega h_{z,-}$, \eqref{e:log} implies
\[
 L_z'+c_{\mu_{\rm mass}}(L_z)_+^2
       \le C_{\mu_{\rm mass}}+g_{\log}.
\]
For each $t\ge1$ with $m_z(t)\ge2\mu_{\rm mass}$, the bound on
$|m_z'|$ ensures $m_z\ge\mu_{\rm mass}$ on a fixed preceding interval
$[t_a,t]$ of length $\ell_{\rm win}\in(0,1/2]$ depending only on this
threshold and the fixed data. On this interval subtract from $L_z$
the integral of $C_{\mu_{\rm mass}}+g_{\log}$ starting at $t_a$.
The difference $Y$ satisfies $Y'\le-c_{\mu_{\rm mass}}Y_+^2$.
Integrating the reciprocal while $Y>0$ and using monotonicity gives
\begin{equation}
 L_z(t)\le(c_{\mu_{\rm mass}}\ell_{\rm win})^{-1}
          +\int_{t_a}^t(C_{\mu_{\rm mass}}+g_{\log})\dd t'
       \le C'_{\mu_{\rm mass}}.                          \label{e:riccati}
\end{equation}
Since $\int_\Omega(-\log z)_+\le L_z+\int_\Omega z$, this proves
assertion 3 for any fixed $\delta_z>0$ by taking $\mu_{\rm mass}=\delta_z/4$.

\paragraph{Step 2. Small mass at one time gives small mass nearby.}
If $t_j\to\infty$ and $m_z(t_j)\to0$, then
$m_z\to0$ uniformly on $[t_j-3,t_j+1]$. Indeed, a fixed positive
mass at any $t'_j\in[t_j-3,t_j]$ gives a uniform upper bound for
$L_z(t'_j)$ by \eqref{e:riccati}. Since $L_z'\le g_{\log}$, the
same holds for $L_z(t_j)$, contradicting Jensen's inequality
$m_z(t_j)\ge|\Omega|\exp(-L_z(t_j)/|\Omega|)$.
At later times use $m_z'\le r_+ m_z$.

\paragraph{Step 3. Identify the time-translated limit.}
Translate physical time by $t_j$ and use $t'=t-t_j$ on the
fixed interval $[-3,1]$.
The estimates \eqref{e:moments} give strong compactness locally
in time in $L^2_{t',x}$.
Here are the details of the time compactness.
Test the equations against Neumann eigenfunctions, placing the
Laplacian on the test function. Each of finitely many mode
coefficients is uniformly bounded and has bounded variation in
time, because the pressures and reactions have uniformly bounded
$L^1$ norms. If $\lambda_{N+1}$ is the first omitted positive
Neumann eigenvalue, the squared $L^2$ norm of the remaining modes,
integrated in time, is at most
\[
 \lambda_{N+1}^{-1}\iint|\nabla X|^2 .
\]
It tends to zero as $N\to\infty$.
A diagonal subsequence therefore converges strongly in
$L^2_{t',x}$ on shorter time intervals.
Interpolation with the bounded space-time $L^{3+\sigma'}$ norm
improves this to strong $L^{3+\sigma}$ convergence.

The selected species has limit zero by Step 2.
Denote the limit of the remaining species by $\upsilon_*$.
Passing to the weak equation gives
\begin{equation}
 (\upsilon_*)_{t'}
     =\Delta(d_{\rm rem}\upsilon_*+a_{\rm rem}\upsilon_*^2)
          +r_{\rm rem}\upsilon_*-b_{\rm rem}\upsilon_*^2,
 \qquad d_{\rm rem},b_{\rm rem}>0,\quad a_{\rm rem}\ge0 .
                                                        \label{e:singlelim}
\end{equation}
The constants $d_{\rm rem},a_{\rm rem},r_{\rm rem},b_{\rm rem}$
are the linear diffusion, self-diffusion, growth, and self-competition
coefficients of that remaining species, with $r_{\rm rem}\in\R$.
The boundary condition is zero flux in the weak Neumann formulation.

\paragraph{Step 4. A comparison estimate for the scalar limit.}
Write $Y=\upsilon_*$ and abbreviate its coefficients by $d,a,r,b$.
Choose an $L^2(\Omega)$ Lebesgue time $t'_0\in(-3,-2)$ for $Y$.
Let $Y_\epsilon$ solve \eqref{e:singlelim} with smooth nonnegative
data $e^{\epsilon\Delta_N}Y(t'_0)$ at $t'_0$.
Scalar comparison and parabolic regularity give the smooth solution
on the remaining slab. For every elapsed time $\tau>0$,
\[
 0\le Y_\epsilon(\cdot,t'_0+\tau)
 \le \frac{e^{r_+\tau}}{b\tau},\qquad r_+=\max(0,r_1,r_2).
\]
Indeed, since $r\le r_+$, we can choose a spatially constant upper solution $R$ satisfying
$R'=r_+R-bR^2$, hence $(e^{-r_+\tau}R)'\le-b(e^{-r_+\tau}R)^2$.

To pass this bound to $Y$, put $Z=Y-Y_\epsilon$ and
$\mathcal T=(b-a\Delta_N)^{-1}$, including $\mathcal T=b^{-1}I$
when $a=0$. The difference satisfies
\[
 Z_{t'}=d\Delta_N Z+rZ-(b-a\Delta_N)[(Y+Y_\epsilon)Z].
\]
Testing by $\mathcal T Z$ and setting $E=\int_\Omega Z\mathcal T Z$ gives
\[
 \tfrac12 E'+d\int_\Omega\nabla Z\cdot\nabla\mathcal T Z
        +\int_\Omega(Y+Y_\epsilon)Z^2=r E .
\]
Here $E\ge0$ and the gradient term is nonnegative, since its Neumann
spectral multiplier at eigenvalue $\lambda$ of $-\Delta_N$ is
$\lambda/(b+a\lambda)$. To justify the test, convolve the equation
in time on interior intervals and use spatial heat regularization
$e^{\delta\Delta_N}$ on both sides of the pairing. These operations
commute with $\mathcal T$ and the Neumann Laplacian. They converge
strongly in $L^2_{t'}H^1_x\cap L^3_{t',x}$ on $Z$ and in $L^{3/2}_{t',x}$
on $(Y+Y_\epsilon)Z$, by the bounds inherited from
\eqref{e:moments} and the smoothness of $Y_\epsilon$. Thus all pairings
pass to the limit in distributions in time. Integrate from Lebesgue
times decreasing to $t'_0$ along which $Y\to Y(t'_0)$ in $L^2$.
Since $\|\mathcal T\|_{L^2\to L^2}\le1/b$, the initial energy tends
to zero as $\epsilon\downarrow0$. Multiplying by $e^{-2r(t'-t'_0)}$
and using $(Y+Y_\epsilon)Z^2\ge|Z|^3$ gives $Y_\epsilon\to Y$ strongly
in $L^3$ on every slab $[t'_0,t'_1]$ with $t'_1<1$.
The scalar upper bound therefore passes to $Y$.

On $[-1,1/2]$, the divergence-form
diffusion coefficient $d_{\rm rem}+2a_{\rm rem}\upsilon_*$
is bounded above and below by positive constants, and its
reaction is bounded. Scalar parabolic regularity, after a
slightly earlier waiting time, therefore supplies a uniform
H\"older bound on this slab.

\paragraph{Step 5. Transfer the scalar bound to the translated solutions.}
The limiting pair consists of zero and the bounded H\"older
function $\upsilon_*$, in the appropriate order.
Choose a fixed small radius so that its means and oscillations
satisfy the hypotheses of Lemma~\ref{l:smallmean} with strict
inequalities.
Finitely many boxes, including reflected boundary boxes,
have inner quarters covering
$\bar\Omega\times[-1/4,1/4]$.
Strong $L^{3+\sigma}$ convergence transfers the hypotheses
to the translated two-species solutions on every such box since
the terms in $\mathcal E_{\bar X}$ grow at most as
$3+\sigma$.
The lemma gives uniform supremum and H\"older bounds on this
fixed slab.

If assertion 1 failed for every sufficiently small mass
threshold, we could choose masses tending to zero while the
corresponding norms diverged. By strict positivity on each
compact positive-time interval, a subsequence of those times
would tend to infinity. Steps 2--5 give uniform bounds for
that subsequence, a contradiction. Assertion 1 follows.

\paragraph{Step 6. A pointwise lower bound at an entry time.}
If assertion 2 failed, there would be times $t_j\ge4$ with
$m_z(t_j)=\delta_z/2$ and $\min_{\bar\Omega}z(\cdot,t_j)\to0$.
Translate these times to zero. Assertion 1 and Lemma~\ref{l:pressure}
give uniform $C^{2+\beta,1+\beta/2}$ bounds on a smaller slab about
zero. A subsequence converges in $C^{2,1}$ there to a nonnegative
classical pair. Its selected component still has mass $\delta_z/2$
at zero and vanishes somewhere at that time. It satisfies
\[
 z_t=a_z\Delta z+2\nabla a_z\cdot\nabla z+(\Delta a_z+c_z)z,
 \qquad \partial_\nu z=0 ,
\]
with $a_z\ge d_{\min}$ and bounded coefficients. The strong minimum
principle on the connected domain, with the boundary point lemma at a
boundary zero, forces $z$ to vanish at all earlier times in the slab.
Continuity contradicts its mass at zero.

\paragraph{Finite terminal times.}
If $T_{\max}<\infty$, the later argument needs only a
simpler logarithmic estimate.
Fix $0<t_*<T_{\max}$.
The selected species has a positive minimum at $t_*$,
and only finitely many intervals of length at most one
are required to cover $[t_*,T_{\max})$.
Integrating \eqref{e:log}, and using \eqref{e:moments}
and the mass bound, gives
\begin{equation}
 \sup_{t_*\le t<T_{\max}}
       \int_\Omega(-\log z(t))_+<\infty .
                                                        \label{e:finiteepoch}
\end{equation}
No positive lower bound for the mass at the terminal
time is assumed in this finite-time argument.

\section{Characteristic curves in the density plane}\label{s:composition}
We return to \eqref{e:normalized} with both cross coefficients positive.
The characteristic identities below hold for every $\alpha,\gamma\ge0$.
In particular \secname{s:restart} will use them when both vanish.

The comparison in \secname{s:negative} assumes $\alpha+\gamma>0$.
There we use \eqref{e:symmetric}, which allows either order of the
species, and, when needed, the small-mass conclusions of
\secname{s:window} for the selected species.

\subsection{Derivatives along curves in the density plane}\label{ss:directions}
Let $\mathbf z=(z_1,z_2)^{\mathsf T}$ belong to the open positive quadrant, and let $\delta_{\rm lin}\ge0$.
Define
\[
 A_{\delta_{\rm lin}}(\mathbf z)=DP_0(\mathbf z)+\delta_{\rm lin}D_{\rm lin}.
\]
Its two eigenvalues are denoted by
$\lambda_+(\mathbf z;\delta_{\rm lin})>\lambda_-(\mathbf z;\delta_{\rm lin})$.
Thus $A_1=DP$ in the units of \eqref{e:units}, whereas
$A_\eps=DP^\eps$ after division of the densities by $M$.
We suppress $\mathbf z$ and $\delta_{\rm lin}$ when they are fixed.
The eigenvalue gap is
\[
 g_A=\lambda_+-\lambda_->0.
\]

Write the right eigenvectors in the form
\[
 T_\pm=(1,\zeta_\pm)^{\mathsf T},\qquad
 \zeta_+>0,\quad \zeta_-<0.
\]
A characteristic curve in this proof means a curve in the density plane whose tangent is
one of these right eigenvectors. In particular, a curve tangent to $T_+$ satisfies the ordinary
differential equation $dz_2/dz_1=\zeta_+(z_1,z_2;\delta_{\rm lin})$.
For a differentiable function $h$ of the state, write $D_\xi h=Dh\,\xi$.

\paragraph{The equation for the two slopes.}
Eliminating the eigenvalue from $A_{\delta_{\rm lin}}T_\pm=\lambda_\pm T_\pm$ gives
\begin{equation}
 z_1\zeta^2+
 [(2\alpha-1)z_1+(1-2\gamma)z_2+\delta_{\rm lin}\delta_d]\zeta-z_2=0 .
                                                               \label{e:slopepoly}
\end{equation}
The derivative of the left-hand side with respect to $\zeta$ is $g_A$ at $\zeta_+$
and $-g_A$ at $\zeta_-$. To differentiate a root along its own characteristic, first differentiate
the coefficients in the direction $(1,\zeta)^{\mathsf T}$, keeping $\zeta$ fixed.
This gives
\[
 2\zeta[(\alpha-1)+(1-\gamma)\zeta].
\]
Implicit differentiation of \eqref{e:slopepoly} therefore yields
\begin{equation}
 \begin{aligned}
 D_{T_+}\zeta_+
   &=\frac{2\zeta_+[(1-\alpha)-(1-\gamma)\zeta_+]}{g_A},\\
 D_{T_-}\zeta_-
   &=-\frac{2\zeta_-[(1-\alpha)-(1-\gamma)\zeta_-]}{g_A}.
 \end{aligned}                                                   \label{e:slope}
\end{equation}

\paragraph{Differentiation along a level curve.}
Let $h$ be a twice differentiable function of the state and suppose
$Dh\,A_{\delta_{\rm lin}}=\lambda Dh$ at the state under consideration.
For two state directions $\xi,\eta$ define the symmetric bilinear form
\[
 \mathcal Q_h[\xi,\eta]=Dh\,D^2P_0[\xi,\eta]-\lambda D^2h[\xi,\eta].
\]
If $\mathbf z_t=L(P_0(\mathbf z)+\delta_{\rm lin}D_{\rm lin}\mathbf z)+f$,
expanding both spatial derivatives cancels the terms containing $L\mathbf z$ and gives
\begin{equation}
 (\partial_t-\lambda L)h(\mathbf z)
 =Dh\,f+\sum_{i,j}G^{ij}\mathcal Q_h[\partial_i\mathbf z,\partial_j\mathbf z].
 \label{e:chain}
\end{equation}
Suppose the row identity holds along a level curve tangent to the right
eigenvector $T_{\rm char}$ with eigenvalue $\lambda_{\rm char}$.
Differentiate the identity along the curve and apply the resulting row to
$T_{\rm char}$. Since $Dh\,T_{\rm char}=0$, this gives
\[
 \mathcal Q_h[T_{\rm char},T_{\rm char}]
 =-\lambda_{\rm char}D^2h[T_{\rm char},T_{\rm char}].
\]

\subsection{An invariant region when both coefficients are at least one}
\label{ss:invariant}
Assume $\alpha,\gamma\ge1$. We work in the fixed units of \eqref{e:units}.
Put $m_{\rm sl}=-\zeta_-(u,v;1)$. By \eqref{e:slopepoly} it is the positive root of
\[
 u m(m-2\alpha+1)+v[(2\gamma-1)m-1]-\delta_dm=0.
\]
At $c_0=1/[2(2\gamma-1)]$ and $C_0=2(2\alpha-1)$ the left-hand side is
strictly negative and strictly positive, respectively, whenever $u+v$ is
large. The root between these values is simple, also on the axes, and hence
depends smoothly on $(u,v)$ there.

For large $R$, solve $g'=-m_{\rm sl}(u,g)$ from $g(0)=R$ until $g=0$.
Indeed, $R-C_0u\le g(u)\le R-c_0u$ implies $u+g(u)\ge R/C_0$ while
$g\ge0$, so the slope bounds persist up to the horizontal axis.
By \eqref{e:slope},
\[
 g''=-2m_{\rm sl}[(\alpha-1)+(\gamma-1)m_{\rm sl}]/g_A\le0.
\]
Choose $R$ so large that the initial states lie strictly below this
graph and the reaction estimate below is strictly negative on it.
Both active densities are positive at positive times, so neither
endpoint can be a first contact. At such a contact $h=v-g(u)$ has
spatial maximum zero,
$\nabla v=g'\nabla u$, and $Dh$ is a left eigenvector for $\lambda_+$.
Thus \eqref{e:chain} and the tangential identity give
\begin{equation}
 (\partial_t-\lambda_+\Delta)h
 =\lambda_-g''|\nabla u|^2+m_{\rm sl}f_1+f_2<0 . \label{e:curvecontact}
\end{equation}
In fact $m_{\rm sl}f_1+f_2\le C(u+v)-c(u+v)^2$ by \eqref{e:units} and
the two slope bounds. This contradicts first contact, also at the boundary
since $\partial_\nu h=0$. The region below the graph is bounded.

\section{Comparing the two densities near a large maximum}\label{s:negative}
Suppose $\alpha+\gamma>0$ and order the species so that $0\le\gamma<1$.
Use the first hitting times of \secname{s:pre}, and write $M=M_j$.
Thus $u+v\le M$ up to $t_j$. We prove the following one-sided estimate
in the fixed units of \eqref{e:units}.

\begin{proposition}\label{p:composition}
Let $k=(1-\alpha)_+/(1-\gamma)$. Along every such first hitting sequence,
\begin{equation}
 \sup_{\bar\Omega\times[0,t_j]}(v-ku)_+/M_j\longrightarrow0 .
 \label{e:composition}
\end{equation}
\end{proposition}

We use a scalar function which is constant along the positive
characteristics. A large value of $v-ku$ forces a large value of this
function. We shall rule out the latter by the contact estimate
\eqref{e:abpnew}. The only additional estimate needed when $\gamma\ge1/2$
is an integral bound near $u=0$.

\subsection{A scalar function constant along the positive characteristics}
Write $B_0=2\gamma-1$, $Y_0=1+v$ and $\zeta=\zeta_+(u,v;1)$.
For $r\ge0$ set
\[
 D_c(r)=1+B_0r,\quad R_c(r)=r(r+2\alpha-1),\quad
 N_c(r)=R_c(r)-rD_c(r)=r[(1-B_0)r-2(1-\alpha)].
\]
The slope equation is $uR_c(\zeta)-vD_c(\zeta)+\delta_d\zeta=0$.
Although $D_c$ can change sign, $N_c$ is strictly positive on $(k,\infty)$.
For $r>k$ define
\[
 \psi(r)=\exp\left(\int_{k+1}^r\frac{D_c(t)}{N_c(t)}\dd t\right),
 \qquad H_c(r)=\int_k^r\frac{t\psi(t)}{N_c(t)}\dd t .
\]
Both functions extend continuously by zero at $k$. Indeed $D_c(k)>0$.
For $B_0<0$ and $k>0$ this follows from
$D_c(k)=[\gamma+(1-2\gamma)\alpha]/(1-\gamma)$ and $\alpha+\gamma>0$.
At a simple zero of $N_c$, $\psi(r)\asymp(r-k)^{D_c(k)/N_c'(k)}$.
At a double zero ($\alpha=1$, $k=0$), $\psi$ is a constant times
$r^{B_0/(1-B_0)}\exp[-1/((1-B_0)r)]$. These bounds also give convergence
of the integral for $H_c$.
This is where the assumption $\alpha+\gamma>0$ enters. In pure
cross-diffusion $k=1$ and $D_c(k)=0$, so $\psi$ has a positive limit
at $k$ and the integral for $H_c$ diverges logarithmically at its lower
endpoint. Sections~\ref{s:pureslow} and~\ref{s:purepoint} instead use
the equation for the difference.

For $u,v>0$ put
\begin{equation}
 I_c(u,v)=\max_{r\ge k}\{\psi(r)(v-ru)-\delta_d H_c(r)\}.
 \label{e:envelope}
\end{equation}
The derivative of the expression in braces for $r>k$ is
\[
 -\frac{\psi(r)}{N_c(r)}[uR_c(r)-vD_c(r)+\delta_dr].
\]
The bracket is a quadratic with positive leading coefficient and
negative constant term. Its positive root is $\zeta$. Thus the maximum
is attained at $\max(k,\zeta)$, and $I_c=0$ precisely when $\zeta\le k$.
The function $I_c$ is continuous in the open quadrant and smooth wherever positive.

On this last set evaluate $R_c,D_c,N_c,\psi$ at $\zeta$, and write
$\mathsf r_c=(-R_c,D_c)$. Implicit differentiation of the slope equation
gives $D\zeta=\mathsf r_c/g_A$. The derivative in $r$ vanishes at the maximum,
so differentiation of \eqref{e:envelope} twice gives
\begin{equation}
 DI_c=\psi(-\zeta,1),\qquad DI_c A=\lambda_-DI_c,\qquad
 D^2I_c=\frac{\psi}{g_A N_c}\mathsf r_c^{\mathsf T}\mathsf r_c .
 \label{e:invar}
\end{equation}
Here the row $DI_c$ annihilates $T_+$. Set
$\mu_c=(\zeta-1)^2+2\alpha(1+B_0)\zeta$.
Expanding the two squares below and using $N_c=R_c-\zeta D_c$ gives
\[
 DI_c D^2P_0[\xi,\xi]
 =\frac{\psi}{N_c}\left[\mu_c(\xi_2-\zeta\xi_1)^2-(\mathsf r_c\xi)^2\right].
\]
Since $g_A+\lambda_-=\lambda_+$, we conclude that
\begin{equation}
 \mathcal Q_{I_c}[\xi,\xi]=
 \frac{\mu_c}{\psi N_c}(DI_c\xi)^2
 -\frac{\lambda_+\psi}{g_A N_c}(\mathsf r_c\xi)^2 . \label{e:invQ}
\end{equation}
Only the first square needs an upper bound at a contact point.

To see why $I_c$ suffices, fix $\eta>0$. If $v-ku\ge\eta M$, testing
\eqref{e:envelope} with $r=k+\eta/2$ gives
\begin{equation}
 I_c\ge(\eta M/2)\psi(k+\eta/2)-|\delta_d|H_c(k+\eta/2)
       \ge c_\eta M \label{e:largeI}
\end{equation}
for all large $M$. Conversely, on $I_c\ge\delta M/2$ for fixed $\delta>0$,
we have $\zeta\ge\zeta_0(\delta)>k$. This follows from
$I_c\le M\psi(\zeta)+|\delta_d|H_c(\zeta)$ and continuity at $k$.

\subsection{Negative moments near the vertical axis}

\paragraph{Choice of the time interval.}
When $B_0<0$, fix $0<t_*<T_{\max}$ and take $I_*=[t_*,t_j]$,
$t_{\rm in}=t_*$. The solution is bounded on $[0,t_*]$, and $u$ has
a positive minimum at $t_*$. No logarithmic estimate or negative
moment is needed in this case. One may proceed to
Section~\ref{ss:contactlayer}.

Suppose $0\le B_0<1$. If $T_{\max}<\infty$, take the same interval and
use \eqref{e:finiteepoch}. If $T_{\max}=\infty$, take the closure
of any component of $\{t>4:\int_\Omega u>\delta_u/2\}$ meeting
$(4,t_j]$, truncated at $t_j$. Outside these intervals both densities
are uniformly bounded by \secname{s:window} and the bound on $[0,4]$.
At the left endpoint $t_{\rm in}>4$ the mass equals $\delta_u/2$,
so assertions 1 and 2 of that section apply. For $t_{\rm in}=4$ use
positivity and continuity at this fixed time. Together with assertion 3
in the infinite-time case this gives
\begin{equation}
 \begin{gathered}
 u(\cdot,t_{\rm in})\ge u_{\min}^{\rm in}>0,\qquad
 u(\cdot,t_{\rm in})+v(\cdot,t_{\rm in})\le C_0,\\
 \sup_{t\in I_*}\int_\Omega(-\log u(t))_+\le C_0 .
 \end{gathered}                                                   \label{e:startJ}
\end{equation}
The constants are independent of $j$ and of the chosen interval.
In the finite-time alternative they may depend on $T_{\max}$.
The symmetric bounds in \eqref{e:symmetric}
hold on every subinterval of $I_*$ of length at most one.

We prove \eqref{e:invm} for $0\le B_0<1$ with one choice of weight.

Choose a small constant $\kappa_0>0$ and then a large integer $m$. Define
\[
 \beta_m=B_0+\frac1m,\qquad
 p_m=m(1/\beta_m-1),\qquad x_m=\beta_m v-\delta_d,\qquad
 R_m=x_m^2+\frac{\kappa_0\beta_m}{m}.
\]
Take $m$ large enough that $0<\beta_m<1$ and $p_m\ge2(n+1)$.
Both $\kappa_0$ and $m$ will be fixed independently of $M$.
Our weight is
\[
 \phi_m(v)=R_m^{m/(2\beta_m)},\qquad h_m(u,v)=u^{-m}\phi_m(v).
\]
For this fixed $m$, $R_m\asymp Y_0^2$ and
$\phi_m\asymp Y_0^{p_m+m}$. In particular $h_m\asymp Y_0^{p_m}$ where
$u\asymp Y_0$. The small increase from $B_0$ to $\beta_m$ will also
control the integral defining $H_c$ at large slopes.

\paragraph{Step 1. Positivity of the diffusion close to the vertical axis.}
We first work where $u/Y_0$ is small.
Introduce the diagonal matrix $D_Y=\operatorname{diag}(u,Y_0)$ and the normalized Hessian
\[
 \mathsf K_m
 =h_m^{-1}D_YD^2h_mD_Y
 =\begin{pmatrix}
    m(m+1)&-mY_0\phi_m'/\phi_m\\
    -mY_0\phi_m'/\phi_m&Y_0^2\phi_m''/\phi_m
   \end{pmatrix}.
\]
At the point $(0,v)$, the diagonal diffusion rates are
$a_{1,\rm ax}=d_1+v$ and $a_{2,\rm ax}=d_2+(1+B_0)v$.
Separating the value on the axis gives
\[
 Y_0^{-1}D_Y^{-1}AD_Y
 =\underbrace{\begin{pmatrix}a_{1,\rm ax}/Y_0&1\\0&a_{2,\rm ax}/Y_0\end{pmatrix}}_{A_{\rm ax}}
   +\begin{pmatrix}2\alpha u/Y_0&0\\uv/Y_0^2&u/Y_0\end{pmatrix}.
\]
Every entry of the last matrix is bounded by a constant times $u/Y_0$.
It is therefore enough to obtain a uniform positive lower eigenvalue for
$\sy(\mathsf K_mA_{\rm ax})$.

Define
\[
 \ell_m(v)=\frac{\phi_m'(v)}{(m+1)\phi_m(v)}.
\]
Direct calculation gives
\[
 \det\mathsf K_m=m(m+1)^2Y_0^2(\ell_m'+\ell_m^2)
\]
and
\[
 (\mathsf K_mA_{\rm ax})_{12}-(\mathsf K_mA_{\rm ax})_{21}
       =m(m+1)[1+(a_{1,\rm ax}-a_{2,\rm ax})\ell_m].
\]
For a real two-by-two matrix, the determinant of its symmetric part equals its determinant
minus one quarter of the square of the difference of its off-diagonal entries.
Using this identity, we find
\[
 \frac{\det\sy(\mathsf K_mA_{\rm ax})}{m(m+1)^2a_{1,\rm ax}a_{2,\rm ax}}
 =\ell_m'+\ell_m^2
      -\frac{m[1+(a_{1,\rm ax}-a_{2,\rm ax})\ell_m]^2}{4a_{1,\rm ax}a_{2,\rm ax}}.
\]

Put $\vartheta_m=m/(m+1)$. Since $\ell_m=\vartheta_m x_m/R_m$ and
$a_{1,\rm ax}-a_{2,\rm ax}=-x_m+v/m$, we have
\[
 \begin{aligned}
 R_m^2(\ell_m'+\ell_m^2)
   &=\vartheta_m\kappa_0\beta_m^2/m+
                 \vartheta_m(\vartheta_m-\beta_m)x_m^2,\\
 R_m[1+(a_{1,\rm ax}-a_{2,\rm ax})\ell_m]
   &=\kappa_0\beta_m/m+(1-\vartheta_m)x_m^2+\vartheta_m v x_m/m .
 \end{aligned}
\]
Multiply the determinant identity by $R_m^2$.
Since $1+v^2+x_m^2\le C a_{1,\rm ax}a_{2,\rm ax}$, the term subtracted is at most
$C(\kappa_0^2\beta_m^2+x_m^2)/m$, with $C$ independent of $m,\kappa_0$.
First take $C\kappa_0\le1/4$. Then increase $m$ so that
$\vartheta_m-\beta_m\ge(1-B_0)/2$ and $C/m\le(1-B_0)/8$.
It follows that
\[
 \frac{R_m^2\det\sy(\mathsf K_mA_{\rm ax})}{m(m+1)^2a_{1,\rm ax}a_{2,\rm ax}}
 \ge\frac{\kappa_0\beta_m^2}{4m}+\frac{1-B_0}{8}x_m^2
 \ge c_m R_m .
\]

Because $a_{1,\rm ax}a_{2,\rm ax}/R_m$ has a positive lower bound,
$\det\sy(\mathsf K_mA_{\rm ax})$ is uniformly positive.
Its first diagonal entry is $m(m+1)a_{1,\rm ax}/Y_0>0$.
For this fixed $m$, both $\mathsf K_m$ and $A_{\rm ax}$ have bounded norm since
$Y_0|\phi_m'|/\phi_m$ and $Y_0^2|\phi_m''|/\phi_m$ are bounded.
The positive determinant and the bounded norm give a uniform positive lower eigenvalue.

Choose $\eta_0>0$ so small that the perturbing matrix loses at most half this lower bound
whenever $u/Y_0\le2\eta_0$.
Undoing the diagonal change of variables yields, for every state direction
$\xi=(\xi_1,\xi_2)^{\mathsf T}$,
\begin{equation}
 \xi^{\mathsf T}D^2h_mA\,\xi
 \ge c_mh_mY_0
       \left[\left(\frac{\xi_1}{u}\right)^2+
             \left(\frac{\xi_2}{Y_0}\right)^2\right]
 \qquad (u/Y_0\le2\eta_0).
                                                               \label{e:axisH}
\end{equation}

\paragraph{Step 2. Introduce a cutoff and estimate its errors.}
Let $\chi_0$ be smooth, with $0\le\chi_0\le1$, equal to one on $[0,\eta_0]$
and zero on $[2\eta_0,\infty)$.
Set
\[
 H_m=\chi_0(u/Y_0)^2h_m,\qquad
 g_m=\sqrt{Y_0H_m},\qquad E_m(t)=\int_\Omega H_m(u(x,t),v(x,t))\,\dd x.
\]
On $u/Y_0\le\eta_0$, inequality \eqref{e:axisH} controls $|\nabla g_m|^2$.
To see this, differentiate $g_m=\sqrt{Y_0h_m}$ there and use
$Y_0|(\log\phi_m)'|\le C_m$.
The positive part of its reaction contribution is at most $C_mY_0h_m$, since
$|f_1|\le CuY_0$ and $|f_2|\le CY_0^2$ in this region.

The derivatives of the cutoff occur only where
$\eta_0\le u/Y_0\le2\eta_0$.
On this set $u\asymp Y_0$, and each differentiation of $\chi_0(u/Y_0)$ costs one factor
$Y_0^{-1}$. Differentiating the explicit weight therefore gives
\[
 |D^iH_m|\le C_mY_0^{p_m-i}\quad(0\le i\le2),\qquad
 |\nabla g_m|^2\le C_mY_0^{p_m-1}|\nabla X|^2.
\]
Thus the diffusion error is at most
$C_mY_0^{p_m-1}|\nabla X|^2$, and the reaction error is at most
$C_mY_0^{p_m+1}$.
Multiply the equations by $DH_m$ and integrate over $\Omega$.
The boundary terms vanish because the pressure flux is zero.
Using $Y_0\le1+M$ and \eqref{e:symmetric}, we obtain
\[
 \begin{gathered}
 E_m'(t)+c_m\int_\Omega|\nabla g_m|^2
       \le C_m\int_\Omega g_m^2+e_m(t),\\
 e_m(t)\ge0,\qquad
 \int_Ie_m(t)\,\dd t\le C_m(1+M)^{p_m-1}
       \quad(I\subset I_*,\ |I|\le1).
 \end{gathered}
\]
For example,
$Y_0^{p_m+1}\le(1+M)^{p_m-1}Y_0^2$.
This is the source of the exponent $p_m-1$ in the error estimate.

\paragraph{Step 3. Use the logarithmic integral to obtain a bound on long intervals.}
The weight satisfies
\[
 \log(1+g_m)\le
 C_m[1+(-\log u)_++\log(1+v)].
\]
The integral of the right-hand side is bounded by \eqref{e:startJ} and the mass estimate.
Consequently, at each time,
\[
 |\{g_m>K_{\rm neg}\}|
       \le\frac{C_m}{\log(1+K_{\rm neg})}.
\]
Choose the Sobolev exponent $p_{\rm S}>2$ used in \secname{s:window}, and put
$z_{\rm neg}=(g_m-K_{\rm neg})_+$.
H\"older's inequality and Sobolev's inequality give
\[
 \int_\Omega z_{\rm neg}^2
 \le C|\{g_m>K_{\rm neg}\}|^{1-2/p_{\rm S}}
       \left(\int_\Omega z_{\rm neg}^2+
                        \int_\Omega|\nabla g_m|^2\right).
\]
Choose $K_{\rm neg}$ large, move the first term on the right to the left,
and use $g_m\le K_{\rm neg}+z_{\rm neg}$.
For every prescribed $\eta_{\rm S}>0$, this proves
\[
 \int_\Omega g_m^2
       \le\eta_{\rm S}\int_\Omega|\nabla g_m|^2+C_{\eta_{\rm S}}.
\]
Since $E_m\le\int g_m^2$, choosing $\eta_{\rm S}$ sufficiently small in the preceding
energy inequality yields
$E_m'+E_m\le C+e_m$.
The entry value $E_m(t_{\rm in})$ is bounded by \eqref{e:startJ}.
To obtain a bound independent of the length of $I_*$, integrate with
the factor $e^{-(t-t')}$ and split $[t_{\rm in},t]$ into
$[t-i-1,t-i]\cap[t_{\rm in},t]$, $i=0,1,\ldots$, and use $e^{-(t-t')}\le e^{-i}$ there.
The geometric sum and the unit-interval estimate on $e_m$ imply
\begin{equation}
 \sup_{t\in I_*}
   \left(E_m(t)+\int_\Omega u(t)^{-m}\right)
       \le C_m(1+M)^{p_m-1}.
                                                               \label{e:invm}
\end{equation}
For the second term, note that $\phi_m$ has a strictly positive lower bound.
On $u/Y_0\le\eta_0$, $H_m=h_m$ therefore controls $u^{-m}$.
Outside that region $u\ge\eta_0Y_0\ge\eta_0$, so $u^{-m}$ is already bounded.
No pointwise lower bound for $u$ inside $I_*$ is asserted or needed.

\subsection{Excluding a first crossing}\label{ss:contactlayer}
We return to the full range $-1\le B_0<1$. Set
\[
 (p,b_{\rm wt})=
 \begin{cases}
 (2(n+1),0),&B_0<0,\\
 (p_m,\beta_m/(1-\beta_m)),&B_0\ge0,
 \end{cases}
 \qquad
 \mathcal W_M=\frac{Y_0}{M}\left(1+\frac{Y_0}{u}\right)^{b_{\rm wt}} .
\]
We first record the small quantity in the proof,
\begin{equation}
 \sup_{t\in I_*}\int_\Omega\mathcal W_M^p\le C/M . \label{e:Wmoment}
\end{equation}
Indeed $\int Y_0^p\le C(1+M)^{p-2}$ by \eqref{e:symmetric}.
When $B_0\ge0$, $pb_{\rm wt}=m$ and $p+m=m/\beta_m$.
On $u/Y_0\le\eta_0$ we therefore have
$M^p\mathcal W_M^p\le C(Y_0^p+H_m)$, and elsewhere $CY_0^p$ suffices.
Now use \eqref{e:invm}.

Fix $\delta>0$ and work where $\delta M/2\le I_c\le\delta M$.
Constants in the rest of the proof may depend on $\delta$.
Since $\zeta\ge\zeta_0>k$, $N_c(\zeta)\asymp\zeta^2$.
Also $\zeta+2\alpha-1\ge c(1+\zeta)$, since
$k+2\alpha-1=D_c(k)>0$ for $k>0$ and $\alpha\ge1$ for $k=0$.
The slope equation yields
\begin{equation}
 (\zeta+2\alpha-1)u=(\zeta^{-1}+B_0)v-\delta_d,\qquad
 (1+\zeta)u\le CY_0 . \label{e:slopelayer}
\end{equation}

\paragraph{The size of the characteristic function.}
We claim that on this set
\begin{equation}
 \frac{Y_0\psi}{M}+\frac{M}{Y_0\psi}\le C\mathcal W_M,
 \qquad \mathcal W_M\ge c>0. \label{e:layerpsi}
\end{equation}
Write $a=B_0/(1-B_0)$. Since $D_c(r)/N_c(r)=a/r+O(r^{-2})$ at infinity,
$\psi(\zeta)\asymp(1+\zeta)^a$ for $\zeta\ge\zeta_0$.
If $B_0<0$, then $\psi$ and $H_c$ are bounded there, since
$H_c'(r)=O(r^{a-1})$ at infinity. Thus $v\psi\ge\delta M/2-C$,
which proves \eqref{e:layerpsi} in this range.

For $B_0\ge0$ we have $b_{\rm wt}>a\ge0$ by the choice of $\beta_m$.
Integrating $H_c'(r)\le C(1+r)^{(a+b_{\rm wt})/2-1}$ for $r\ge\zeta_0$
gives
\[
 \psi+H_c^2/\psi\le C(1+\zeta)^{b_{\rm wt}}.
\]
In particular when $B_0=0$, $\beta_m=1/m$, $p_m=m(m-1)$ and
$b_{\rm wt}=1/(m-1)>0$. This positive power controls the square
of the logarithmic growth of $H_c$.
Use $M\le C(Y_0\psi+H_c)$ and square to obtain
\[
 \frac{M}{Y_0\psi}
 \le \frac{C}{M}\left(Y_0\psi+\frac{H_c^2}{Y_0\psi}\right)
 \le \frac{CY_0}{M}(1+\zeta)^{b_{\rm wt}}\le C\mathcal W_M
\]
by \eqref{e:slopelayer}. The first term of \eqref{e:layerpsi} obeys the
same bound. Their product is one, proving the lower bound.

\paragraph{The reaction and the positive square.}
We have $\lambda_+\le CY_0$ by \eqref{e:slopelayer} and
$\lambda_-\ge d_{\min}$ by \eqref{e:eigenorder}. In addition,
\[
 1+u^2+\gamma Y_0^2\le C\lambda_-Y_0 .
\]
Indeed \eqref{e:A} controls $\alpha u^2+\gamma v^2$ by
$\lambda_+\lambda_-$. If $\alpha=0$, then $\gamma>0$ and $u\le CY_0$.
Rearrange the slope equation as
\[
 \zeta u+(1-\zeta^{-1})v=(1-2\alpha)u+2\gamma v-\delta_d.
\]
For $\zeta\ge1$ this gives $\zeta u\le u+2\gamma v+|\delta_d|$, and
the same bound holds for $\zeta<1$. Substitution back gives
$Y_0|1-\zeta^{-1}|\le C(1+u+\gamma v)$. We obtain
\[
 \begin{aligned}
 \mu_c/N_c&\le C[(1-\zeta^{-1})^2+\gamma]\le C\lambda_-/Y_0,\\
 f_2-\zeta f_1&\le r_+v-b_*v^2+C\zeta u(1+u+v)
      \le C[1+(\zeta u)^2]\le C\lambda_-Y_0 .
 \end{aligned}
\]
In the second line we used $u\le\zeta u/\zeta_0$ and absorbed the terms
linear in $v$ into $b_*v^2$. Consequently \eqref{e:layerpsi} gives
\begin{equation}
 M^{-1}DI_c f\le C\lambda_-\mathcal W_M,\qquad
 \frac{M\mu_c}{\psi N_c}\le C\lambda_-\mathcal W_M . \label{e:commoncontact}
\end{equation}

\begin{proof}[Proof of Proposition~\ref{p:composition}]
If the assertion fails, \eqref{e:largeI} gives $I_c\ge c_\eta M$ at
some point of an interval $I_*$ along a subsequence. At every entry
$u$ has a fixed positive lower bound and $u+v$ is bounded. The quadratic
formula for $\zeta$ thus gives an upper bound independent of $M$,
even as $v$ tends to zero. The same holds for $I_c$ by \eqref{e:envelope}.
Choose $0<\delta<c_\eta$ and let $t_{\rm hit}$ be the first time in this
interval at which the spatial maximum of $I_c$ equals $\delta M$.
Use the time slab $J=[\max(t_{\rm in},t_{\rm hit}-1),t_{\rm hit}]$ and put
\[
 H_{\rm test}=(I_c/M-\delta/2)_+-b(t_{\rm hit}-t),\qquad
 b=\begin{cases}\delta/2,&|J|=1,\\0,&|J|<1.\end{cases}
\]
It is nonpositive initially and reaches $\delta/2$ at the top.
Where it is positive, $I_c$ lies in the range of \eqref{e:commoncontact}.
At the contact points of \eqref{e:abpnew}, $|\nabla(I_c/M)|\le C$.
Drop the nonpositive square in \eqref{e:invQ}. Using \eqref{e:chain}
and \eqref{e:commoncontact} we find
\[
 (\partial_t-\lambda_-L)H_{\rm test}
 \le b+M^{-1}DI_cf+\frac{M\mu_c}{\psi N_c}|\nabla(I_c/M)|^2
 \le C\lambda_-\mathcal W_M .
\]
The gradient norm here uses the local metric. On the contact set
$\mathcal W_M\ge c>0$ by \eqref{e:layerpsi}, so the extra term
$C\lambda_-$ in \eqref{e:abpnew} is also bounded by
$C'\lambda_-\mathcal W_M$. Since $p\ge2(n+1)$,
\eqref{e:abpnew} and H\"older's inequality on $\Omega\times J$ imply
\[
 0<c\le C\iint\lambda_-\mathcal W_M^{n+1}
 \le C\|\lambda_-\|_{L^2}\|\mathcal W_M\|_{L^p}^{n+1}
 \le CM^{-(n+1)/p}.
\]
The last line follows from $\lambda_-\le C(1+s)$, \eqref{e:symmetric}
and \eqref{e:Wmoment}. This is a contradiction.
\end{proof}

\section{Excluding a large maximum by the total pressure}\label{s:positivepeak}
We now combine the estimates for the different coefficients.
Both cross coefficients are positive. The invariant region of
Section~\ref{ss:invariant} already gives the bound when $\alpha,\gamma\ge1$.
For all remaining coefficients we claim that, after ordering the species,
\begin{equation}
 \gamma<1,\qquad k=\frac{(1-\alpha)_+}{1-\gamma},\qquad
 \sup_{\bar\Omega\times[0,t_j]}|V-kU|=o(1).
 \label{e:ratio}
\end{equation}
Indeed, for pure cross-diffusion this is \eqref{e:Wsmall} with $k=1$.
If $\alpha+\gamma>0$ and both coefficients are below one, apply
Proposition~\ref{p:composition} in both orders. The second comparison gives
$(kU-V)_+=k(U-V/k)_+=o(1)$, which together with \eqref{e:composition}
proves \eqref{e:ratio}.
Otherwise order the species so that $\alpha\ge1>\gamma$.
Then $k=0$ and the one-sided estimate suffices since $V\ge0$.

\subsection{A scalar equation for the total density}
We return to $Z=(U,V)^{\mathsf T}$ and $S=U+V$ from \secname{s:pre}.
The two quadratic pressures on the line $V=kU$ have the simple form
\[
 P_0(U,kU)=(\alpha+k)U\,(U,kU)^{\mathsf T}.
\]
For $k>0$ this follows from $\alpha+k=1+\gamma k$.
For $k=0$ the second pressure vanishes. In either case, put
$a_0=(\alpha+k)/(1+k)>0$ and $P_{\rm sum}^\eps=P_1^\eps+P_2^\eps$.
Since $0\le S\le1$, \eqref{e:ratio} gives uniformly
\begin{equation}
 P^\eps(Z)=a_0 S Z+o(1),\qquad P_{\rm sum}^\eps=a_0 S^2+o(1).
 \label{e:commonpressure}
\end{equation}
Thus it suffices to prove compactness of $S$. The formula also explains
why no division by a density is needed when one species disappears.

Set $r_{\rm mass}=M^{-1/(2n)}$. The mass bound \eqref{e:mass} gives, on every
time slice and hence on every fast box of this radius,
\[
 \av{S}{D_{r_{\rm mass}}}
 \le\frac{C}{Mr_{\rm mass}^n}=CM^{-1/2}.
\]
Consider arbitrary boxes with radii $\rho\le2r_{\rm mass}$ and physical top times
bounded below away from zero and at most $t_j$. Rescale space by $\rho$ and time
by $\rho^2/M$, writing the local time as $\widehat\tau$.
Each selected box becomes a unit box. The solution is also defined
on larger rescaled boxes. Indeed the chart margin divided by $\rho$
tends to infinity and the initial time is at $-Mt'/\rho^2\to-\infty$,
where $t'$ is the physical top time. Thus \eqref{e:commonpressure}
gives the hypotheses of Lemma~\ref{l:fastsum} with $b_{\rm fr}=0$
on every fixed inner cylinder. The limiting equation is
\[
 (S_*)_{\widehat\tau}=a_0\Delta S_*^2,\qquad 0\le S_*\le1 .
\]
The lemma gives a constant limit $S_*$ along a subsequence. By
\eqref{e:ratio} the two densities converge strongly in local $L^2$ to
$S_* /(1+k)$ and $kS_* /(1+k)$, respectively.

Fix $p=p_{\rm osc}>\max(n,2)/\nu_0$ as in Lemma~\ref{l:lin}, and set, for
$Z=(U,V)^{\mathsf T}$,
\[
 a(r)=O(Z,r)=\nav{Z-\av{Z}{Q_r}}p{Q_r}.
\]
The preceding conclusion implies a uniform bound
$a(r)\le\widetilde\omega_j\to0$ on all such fast boxes with
$r\le2r_{\rm mass}$. Otherwise a violating sequence would have a constant
strong limit on compact subcylinders. Boundedness upgrades convergence to
$L^p$ and makes a thin top strip negligible, contradicting the violation.
Choose the lower physical-time threshold slightly earlier so that all dyadic
subboxes used below are included.

\subsection{From the mean oscillation to the value at the maximum}

\paragraph{A pressure adapted to the limiting ratio.}
Write $\alpha_* = \min(\alpha,1)$, so $\alpha_*+k(1-\gamma)=1$.
Introduce a weighted sum and the deviation from the limiting ratio by
\[
 \Sigma=U+\omega_{\Sigma} V,\qquad \Xi=V-kU,\qquad
 \omega_{\Sigma}=\frac{1}{1+2(\alpha-1)_+},\qquad
 \eta_j=\sup_{0\le t\le t_j}\|\Xi(t)\|_\infty\to0 .
\]
Thus $\omega_{\Sigma}=1$ for $k>0$, while $\omega_{\Sigma}=1/(2\alpha-1)$
for $k=0$. In either case $\omega_{\Sigma}k=k$. We now weight the
second pressure by $\omega_{\Sigma}$ to cancel the mixed term
$\Sigma\Xi$. The resulting pressure $\Pi$ equals $P_{\rm sum}^\eps$
when $\omega_{\Sigma}=1$. In fact, substituting
$U=(\Sigma-\omega_{\Sigma}\Xi)/(1+k)$ and $V=(k\Sigma+\Xi)/(1+k)$ gives
\begin{align*}
 \Pi&=P_1^\eps+\omega_{\Sigma} P_2^\eps
   =a_0\Sigma^2+b_0\Xi^2+\eps(d_{11}\Sigma+d_{12}\Xi),\\
 H&=P_2^\eps-kP_1^\eps
   =(a_1\Sigma+b_1\Xi)\Xi+\eps(d_{21}\Sigma+d_{22}\Xi).
\end{align*}
In the fixed units of \eqref{e:units} these constants are
\[
 \begin{aligned}
 a_0&=\frac{\alpha+k}{1+k},&
 b_0&=\frac{\omega_{\Sigma}[(\alpha-1)\omega_{\Sigma}+\gamma-1]}{(1+k)^2},\\
 a_1&=\frac{\alpha_*+\gamma k}{1+k},&
 b_1&=\frac{\gamma-\alpha_*\omega_{\Sigma}}{1+k},\\
 d_{11}&=\frac{d_1+kd_2}{1+k},&
 d_{12}&=\frac{\omega_{\Sigma}(d_2-d_1)}{1+k},\\
 d_{21}&=\frac{k(d_2-d_1)}{1+k},&
 d_{22}&=\frac{d_2+kd_1}{1+k}.
 \end{aligned}
\]

Indeed, the quadratic part of $H$ is $(\alpha_*U+\gamma V)\Xi$.
The coefficient of $\Sigma\Xi$ in $\Pi$, multiplied by $(1+k)^2$, is
$1+(1-k-2\alpha+2\gamma k)\omega_{\Sigma}-k\omega_{\Sigma}^2=0$.
In particular $a_0>0$, $0\le a_1<2a_0$, and $d_{11},d_{22}>0$.
Indeed, the relation $\alpha_*+k(1-\gamma)=1$ gives the uniform gap
\[
 2a_0-a_1=1+2(\alpha-1)_+=\omega_{\Sigma}^{-1}\ge1.
\]
Only pure cross-diffusion gives $a_1=0$, and then $b_1=0$ as well.
The equations are $\Sigma_\tau=L\Pi+F_\Sigma$ and
$\Xi_\tau=LH+F_\Xi$, with $F_\Sigma=F_1+\omega_{\Sigma} F_2$ and $F_\Xi=F_2-kF_1$.

\paragraph{Linearization at a positive mean pressure.}
On a fast box $Q_r$ with $m=\av{\Pi}{Q_r}\ge a_0/2$, let $s_0>0$ solve
$a_0s_0^2+\eps d_{11}s_0=m$. Set
\[
\begin{aligned}
 \lambda&=2a_0s_0+\eps d_{11},&
 \mu&=a_1s_0+\eps d_{22},\\
 E&=\Sigma-s_0-\frac{\Pi-m}{\lambda},&
 R&=[a_1(\Sigma-s_0)+b_1\Xi]\Xi .
\end{aligned}
\]
Since $m$ is bounded above, $s_0,\lambda,\lambda-\mu$ are bounded above
and below by positive constants for large $j$. The rate $\mu$ stays
positive uniformly if $a_1>0$. If $a_1=0$, $\mu\to0$ but $R=0$.
Accordingly, measure the full oscillation of the second variable only
when its diffusion rate stays positive. In the notation of \eqref{e:oscdef} put
\[
 \Theta=\begin{cases}O,&a_1>0,\\ O_t,&a_1=0,\end{cases}
 \qquad \mathcal E(r)=O(\Pi,r)+\Theta(\Xi,r),\qquad
 \beta_j=\widetilde\omega_j+\eta_j+\eps.
\]
We claim
\begin{equation}
 \Theta(E,r)+\mu^{-1}O(R,r)\le C\beta_j\mathcal E(r).
 \label{e:pressureE}
\end{equation}

To see this, let $s_*(w)$ be the positive root of the same scalar equation as $s_0$ with
right-hand side $m-b_0w^2-\eps d_{12}w$. For $|w|\le\eta_j$ this root stays away from zero and $|s_*'(w)|\le C(\eta_j+\eps)$. Since
\[
 \Sigma-s_*(\Xi)=\frac{\Pi-m}{a_0(\Sigma+s_*(\Xi))+\eps d_{11}},
\]
the denominator is bounded below even where $\Sigma=0$, and differs from
$\lambda$ by at most $C(|\Pi-m|+\eta_j+\eps)$. Thus
\[
 |E-(s_*(\Xi)-s_0)|\le C|\Pi-m|(|\Pi-m|+\eta_j+\eps).
\]
The pressure is uniformly Lipschitz in $Z$, so its mean oscillation
on $Q_r$ and its dyadic descendants is at most $C\widetilde\omega_j$.
Lemma~\ref{l:quad} bounds the normalized $L^p$ norm of $|\Pi-m|^2$ by
$C\widetilde\omega_j O(\Pi,r)$. For the other term compare $s_*(\Xi)$
with $s_*(\av{\Xi}{Q_r})$ for $O$, or with
$s_*(\av{\Xi}{I_r}(x))$ at each fixed $x$ for $O_t$. In either case
Jensen's inequality gives
\[
 \Theta(s_*(\Xi),r)\le 2\sup_{|w|\le\eta_j}|s_*'(w)|\,\Theta(\Xi,r).
\]
This proves the estimate for $E$.

If $a_1=0$, then $R=0$ and we need no spatial estimate on $E$.
If $a_1>0$, then $\mu$ is bounded below, $O(\Sigma,r)\le C\mathcal E(r)$,
and the formula for $\Sigma-s_*(\Xi)$ gives $|\bar\Sigma-s_0|\le C\beta_j$
for $\bar\Sigma=\av{\Sigma}{Q_r}$. Write
$(\Sigma-s_0)\Xi=(\Sigma-\bar\Sigma)\Xi+(\bar\Sigma-s_0)\Xi$.
Using $|\Xi|\le\eta_j$ and $O(\Xi^2,r)\le4\eta_j O(\Xi,r)$ gives
the remaining bound in \eqref{e:pressureE}.

\paragraph{Two scalar heat equations.}
Set $h=\eps d_{21}/\mu$, $l=h/(\lambda-\mu)$ and
$Y=\Xi+h(\Sigma-s_0)-l(\Pi-m)$. The coefficients $h,l$ are bounded.
In the equation for $Y$, the coefficient of $L\Sigma$ vanishes because
$h\mu=\eps d_{21}$, and that of $L\Pi$ vanishes because
$l(\lambda-\mu)=h$. Consequently
\begin{align}
 \Pi_\tau-\lambda L\Pi
   &=-\lambda E_\tau+\lambda F_\Sigma,\nonumber\\
 Y_\tau-\mu LY
   &=l\lambda E_\tau+LR+F_\Xi-l\mu F_\Sigma .
 \label{e:twoheat}
\end{align}
By \eqref{e:timeforcing}, the contribution of $E_\tau$ to each
particular solution is controlled by $CO_t(E,r)\le C'\Theta(E,r)$,
since $O_t(E,r)\le2O(E,r)$ by Jensen's inequality.
For $LR$ subtract the mean of $R$ before applying \eqref{e:forcing}.
Together with time integration of the bounded reactions, \eqref{e:pressureE}
bounds both particular solutions in normalized $L^p$ by
$C(\beta_j\mathcal E(r)+r^2)$.

Apply Lemma~\ref{l:lin} to the homogeneous remainders, using $O$ for
$\Pi$ and $\Theta$ for $Y$. To return to $\Xi$ use
\[
 Y-\Xi=hE-\frac{\eps d_{21}}{\lambda(\lambda-\mu)}(\Pi-m).
\]
Thus $\Theta(Y-\Xi,r)\le C\beta_j\mathcal E(r)$. With the coefficients
still frozen on $Q_r$, restriction to $Q_{\vartheta r}$ costs at most
$C\vartheta^{-(n+2)/p}$, by subtracting the old mean before taking the
new one. For $O_t$ both means are taken at each fixed spatial point.
We obtain
\[
 \mathcal E(\vartheta r)
 \le \big[C\vartheta^{\nu_0-n/p}+C_\vartheta\beta_j\big]\mathcal E(r)
                       +C_\vartheta r^2 .
\]
Since $p>n/\nu_0$, fix $\vartheta$ small and then $j$ large so that the
coefficient is at most $1/2$.

At the first hitting point $S=1$, $\Sigma=S+o(1)$ (since $\omega_{\Sigma}=1$ or
$V=\Xi=o(1)$), and $\Xi=o(1)$,
so $\Pi\to a_0$. On the outer fast box of radius $r_{\rm mass}$ the
mean of $\Pi$ tends to zero by $0\le\Pi\le CS$. Let $r_b$ be the first
radius, increasing from zero, at which this mean equals $a_0/2$.
The contraction holds at every smaller radius, and consecutive pressure
means differ by at most $C_\vartheta\mathcal E(r)$. Since
$\mathcal E(r_b)\le C\widetilde\omega_j$, Lemma~\ref{l:telescoping}
with $\Lambda=1$ and continuity at the peak for each fixed $j$ give
\[
 \bigl|\Pi(x_j,t_j)-a_0/2\bigr|
   \le C_\vartheta(\widetilde\omega_j+r_{\rm mass}^2)\to0,
\]
contradicting $\Pi(x_j,t_j)\to a_0>0$.

Restore the species order and the fixed units \eqref{e:units}. Nonnegativity gives
\[
 \|u_1(\cdot,t)\|_\infty+\|u_2(\cdot,t)\|_\infty
 \le(\kappa_1^{-1}+\kappa_2^{-1})\|s(\cdot,t)\|_\infty,
\]
so the original densities are bounded throughout $[0,T_{\max})$.
The argument applies whether $T_{\max}$ is finite or infinite.
It remains to exclude a finite endpoint.

\section{Classical continuation at a finite time}\label{s:restart}

\begin{proposition}\label{p:restart}
Let $0<T<\infty$. Suppose that a nonnegative classical solution of
\eqref{e:normalized} with reactions \eqref{e:units} and zero normal pressure
flux satisfies
\begin{equation}
 u+v\le B_{\rm st}<\infty\quad\text{on }\bar\Omega\times[0,T).
 \label{e:bounded}
\end{equation}
Then $X=(u,v)^{\mathsf T}$ is bounded in $C^{2+\beta,1+\beta/2}$ on
$\bar\Omega\times[t_0,T)$ for some $0<t_0<T$ and $0<\beta<1$, and extends
classically past $T$.
\end{proposition}

We use one argument at every terminal point. A supporting line in the
density plane gives a nonnegative affine function $W$ whose pressure $F$
satisfies $cW\le F\le CW$. A limit on the line is governed by a scalar
equation. This also works when the line is a coordinate axis or coincides
with a whole characteristic.

\subsection{Compactness and small oscillation}\label{ss:terminalregularity}
We need two consequences of the local estimate in
Lemma~\ref{l:smallmean}. Throughout this section use its bounded-state
version \eqref{e:bdosc}. The bound is \eqref{e:bounded}, and the
only entropy needed is $h_{\rm bd}$. In particular the global estimate
\eqref{e:moments} plays no role in the continuation argument.

First, rescale physical boxes of radii $r\downarrow0$ to $Q_1$.
Even without smallness, the bounded-state estimate of Step~1 gives,
on each inner box with the same open top,
\[
 \sup_\theta\int|X-\bar X|^2+\iint|\nabla_y X|^2
 \le C E_{\rm bd}(r)^2\le C .
\]
Since $A$ and $f$ are bounded, the rescaled equation bounds
$\partial_\theta(J_rX)$ in $L^2_\theta H^{-1}_y$. Thus
\cite[Corollary~4]{Simon} gives local strong $L^2$ compactness,
including up to the open top by the uniform bound on a thin top strip.

Second, if $E_{\rm bd}(r)$ is below a fixed threshold, the same lemma
gives a uniform rescaled $C^{1/2,1/4}$ bound on $Q_{r/4}$.
Lemma~\ref{l:pressure} gives classical bounds on smaller boxes.
Indeed, the rescaled reaction is $r^2f$ and the rescaled smooth
boundary charts have uniformly bounded norms before reflection.
Both conclusions include $\alpha=\gamma=0$.

\subsection{Supporting lines for the pressures}
Let $\mathcal K=[a,b]^2\Subset(0,\infty)^2$. Interchange the species so
that $\alpha\ge\gamma$. With the slopes from \secname{ss:directions} at
$\delta_{\rm lin}=1$, choose
\[
 (\zeta,e)=
 \begin{cases}
  (\zeta_-,1),&\gamma\ge1,\\
  (\zeta_-,-1),&\alpha<1,\\
  (\zeta_+,1),&\alpha\ge1>\gamma.
 \end{cases}
 \qquad T_{\rm c}=(1,\zeta)^{\mathsf T}.
\]
Formula \eqref{e:slope} gives $eD_{T_{\rm c}}\zeta\le0$, strictly unless
$\alpha=\gamma=1$. Let $v=g(u)$ solve $g'=\zeta(u,g)$.
We label each such curve by its signed height $eg(a)$ at $u=a$,
so that $h(u,g(u))=eg(a)$ along the curve.
To define $h$ throughout $\mathcal K$, extend the slope smoothly to a bounded
function of the same strict sign with bounded derivatives. For $\zeta_+$,
keep the original slope also along all forward trajectories from $\mathcal K$
up to $u=b$. They stay in a compact positive rectangle since
$0<\zeta_+\le C(1+g)$ for $a\le u\le b$ by \eqref{e:slopepoly}.
The derivative of the flow with respect to $g(a)$ is
$\exp(\int_a^u\partial_v\zeta(s,g(s))\dd s)>0$, so $h$ is smooth and
$\operatorname{sign} h_v=e$.

For $Y=(y,z)\in\mathcal K$ put $p=e(-\zeta(Y),1)$ and define
\[
 W_Y(X)=p(Y-X),\qquad F_Y(X)=p(P(Y)-P(X)).
\]
Here $W_Y$ denotes an affine function of $X$, distinct from the
normalized difference $W$ used at a first hitting time. We claim
that, uniformly for $X,Y\in\mathcal K$,
\begin{equation}
 h(X)\le h(Y)\quad\Longrightarrow\quad
 W_Y(X)\ge0,\qquad d_{\min}W_Y(X)\le F_Y(X)\le C W_Y(X).
 \label{e:terminal-support}
\end{equation}
On this sublevel the zero set of $W_Y$ is $\{Y\}$ for strict curvature
and the straight characteristic through $Y$ for zero curvature.

To see this, follow the characteristic through $Y$ to $Z=(u,g(u))$.
The sublevel condition means $e(g(u)-v)\ge0$. Along the unmodified
characteristic, $W_Y$ has derivative $e(\zeta(Y)-\zeta(Z))$ with respect
to $u$, vanishing at $y$ and nondecreasing. Thus $W_Y$ increases weakly
in either direction away from $Y$. Moreover,
\begin{equation}
 \frac{\mathrm d}{\mathrm du}P_1(u,g(u))=\lambda_{\rm c},\qquad
 \mathrm dF_Y=\lambda_{\rm c}\,\mathrm dW_Y ,
 \qquad d_{\min}\le\lambda_{\rm c}\le C ,
 \label{e:affinederivative}
\end{equation}
where $AT_{\rm c}=\lambda_{\rm c}T_{\rm c}$. This proves the bounds on
the curve by \eqref{e:eigenorder}.

For $\zeta_-$ both entries of $p$ have sign $e$. From $Z$ move vertically
to $X$. If the characteristic first leaves the rectangle, stop at its
first exit and move horizontally to abscissa $u$, then vertically to $X$.
Indeed the graph is decreasing, so the only possible exit under the sublevel
condition is through $v=b$ to the left for $e=1$, or through $v=a$ to
the right for $e=-1$. On each added segment $W_Y$ increases strictly
and $\mathrm dF_Y/\mathrm dW_Y=(pA)_i/p_i\in[d_{\min},C]$ in coordinate
direction $i$, since $|p_i|$ is bounded away from zero.

For $\zeta_+$ the graph is increasing and concave. The whole arc to $Z$ is
unmodified since $a\le v\le g(u)$ and we retained the forward trajectories.
The vertical segment adds $g(u)-v$ to $W_Y$, proving the zero-set claim
and the upper bound by boundedness of $DP$. For the lower bound,
$F_Y-d_{\min}W_Y$ is concave in $v$ on $[0,g(u)]$, so only $v=0$ needs
checking. At every point of the arc,
\[
 d_2+(1-\zeta(Z))u+\gamma g(u)
 =\lambda_-(Z;1)-\gamma g(u)\ge d_{\min}.
\]
Indeed $DP_0-\gamma v I_2$ has nonnegative trace and determinant
$2\alpha u^2+(2\alpha-1)\gamma uv+\gamma(1-\gamma)v^2\ge0$,
so \eqref{e:eigenorder} applies. If $u\le y$, descend from $Z$ to
$(u,0)$. The ratio of increments of $F_Y$ and $W_Y$ is
$d_2+(1-\zeta(Y))u+\gamma g(u)\ge d_{\min}$ by $\zeta(Z)\ge\zeta(Y)$.
If $u\ge y$, descend first from $Y$ to $(y,0)$ and then move to $(u,0)$
along the axis, where the ratio of derivatives is $d_1+2\alpha u$.
This proves \eqref{e:terminal-support}.

\subsection{One argument at every terminal point}
Suppose $\mathfrak z_0=(x_0,T)$ has no one-sided H\"older neighborhood.
Use the reflected charts of \secname{s:pre} and form the compact nonempty set
\[
 \mathcal C=\bigcap_{r>0\ {\rm small}}\overline{X(Q_r(\mathfrak z_0))}.
\]
Let $R_j\downarrow0$. If $\mathcal C$ meets an axis $X_i=0$,
choose $Y$ in this intersection and take $W_j=X_i$, $F_j=P_i$.
Then $F_j/W_j$ where defined is bounded above and below by positive
constants, directly from \eqref{e:normalized} and \eqref{e:bounded}.

If $\mathcal C$ misses both axes, compactness gives, for some small $R>0$,
\begin{equation}
 X(Q_R(\mathfrak z_0))\subset\operatorname{int}\mathcal K,\qquad
 \mathcal C\subset\operatorname{int}\mathcal K,\qquad
 \mathcal K=[a,b]^2\Subset(0,\infty)^2 .
 \label{e:positive}
\end{equation}
Choose $Y\in\mathcal C$ maximizing $h$. By compactness,
$k_j=\sup_{Q_{R_j}(\mathfrak z_0)} h(X)\downarrow h(Y)$.
Since $h_v(Y)\ne0$, choose $Y_j\to Y$ with the same first coordinate
and $h(Y_j)=k_j$. Since $Y\in\operatorname{int}\mathcal K$, we have
$Y_j\in\operatorname{int}\mathcal K$ for all large $j$.
Set $(W_j,F_j)=(W_{Y_j},F_{Y_j})$.

In either construction $W_j$ is affine, $W_j(Y)\to0$, and on $Q_{R_j}$
\[
 0\le cW_j(X)\le F_j(X)\le C W_j(X),\qquad
 \partial_t W_j(X)=L F_j(X)+DW_j f(X).
\]
Write $W,F$ for the limiting functions. The term $DW_j f(X)$ is bounded.

\paragraph{Small mean implies regularity.}
There exist $\mu_0,\vartheta_0>0$ such that, for large $j$, on any
$Q_\rho\subset Q_{R_j}$ with $\av{W_j(X)}{Q_\rho}\le\mu_0$ we have
uniform rescaled H\"older and classical bounds on $Q_{\vartheta_0\rho}$.
Indeed, if these means tend to zero, rescaling to unit size and using
\secname{ss:terminalregularity} yields a strong local $L^2$ limit $X_*$
with $W(X_*)=0$. It satisfies $\partial_\theta X_*=\Delta P(X_*)$
in the weak sense, since the reactions have factor $\rho^2$. In the interior
state construction $h(X_*)\le h(Y)$ also passes to the limit.
Thus $X_*$ is constant or lies on a single line. On an axis the remaining
component solves the scalar equation with pressure $d_1u+\alpha u^2$ or
$d_2v+\gamma v^2$. On a straight characteristic the first component has
pressure $P_1(u,g(u))$ with derivative bounded above and below by
\eqref{e:affinederivative}. In all three possibilities the scalar
interior H\"older estimate (or constancy) makes the normalized $L^2$
oscillation of $X_*$ on $Q_\xi$ smaller than half the threshold in
\eqref{e:bdosc}, for one fixed $\xi>0$ depending only on the displayed
bounds. On this box strong convergence up to the open top transfers
the estimate to the sequence, since $\xi\rho\to0$. Thus if no common
$\mu_0$ worked, a sequence with means tending to zero would satisfy the
desired estimate on $Q_{\xi\rho/8}$ for all large indices, a contradiction.
Here we used the bounded-state estimate followed by Lemma~\ref{l:pressure}.

\paragraph{Fixing the mean at a point of almost zero value.}
Set $r_j=R_j/j$. The mean of $W_j(X)$ on $Q_{r_j}(\mathfrak z_0)$ exceeds
$\mu_0$, since otherwise the terminal point is regular. Choose
$\mathfrak z_j\in Q_{r_j/j}(\mathfrak z_0)$ with $X(\mathfrak z_j)\to Y$.
Then $W_j(X(\mathfrak z_j))\to0$. The cylinder $Q_{2r_j}(\mathfrak z_j)$
lies in $Q_{R_j}$ and contains all of $Q_{r_j}(\mathfrak z_0)$ except a
relative top strip of size at most $j^{-2}$. Boundedness and the volume
comparison therefore give a positive lower bound for its mean. By continuity,
there are $0<\rho_j\le2r_j$ and a fixed $0<\mu<\mu_0$ such that
\[
 \av{W_j(X)}{Q_{\rho_j}(\mathfrak z_j)}=\mu.
\]

Rescale at $\mathfrak z_j$ by $\rho_j,\rho_j^2$. The distance to the
outer sides in rescaled space and to the bottom in rescaled time
tend to infinity since $\rho_j/R_j\le2/j$. Compactness gives a bounded
limit $X_*$ on the whole past, classical near the center up to time zero
by the small-mean estimate. A fixed linear
spatial change makes the limiting diffusion operator $\Delta$. Write $Q'_1$
for the corresponding image of the unit box. Strong convergence up to its
open top and local classical convergence at the center give, with
$w=W(X_*)$,
\[
 \partial_\theta X_*=\Delta P(X_*),\quad
 w_\theta=\Delta F(X_*),\quad 0\le cw\le F(X_*)\le Cw,\quad
 \av w{Q'_1}=\mu,\quad w(0,0)=0 .
\]

\paragraph{Vanishing near the center.}
On an axis $w$ solves $w_\theta=\Delta(a_*w)$ with
$a_*=d_1+\alpha u_*+v_*$ or $d_2+u_*+\gamma v_*$. Near the center
$a_*\ge d_{\min}$ and the first and second spatial derivatives of
$a_*$ are bounded. Expand the equation and replace $w$ by
$e^{-K\theta}w$ with $K\ge\sup\Delta a_*$. The strong minimum
principle then gives $w=0$ on a smaller backward cylinder.

In the interior state construction, $W(X_*(0,0))=0$ implies
$h(X_*(0,0))=h(Y)$ by the zero-set description. Here $h(X_*)\le h(Y)$
everywhere. Since $Dh\,T_{\rm c}=0$, the row $Dh$ is a left eigenvector
for the other eigenvalue $\lambda$. Differentiating along the graph and
using \secname{ss:directions} gives
\begin{equation}
 \mathcal Q_h[T_{\rm c},T_{\rm c}]
 =-\lambda_{\rm c}D^2h[T_{\rm c},T_{\rm c}]
 =\lambda_{\rm c}h_vD_{T_{\rm c}}\zeta\le0 .
 \label{e:strictentropy}
\end{equation}
Put $e_2=(0,1)^{\mathsf T}$ and write $h=h(X_*)$ in the spatial
derivatives below. Since $h_v$ is bounded away from zero on $\mathcal K$,
\[
 \partial_i X_*=(\partial_i u_*)T_{\rm c}
                   +(\partial_i h/h_v)e_2.
\]
Substitute this identity into \eqref{e:chain}. The terms containing
$\partial_i h$ give a bounded drift $\boldsymbol b_h$ with components
\[
 (\boldsymbol b_h)_i=\frac{2\partial_i u_*}{h_v}\mathcal Q_h[T_{\rm c},e_2]
       +\frac{\partial_i h}{h_v^2}\mathcal Q_h[e_2,e_2].
\]
The remaining term has a sign by \eqref{e:strictentropy}. Thus
\[
 (\partial_\theta-\lambda\Delta-\boldsymbol b_h\cdot\nabla)h
     =\lambda_{\rm c}h_vD_{T_{\rm c}}\zeta\,|\nabla u_*|^2\le0 .
\]
The strong maximum principle at the last time makes $h$ constant on a
smaller backward cylinder. For a straight characteristic this implies
$w=0$. In the strictly curved case the identity forces $\nabla u_*=0$,
hence also $\nabla v_*=0$ by the decomposition above. The equation for
$X_*$ now gives $\partial_\theta X_*=0$ there, so again $w=0$.

\paragraph{Propagation to the past.}
Set $a_*=F(X_*)/w$ where $w>0$ and $a_*=c$ elsewhere. We need only
$c\le a_*\le C$ in the weak equation $w_\theta=\Delta(a_*w)$.
For a ball of radius $\ell$ with a smooth center $b(\theta)$ of bounded
speed, set $\chi=1-|x-b(\theta)|^2/\ell^2$ and $\phi=(\chi_+)^4$.
Where $\chi>0$,
\[
 \frac{\partial_\theta\phi+a_*\Delta\phi}{\phi}
 \ge \frac{48c(1-\chi)}{\ell^2\chi^2}
 -\frac{8nC/\ell^2+8\|b'\|_\infty/\ell}{\chi}\ge-C_{\rm b}.
\]
The test is $C^2$ across its rim. By approximation in the weak equation,
$\int w\phi$ has distributional derivative
$\int w(\partial_\theta\phi+a_*\Delta\phi)$, which is locally bounded.
Use its absolutely continuous representative. Integrating the inequality
gives, at Lebesgue times $s<t<0$ of $w$ with values in $L^1_{\rm loc}$,
\begin{equation}
 \int w(t)\phi(t)\ge e^{-C_{\rm b}(t-s)}\int w(s)\phi(s).
 \label{e:bump}
\end{equation}
Positive mass on $Q'_1$ would give such an $s$ with positive mass in
a ball of arbitrarily small radius. Choose a later Lebesgue time $t<0$
in the zero cylinder, then move that ball smoothly into its interior.
The speed need only be finite for this one choice of $s,t$. The left
side of \eqref{e:bump} vanishes and the right side is positive.
This contradicts the prescribed mean $\mu$.

\subsection{Continuation and completion of the proof}
\begin{proof}[Proof of Proposition~\ref{p:restart}]
A finite cover of $\bar\Omega\times\{T\}$ by the resulting H\"older
neighborhoods and Lemma~\ref{l:pressure} give a common late interval
with the classical bound in Proposition~\ref{p:restart}.
Restart at a fixed positive time $t_1<t_0$. By uniqueness the local
solution agrees with $X$ as long as both exist. The state range is
compactly contained in the open set $\mathcal D_{\rm st}$ of normal
ellipticity. The late bound and regularity on $[t_1,t_0]$ give a uniform
spatial $C^\epsilon$ bound on $[t_1,T)$ for
$0<\epsilon<\min\{\beta,s_{\rm loc}-n/p_{\rm loc}\}$. Thus the continuation
criterion \cite[Theorem~15.3]{Amann} applies to the divergence form
system with boundary operator $A(X)\partial_\nu X$ and gradient-independent
reaction. A finite maximal time at or before $T$ is impossible.
This proves Proposition~\ref{p:restart}.
\end{proof}

\begin{proof}[Proof of Theorem~\ref{t:main}]
Section~\ref{s:tri} covers zero cross coefficients. Otherwise the invariant
region of Section~\ref{ss:invariant} or the argument of
\secname{s:positivepeak} gives a time-independent density bound.
Applying Proposition~\ref{p:restart} at $T=T_{\max}$ excludes a
finite maximal time. Undoing the fixed change of density units
and using uniqueness from \secname{s:pre} completes the proof.
\end{proof}

\appendix

\section{Scalar estimates used at a first hitting time}\label{ap:tools}
This appendix supplies the scalar estimates used in the preceding proofs.
All coordinate boxes carry the measure $J\dd x\dd t$ and the metric from
\secname{s:pre}. The same estimates apply to interior Euclidean boxes.
The dependence on the diffusion rate is recorded explicitly. In
particular, a change of time variable must not introduce a power of the
large level $M$ into a bound that is asserted to be uniform in $M$.

\subsection{A parabolic contact estimate}
Let $H_{\rm test}$ be continuous on a time slab and smooth wherever
positive on each physical side of a reflected chart, with homogeneous
Neumann data there. Assume $H_{\rm test}\le H^*$ for a fixed $H^*>0$,
that it is nonpositive initially, and that it reaches at least $h_*>0$
at some terminal point. Center a coordinate ball of fixed small radius
$r$ at that spatial point, using the doubled chart whenever the ball
meets the boundary.

Assume that at the contact points constructed below,
\[
 \partial_tH_{\rm test}-\lambda_{\rm test}LH_{\rm test}
       \le f_{\rm test},
\]
where $\lambda_{\rm test}>0$ may depend on space and time. Then there is a
contact set $\mathcal C_{\rm test}\subset\{H_{\rm test}>0\}$ on which
$|\nabla H_{\rm test}|\le C$ and
\begin{equation}
 0<c\le C\int_{\mathcal C_{\rm test}}
       \frac{((f_{\rm test})_++C\lambda_{\rm test})^{n+1}}
            {{\lambda_{\rm test}^{n}}}.
                                                        \label{e:abpnew}
\end{equation}
The integral uses space-time volume. Its constants depend on
$h_*,H^*,r,n$ and the chart bounds, but not on the slab length or on a
positive lower bound for $\lambda_{\rm test}$. On a doubled boundary
chart, the integral is at most a fixed multiple of the corresponding
physical integral in the applications below.

Here is the contact construction and the reason for the power $n+1$.
Translate the spatial center to the origin and put
\[
 K_{\rm test}=\frac{H^*+1}{r^2},\qquad
 \Psi_{\rm test}=H_{\rm test}-K_{\rm test}|x|^2.
\]
For every vector $\xi$ with $|\xi|\le h_*/(8r)$ and every intercept
$a_{\rm pl}$ with $h_*/4<a_{\rm pl}<h_*/2$, the plane
$x\mapsto\xi\cdot x+a_{\rm pl}$ is above $\Psi_{\rm test}$ on the sides
and bottom of the slab and below it at the top center. At its first
contact with $\Psi_{\rm test}$,
\[
 \partial_t\Psi_{\rm test}\ge0,\qquad
 -D_x^2\Psi_{\rm test}\ge0,\qquad
 \nabla\Psi_{\rm test}=\xi.
\]
At such a contact $H_{\rm test}>0$, and
$|\nabla H_{\rm test}|\le h_*/(8r)+2K_{\rm test}r$.

In coordinates,
$L=G^{ij}\partial_{ij}+c_{\rm geom}^j\partial_j$, where
$c_{\rm geom}^j=J^{-1}\partial_i(JG^{ij})$ is bounded almost everywhere.
The gradient bound controls this first-order term at almost every contact.
Subtracting the quadratic spatial function from the differential
inequality gives
\[
 \partial_t\Psi_{\rm test}
   +\lambda_{\rm test}\tr[G(-D_x^2\Psi_{\rm test})]
       \le f_{\rm test}+C\lambda_{\rm test}.
\]
Apply the arithmetic-geometric mean inequality to the nonnegative number
$\partial_t\Psi_{\rm test}$ and to the $n$ nonnegative eigenvalues of
$\lambda_{\rm test}G^{1/2}(-D_x^2\Psi_{\rm test})G^{1/2}$.
The contact map is
\[
 (x,t)\longmapsto
 \bigl(\nabla\Psi_{\rm test},
       \Psi_{\rm test}-x\cdot\nabla\Psi_{\rm test}\bigr).
\]
Its absolute Jacobian at a contact is
$(\partial_t\Psi_{\rm test})\det(-D_x^2\Psi_{\rm test})$.
Ellipticity and the preceding arithmetic-geometric mean inequality bound
this Jacobian by the integrand in \eqref{e:abpnew}, up to a fixed factor.
The image contains all the specified slopes and intercepts, a set of
fixed positive measure. The area formula gives the parabolic Aleksandrov--Bakelman
estimate \eqref{e:abpnew} \cite{Tso}.

All contacts satisfy $H_{\rm test}\ge h_*/8$. In the application, the
positive-time regularity from \secname{s:pre} applies on the physical
side of each chart throughout this set. Even reflection preserves the
normal condition and the spatial Hessian at the interface.
The spatial Hessian and mixed derivatives $\partial_t\nabla\Psi_{\rm
test}$ are locally bounded on either side. The contact map is continuous
across the interface and hence locally Lipschitz there. The space-time
interface has dimension $n$, so its image has zero $(n+1)$-dimensional
measure. Thus the almost-everywhere coordinate inequality suffices for
the area formula also at the boundary.

\subsection{A squared deviation controlled by mean oscillation}
\begin{lemma}\label{l:quad}
Let $z_{\rm osc}$ be a scalar function on a cube or a parabolic box $Q$.
Suppose its mean absolute deviation from its mean is at most $\omega$ on
$Q$ and on every dyadic subbox. Then, for each $1<p_{\rm BMO}<\infty$,
\[
 \nav{z_{\rm osc}-\av{z_{\rm osc}}{Q}}{2p_{\rm BMO}}{Q}^2
 \le C_{n,p_{\rm BMO}}\omega\,
       \nav{z_{\rm osc}-\av{z_{\rm osc}}{Q}}{p_{\rm BMO}}{Q}.
\]
For a spatial cube, both comparison means in this inequality may instead
be the smooth weighted mean from \secname{s:pre}.
\end{lemma}
\begin{proof}
The purpose of the dyadic hypothesis is to control the high-value tail
of the deviation. A dyadic subdivision halves every spatial side and
quarters a parabolic time interval. Including the chart density, the
parent-to-child volume ratio is bounded by a constant $C_0$.
Put $g_{\rm osc}=z_{\rm osc}-\av{z_{\rm osc}}{Q}$.

At a level $k_{\rm lev}\ge C\omega$, take the disjoint maximal dyadic subboxes
$Q'$ on which $\av{|g_{\rm osc}|}{Q'}>k_{\rm lev}$. Maximality bounds their means
by $C_0k_{\rm lev}$, and Jensen's inequality bounds their total measure by
$k_{\rm lev}^{-p_{\rm BMO}}\int_Q|g_{\rm osc}|^{p_{\rm BMO}}$. On each selected box, the fraction where
$|g_{\rm osc}|>2C_0k_{\rm lev}$ is at most $C\exp(-ck_{\rm lev}/\omega)$.
To obtain this exponential bound, repeatedly select descendants at
which the mean absolute deviation from the parent comparison mean first
exceeds $2\omega$. These descendants occupy at most half of the parent
volume. Consecutive comparison means differ by at most $2C_0\omega$. Outside the selected descendants, differentiation of dyadic means
bounds the remaining deviation by $2\omega$. Iteration gives the stated
bound, which is the dyadic John--Nirenberg estimate \cite{JN}.
Outside the original maximal boxes, $|g_{\rm osc}|\le k_{\rm lev}$ almost
everywhere.

We now integrate the distribution function of $|g_{\rm osc}|$.
For $0<k_{\rm lev}\le C\omega$, Chebyshev's inequality gives
\[
 |\{|g_{\rm osc}|>k_{\rm lev}\}|
       \le k_{\rm lev}^{-p_{\rm BMO}}\int_Q|g_{\rm osc}|^{p_{\rm BMO}}.
\]
The contribution of these lower levels to the $2p_{\rm BMO}$th moment is at most
\[
 2p_{\rm BMO}\int_0^{C\omega}k_{\rm lev}^{p_{\rm BMO}-1}\dd k_{\rm lev}\int_Q|g_{\rm osc}|^{p_{\rm BMO}}.
\]
For the higher levels, integrate the preceding exponential tail,
with the fixed change of level $k_{\rm lev}\mapsto2C_0k_{\rm lev}$. It gives the same bound
up to a constant, because
\[
 \int_{C\omega}^\infty k_{\rm lev}^{p_{\rm BMO}-1}e^{-ck_{\rm lev}/\omega}\dd k_{\rm lev}
       \le C_{p_{\rm BMO}}\omega^{p_{\rm BMO}}.
\]
Consequently
$\int_Q|g_{\rm osc}|^{2p_{\rm BMO}}\le C\omega^{p_{\rm BMO}}\int_Q|g_{\rm osc}|^{p_{\rm BMO}}$,
which is the asserted inequality after normalization. If $\omega=0$,
the function is constant almost everywhere and the assertion is
immediate.

Finally, let $m_{\rm osc}$ be the ordinary spatial mean and
$m_{{\rm osc},\phi}$ the smooth weighted mean. The bound for the weight
and the mean-oscillation hypothesis give
$|m_{\rm osc}-m_{{\rm osc},\phi}|\le C\omega$.
Jensen's inequality also gives
$|m_{\rm osc}-m_{{\rm osc},\phi}|
\le\nav{z_{\rm osc}-m_{{\rm osc},\phi}}{p_{\rm BMO}}{Q}$.
Multiplying these two bounds yields
\[
 |m_{\rm osc}-m_{{\rm osc},\phi}|^2
 \le C\omega\nav{z_{\rm osc}-m_{{\rm osc},\phi}}{p_{\rm BMO}}{Q}.
\]
Combine this with the unweighted result and the triangle inequality.
\end{proof}

\subsection{Oscillation estimates for scalar heat equations}
The two estimates below distinguish spatial and temporal oscillation.
This distinction is needed when one diffusion rate becomes large and
another becomes small.
\begin{lemma}\label{l:lin}
There is $0<\nu_0<1$, depending only on the fixed spatial geometry and
ellipticity bounds, with the following properties. Fix
$p_{\rm osc}>\max(n,2)/\nu_0$ and take $\vartheta>0$ sufficiently small. The
functionals $O,O_x,O_t$ are defined by \eqref{e:oscdef}, and each equation
below holds homogeneously in $Q_r$.
\begin{enumerate}
\item Suppose
$\partial_tz_h=\lambda_h(t)Lz_h$, where
$c\Lambda_h\le\lambda_h(t)\le C\Lambda_h$ and
$\Lambda_h\ge c_0>0$. Then
\[
 O_x(z_h,\vartheta r)
       \le C'\vartheta^{\nu_0-2/p_{\rm osc}}O_x(z_h,r),
\]
with a constant uniform as $\Lambda_h\to\infty$.
\item Suppose $\partial_tz_h=\mu_hLz_h$, where $\mu_h$ is constant and
$0<\mu_h\le C_0$. Then
\[
 O_t(z_h,\vartheta r)
       \le C'\vartheta^{\nu_0-n/p_{\rm osc}}O_t(z_h,r),
\]
with a constant uniform as $\mu_h\downarrow0$.
\item If the constant $\mu_h$ has fixed positive lower and upper bounds
and $\partial_tz_h=\mu_hLz_h$, then
\[
 O(z_h,\vartheta r)\le C'\vartheta^{\nu_0}O(z_h,r).
\]
\end{enumerate}
\end{lemma}
\begin{proof}\leavevmode\par
\paragraph{Step 1. The homogeneous remainders have local energy regularity.}
The remainders to which we apply this lemma are initially known only in
$L^{p_{\rm osc}}$. We first justify the use of scalar energy and H\"older estimates.
For the first equation, introduce heat time
\[
 \tau_h(t)=\int_{t_{\rm b}}^t\lambda_h(t_1)\dd t_1,
\]
where $t_{\rm b}$ is the bottom time of the box. Taking
$\lambda_h=\mu_h$ includes the constant-rate equations. In heat time
the distributional equation is
\[
 J\partial_{\tau_h}z_h
   =\partial_i(\mathsf B_h^{ij}\partial_jz_h),\qquad
 \mathsf B_h^{ij}=JG^{ij}.
\]
The matrix $\mathsf B_h$ is independent of time and Lipschitz in space.
Since $p_{\rm osc}>2$, the solution belongs locally to $L^2$.

Smooth $z_h$ in heat time on an inner cylinder and denote the result
by $z_h^\delta$. It satisfies the same equation, and
$g_h^\delta=J\partial_{\tau_h}z_h^\delta$ is locally in $L^2$.
For a spatial smoothing kernel $\rho_{\delta_{\rm sp}}$ of radius
$\delta_{\rm sp}>0$, set
$z_{h,\delta_{\rm sp}}=z_h^\delta*\rho_{\delta_{\rm sp}}$.
The convolution is only in space. On an inner box,
\[
 \begin{aligned}
 \partial_i(\mathsf B_h^{ij}\partial_jz_{h,\delta_{\rm sp}})
   &=g_h^\delta*\rho_{\delta_{\rm sp}}
                    -\partial_iR_{h,\delta_{\rm sp}}^i,\\
 R_{h,\delta_{\rm sp}}
   &=(\mathsf B_h\nabla z_h^\delta)*\rho_{\delta_{\rm sp}}
                       -\mathsf B_h\nabla z_{h,\delta_{\rm sp}}.
 \end{aligned}
\]
Integration by parts expresses this commutator as integrals against
$z_h^\delta(z)$ with kernels
\[
 [\mathsf B_h^{ij}(z)-\mathsf B_h^{ij}(y)]
       \partial_j\rho_{\delta_{\rm sp}}(y-z),\qquad
 -\partial_j\mathsf B_h^{ij}(z)\rho_{\delta_{\rm sp}}(y-z).
\]
Both operators have local $L^2$ bounds independent of
$\delta_{\rm sp}$ by the Lipschitz bound for $\mathsf B_h$ and
$\int|z||\nabla\rho_{\delta_{\rm sp}}(z)|\dd z\le C$.
Test the smoothed equation by
$\chi_{\rm cut}^2z_{h,\delta_{\rm sp}}$, with
$\chi_{\rm cut}$ supported inside the chart. Ellipticity and Young's
inequality bound $\|\chi_{\rm cut}\nabla z_{h,\delta_{\rm sp}}\|_2$
in space-time by the local $L^2$ norms of the smoothed solution, source,
and commutator. Letting $\delta_{\rm sp}\downarrow0$ gives
$z_h^\delta\in L^2_{\tau_h}H^1_y$ on inner boxes.

We may therefore test the homogeneous equation for $z_h^\delta$ by
the solution times a squared space-time cutoff. Integration in time
and absorption of the spatial cutoff term give, for nested interior
cylinders $Q'\subset Q$,
\[
 \iint_{Q'}|\nabla z_h^\delta|^2
       \le C_{Q',Q}\iint_Q|z_h^\delta|^2.
\]
This bound is independent of the time smoothing parameter $\delta$.
Passing to the limit establishes the required local energy regularity
of $z_h$.

\paragraph{Step 2. Fixed diffusion rates.}
On a natural heat cylinder, scalar interior boundedness and H\"older
estimates \cite{Moser,LSU} control differences of values on an inner
half cylinder. The bound is the normalized $L^{p_{\rm osc}}$ norm after subtraction
of a constant, multiplied by the $\nu_0$ power of the relative
parabolic distance. These estimates apply to the fixed comparable
volume densities in $J\partial_tz_h=\partial_i(JG^{ij}\partial_jz_h)$.
If $\mu_h$ stays between fixed positive constants, a fixed change of
box sizes proves part 3.

\paragraph{Step 3. Spatial oscillation for a large diffusion rate.}
Work in heat time $\tau_h$ and define the smooth spatial mean and its
deviation by
\[
 m_h^x(\tau_h)=\int_{D_r}z_h\varphi_rJ\dd y,
 \qquad e_h^x(\tau_h)=\nav{z_h-m_h^x(\tau_h)}{p_{\rm osc}}{D_r}.
\]
Move $L$ onto the weight in the equation for the mean. Since the
integral of $L\varphi_r$ is zero, this gives
$|(m_h^x)'|\le Cr^{-2}e_h^x$.
On a moving backward heat-time interval $I'$ of length $a_hr^2$,
subtract the single constant $\av{m_h^x}{I'}$. Integrating the
derivative bound gives
\[
 \nav{z_h-\av{m_h^x}{I'}}{p_{\rm osc}}{D_r\times I'}
       \le C_{a_h}\bigl(\av{(e_h^x)^{p_{\rm osc}}}{I'}\bigr)^{1/p_{\rm osc}}.
\]
Choose the fixed number $a_h>0$ small enough that these backward
intervals fit below every time in the smaller box. This uses the
lower bound $\lambda_h\ge cc_0$. Natural cylinders with spatial
radius comparable to $\sqrt{a_h}\,r$ then fit there. At their top
times, the spatial oscillation on $D_{\vartheta r}$ is at most
$C\vartheta^{\nu_0}(\av{(e_h^x)^{p_{\rm osc}}}{I'})^{1/p_{\rm osc}}$.

Integrate the $p_{\rm osc}$th power over the shorter time interval of the
smaller box. By Fubini, integrating the moving average of
$(e_h^x)^{p_{\rm osc}}$ costs at most its integral over the larger interval.
Returning from heat time to physical time uses only the bounded
ratio $\sup\lambda_h/\inf\lambda_h$. Normalization by the shorter
time interval introduces $\vartheta^{-2/p_{\rm osc}}$ in the norm. This proves
part 1, with no factor growing with $\Lambda_h$.

\paragraph{Step 4. Temporal oscillation for a small diffusion rate.}
Scale to $r=1$ and top time zero. We shall subtract a function of
space, which does not affect temporal oscillation. Put
\[
 m_h^t(y)=\av{z_h(y,\cdot)}{(-1,0)},\qquad
 \widetilde z_h(y,t)=\int\zeta_h(t_1)z_h(y,t-t_1)\dd t_1,
\]
where $\zeta_h$ is smooth, has integral one, and is supported in
$(1/16,1/8)$. On $-1/2<t\le0$,
\[
 \begin{aligned}
 \sup_t\|\partial_t\widetilde z_h(t)\|_{L^{p_{\rm osc}}(D_1)}
       &\le C\|z_h-m_h^t\|_{L^{p_{\rm osc}}(Q_1)},\\
 \|z_h-\widetilde z_h\|_{L^{p_{\rm osc}}(D_1\times(-1/2,0))}
       &\le C\|z_h-m_h^t\|_{L^{p_{\rm osc}}(Q_1)}.
 \end{aligned}
\]
The first estimate uses $\int\zeta_h'=0$ and H\"older's inequality
in time. For the second, subtract $m_h^t$ in both terms of the
difference. Because $L$ and $\mu_h$ are independent of time,
$z_h-\widetilde z_h$ satisfies the same homogeneous equation on this
strip.

Cover $D_{1/2}$ by cubes of radius $\kappa_h\sqrt{\mu_h}$, with
uniformly bounded overlap and doubled cubes inside $D_1$.
Choose $\kappa_h>0$ small in terms of $C_0$.
Their natural time depths are comparable to $\kappa_h^2$ and are
independent of $\mu_h$. For $t,t'\in[-\vartheta^2,0]$, the scalar
estimate at a common spatial point bounds the temporal difference
of $z_h-\widetilde z_h$ by $C\vartheta^{\nu_0}$ times its
normalized $L^{p_{\rm osc}}$ norm on the larger natural cylinder.

Integrate the $p_{\rm osc}$th power in space on each small cube. Its volume
cancels the spatial normalization, while the time normalization is
fixed. Summation over the cover bounds the spatial $L^{p_{\rm osc}}(D_{1/2})$
norm of the temporal difference by
$C\vartheta^{\nu_0}\|z_h-m_h^t\|_{L^{p_{\rm osc}}(Q_1)}$.
For $\widetilde z_h$, the derivative estimate gives the smaller bound
$C\vartheta^2\|z_h-m_h^t\|_{L^{p_{\rm osc}}(Q_1)}$.
Restrict to $D_\vartheta$ and normalize its spatial measure. This
costs $\vartheta^{-n/p_{\rm osc}}$. Finally, average over the two times and
apply Jensen's inequality. The result is part 2.
\end{proof}

\subsection{Particular solutions for three kinds of source terms}
We record the local inhomogeneous estimates used in
Sections~\ref{s:purepoint} and~\ref{s:positivepeak}. We write $F_h$ for a scalar source and reserve $F$ for the reaction vector.

\paragraph{A spatial Laplacian as source.}
Suppose
$(\partial_t-\lambda_h(t)L)z_h=LF_h$ and
$c\Lambda_h\le\lambda_h(t)\le C\Lambda_h$.
For the fixed exponent $p_{\rm osc}$, and in fact for every finite exponent
strictly between one and infinity, there is a particular solution on $Q_r$ with
\begin{equation}
 \nav{z_h}{p_{\rm osc}}{Q_r}
       \le C\nav{F_h/\lambda_h}{p_{\rm osc}}{Q_r}
       \le C'\Lambda_h^{-1}\nav{F_h}{p_{\rm osc}}{Q_r}.
                                                        \label{e:forcing}
\end{equation}
To construct it, extend $F_h$ by zero in space and time, and work
on the doubled domain to avoid an artificial chart boundary. The
global operator agrees with $L$ inside the chart. In heat time the
particular solution is
\[
 L(\partial_{\tau_h}-L)^{-1}(F_h/\lambda_h),
\]
where the inverse selects the solution vanishing before the bottom time.
The precise maximal-regularity result is \cite[Theorem 1]{Lam}. Its elliptic
realization is also described in \cite[Theorem 3.8 and its proof]{Arendt}.
For $1<p<\infty$, analyticity on $L^2$ and consistent contraction semigroups
on the full $L^q$ scale give, for the causal solution
$w_\tau-Lw=G$, the bound
\[
 \|Lw\|_{L^p(\mathbb R;L^p)}\le C_p\|G\|_{L^p(\mathbb R;L^p)}.
\]
The constant Neumann mode vanishes under $L$. Take $p=p_{\rm osc}$ and
$G=F_h/\lambda_h$.

To verify this estimate on the double, split the extended source
into its even and odd parts. They correspond to the Neumann and
Dirichlet heat semigroups on the original smooth domain. These
semigroups preserve nonnegativity and are contractive on all
Lebesgue spaces. By the spectral theorem they are self-adjoint and analytic
on $L^2$. The maximal estimate therefore applies to both parts.
Adding them gives the particular solution on the double, also
when the source box meets the reflecting interface. Zero extension
gives a bound independent of the length of the time interval.
Returning to $t$ and restricting to the box gives
\[
 \iint_{Q_r}|z_h|^p\lambda_h(t)
 \le C_p\iint_{Q_r}|F_h/\lambda_h|^p\lambda_h(t).
\]
Divide by $\inf\lambda_h$ and the volume of $Q_r$. Only the ratio
$\sup\lambda_h/\inf\lambda_h$ enters the constant in \eqref{e:forcing}.

\paragraph{A source without derivatives.}
For $(\partial_t-\lambda_h(t)L)z_h=F_h$, contraction and integration
in time give a normalized bound
$Cr^2\nav{F_h}{p_{\rm osc}}{Q_r}$. The same estimate also holds in the
$L^\infty$ norm.
For the sharper bound used with the derivatives $l_\pm'$ of the
eigenvector rows in \secname{s:purepoint}, solve, at each time,
\[
 L\psi_h=F_h\quad\hbox{in }D_r,\qquad
 \psi_h=0\quad\hbox{on }\partial D_r.
\]
Testing by $|\psi_h|^{p_{\rm osc}-2}\psi_h$, applying Poincar\'e's inequality
to $|\psi_h|^{p_{\rm osc}/2}$, and then using H\"older's inequality yields
\[
 \|\psi_h\|_{p_{\rm osc}}^{p_{\rm osc}}
 \le Cr^2\int|\psi_h|^{p_{\rm osc}-2}|\nabla\psi_h|^2
 \le C_{p_{\rm osc}}r^2\|F_h\|_{p_{\rm osc}}\|\psi_h\|_{p_{\rm osc}}^{p_{\rm osc}-1}.
\]
After zero extension of $\psi_h$, the identity $L\psi_h=F_h$
still holds in the open box. We may apply \eqref{e:forcing}
there with source potential $\psi_h$. Boundary distributions
created by zero extension do not affect the equation tested
strictly inside the box.

\paragraph{A time derivative as source.}
For a constant $\mu_h>0$, the causal inverse satisfies the
distributional identity
\begin{equation}
 (\partial_t-\mu_hL)^{-1}\partial_tF_h
       =F_h+\mu_hL(\partial_t-\mu_hL)^{-1}F_h.
                                                        \label{e:timeforcing}
\end{equation}
Before extending $F_h$ by zero, subtract its time mean
$\av{F_h}{I_r}(y)$. Its time derivative is unchanged inside the
box. The term with $\mu_hL$ on the right of
\eqref{e:timeforcing} is bounded in $L^{p_{\rm osc}}$ uniformly in $\mu_h$
by the same maximal estimate after time scaling. We therefore
obtain a particular solution with normalized norm at most
$CO_t(F_h,r)$, even as $\mu_h\downarrow0$.
Zero extension in time can introduce endpoint impulses in the
distributional construction. These impulses vanish when we test the
equation inside the open box.

\section{Constancy of a bounded frozen ancient solution}\label{ap:ancient}
\begin{lemma}\label{l:frozen}
Let $b_{\rm fr}=b_{\rm fr}(y)$ be bounded and measurable on
$\R^n$, and define
\[
 \mathcal A_{\rm fr}(y,z)=\sqrt{b_{\rm fr}(y)^2+4z}
       \qquad(z\ge0).
\]
Suppose $Q_{\rm fr}\ge0$ is bounded on
$\R^n\times(-\infty,0)$, has
$\nabla Q_{\rm fr}\in L^2_{\rm loc}$, and satisfies
\[
 \partial_\tau\mathcal A_{\rm fr}(y,Q_{\rm fr})
       =2\Delta Q_{\rm fr}
\]
in distributions. Then $Q_{\rm fr}$ is constant almost
everywhere in both space and time.

In \secname{s:pureslow}, $b_{\rm fr}$ is the density difference at
a fixed slow time and $Q_{\rm fr}$ is the limiting product. In
\secname{s:positivepeak}, $b_{\rm fr}=0$ and $4Q_{\rm fr}$ is the
square of the limiting total density.
\end{lemma}
\begin{proof}
Write $q=Q_{\rm fr}$ and $m_*=\operatorname*{ess\,sup}q$ on the entire
ancient cylinder. Assume $m_*>0$, since otherwise the claim is immediate.
We show that if $q$ ever falls strictly below $m_*$ on a set of positive
measure, then it stays uniformly below $m_*$ on arbitrarily large cylinders.
Set
\[
 H(y,s)=\tfrac12\mathcal A_{\rm fr}(y,s),\qquad v=m_*-q,\qquad
 B(y,s)=H(y,m_*)-H(y,m_*-s)
\]
for $0\le s\le m_*$. The pairs $(z,D)=(q,H)$ and $(v,B)$ both solve
$\partial_\tau D(y,z)=\Delta z$. Uniformly in $y$, we have
\[
 \begin{gathered}
 c\le H_s(y,s)\le(2\sqrt{s})^{-1}\quad(0<s\le m_*),\\
 c s\le B(y,s)\le Cs\quad(0\le s\le m_*),\qquad
 c\le B_s(y,s)\le C\quad(0\le s\le m_*/2).
 \end{gathered}
\]
Here the bounds on $B$ follow by rationalizing the difference of square
roots. The constants may depend on $m_*$, $\|b_{\rm fr}\|_\infty$ and $n$.

\paragraph{A lower level estimate.}
Let $B_R$ be the ball of radius $R$ about the origin and
$\mathcal Q_R=B_R\times(-R^2,0)$. Fix $0<k'<k<m_*$, with $k\le m_*/2$ if $z=v$.
For some $0<\sigma<1$ independent of $R$ we claim that
\begin{equation}
 |\{z<k\}\cap\mathcal Q_R|\le\sigma |\mathcal Q_R|
 \quad\Longrightarrow\quad
 z\ge k'\quad\text{a.e. in }\mathcal Q_{R/2}.
 \label{e:frozenlevel}
\end{equation}
For $q$ the number $\sigma$ may depend on both levels. For $v$ it is
independent of $k$ for $k\le m_*/2$ and $k'=k/2$.

We give the energy argument, which requires no spatial derivative of
$b_{\rm fr}$. For nondecreasing Lipschitz $g$ on $[0,m_*]$ let
$G(y,z)=\int_{s_0}^z g(s)D_s(y,s)\dd s$ with a fixed base point $s_0$.
For a smooth cutoff $\chi$ compactly supported in space, testing gives
\begin{align*}
 \frac{\dd}{\dd\tau}\int\chi^2G(y,z)
  +\int\chi^2g'(z)|\nabla z|^2
 &\le 2\int\chi\chi_\tau G(y,z)
       -2\int\chi g(z)\nabla z\cdot\nabla\chi .
\end{align*}
Indeed, for each $y$ the function $G$ is convex as a function of $D$,
with derivative $g(z)$. Hence, writing $z^-=z(y,\tau-h)$,
\[
 G(y,z)-G(y,z^-)\le g(z)\,[D(y,z)-D(y,z^-)].
\]
Average the equation over $(\tau-h,\tau)$ and test with
$\chi^2g(z(\tau))$. This inequality bounds the time term from below
by the backward difference quotient of $G$ times $\chi^2$. The averaged
gradients converge in local $L^2$ as $h\downarrow0$, proving the energy
inequality in time distributions. No spatial derivative of $D$ is used.
We first stop at Lebesgue times below zero and then approach the top.

Use $g(s)=-(l-s)_+$, $s_0=l$, with $k'\le l\le k$.
Then $G$ is comparable to $(l-z)_+^2$. Indeed, for $z<l$,
\[
 G(y,z)=(l-z)^2\int_0^1(1-t)D_s(y,z+(l-z)t)\dd t.
\]
For $H$ the upper bound uses $z+(l-z)t\ge k't$, and for $B$ both bounds
are independent of the levels. Parabolic rescaling to $R=1$ replaces
$D(y,s)$ by $D(Ry,s)$ with the same bounds. For $i\ge0$ put
\[
 r_i=(1+2^{-i})/2,\qquad l_i=k'+(k-k')2^{-i},\qquad
 A_i=\{z<l_i\}\cap\mathcal Q_{r_i}.
\]
Choose $0\le\chi_i\le1$ supported in $\mathcal Q_{r_i}$ up to the
top time and equal to one on $\mathcal Q_{r_{i+1}}$, with
$|\nabla\chi_i|^2+|\partial_\tau\chi_i|\le C4^i$. Absorbing the mixed term
in the energy inequality with $l=l_i$ gives, for $w_i=\chi_i(l_i-z)_+$,
\[
 \operatorname*{ess\,sup}_\tau\int w_i^2
       +\iint |\nabla w_i|^2\le C4^i k^2|A_i|.
\]
The parabolic Sobolev inequality with $p=2+4/n$ and the bound
$w_i\ge (k-k')2^{-i-1}$ on $A_{i+1}$ give
\[
 [(k-k')2^{-i-1}]^p|A_{i+1}|\le\iint w_i^p
                 \le C(4^i k^2|A_i|)^{1+2/n}.
\]
Thus $|A_{i+1}|\le K L^i|A_i|^{1+\beta}$ with $\beta=2/n$ and $K,L>1$.
If $|A_0|\le K^{-1/\beta}L^{-1/\beta^2}$, induction gives
$|A_i|\le K^{-1/\beta}L^{-1/\beta^2-i/\beta}$. This proves
\eqref{e:frozenlevel} with the asserted dependence on the levels.

\paragraph{Persistence of a deficit.}
Suppose $q$ is nonconstant. Fix $0<k'<k<m_*$ with $\{q<k'\}$ of
positive measure in some $\mathcal Q_{R_0}$. For every $R>2R_0$,
\eqref{e:frozenlevel} applied to $q$ gives
$|\{v>m_*-k\}\cap\mathcal Q_R|>\sigma |\mathcal Q_R|$.
With $a=\sigma/2\in(0,1)$, there is a Lebesgue time
$\tau_*\in(-R^2,-aR^2)$ at which $v>m_*-k$ on at least a fraction $a$ of $B_R$.

Take $\phi_R(y)=\phi(y/R)$, where $\phi(y)=\exp(-1/(4-|y|^2))$
on $B_2$ and zero outside. Then $\phi$ is positive on $\overline B_1$ and
$\Delta\phi\ge-C\phi$, since $\Delta\phi/\phi$ tends to $+\infty$ at the
boundary from inside. The function $I_R(\tau)=\int B(y,v)\phi_R$ has a
Lipschitz representative, and the equation for $v$ gives
\[
 I_R'=\int v\Delta\phi_R\ge-CR^{-2}I_R,\qquad
 I_R(\tau_*)\ge c_1 R^n.
\]
Thus $I_R\ge c_2 R^n$ on $(-aR^2,0)$. Since $B(y,v)\le Cv$ and
$v\le m_*$, there are $\delta,\eta>0$ independent of $R$ such that
$|\{v(\cdot,\tau)\ge\delta\}\cap B_{2R}|\ge\eta |B_{2R}|$
for almost every such time.

\paragraph{A uniform gap below the supremum.}
Take $0<\xi<\min(1,m_*/2,\delta/2)$ and use $g(s)=-1/(s+\xi)$,
$s_0=0$ in the energy inequality for $v$. Splitting the primitive
at $m_*/2$ gives $|G(y,v)|\le C(1+|\log\xi|)$, using the bound for $B_s$
below $m_*/2$ and boundedness of $B$ above it. A spatial cutoff on $B_{3R}$
equal to one on $B_{2R}$ with gradient bounded by $C/R$, followed by
Young's inequality and $g^2=g'$, gives
\[
 \int_{-aR^2}^0\int_{B_{2R}}|\nabla\log(v+\xi)|^2
                 \le C R^n(1+|\log\xi|).
\]
On almost every time slice, $[\log((\delta+\xi)/(v+\xi))]_+$ vanishes
on a fraction at least $\eta$ of $B_{2R}$. Its squared $L^2$ norm is
therefore bounded by $C_\eta R^2$ times the squared norm of its gradient
by Poincar\'e's inequality. Integrating in time and restricting to
$\mathcal Q_{\sqrt a R}$ gives
\[
 \frac{|\{v<\xi\}\cap\mathcal Q_{\sqrt a R}|}{|\mathcal Q_{\sqrt a R}|}
 \le \frac{C(1+|\log\xi|)}{\log^2((\delta+\xi)/(2\xi))}\longrightarrow0
 \qquad(\xi\downarrow0),
\]
uniformly in $R$. Fix $\xi$ small enough for \eqref{e:frozenlevel}
with $z=v$, $k=\xi$, $k'=\xi/2$. We obtain $v\ge\xi/2$ on
$\mathcal Q_{\sqrt a R/2}$ for all sufficiently large $R$.
Letting $R\to\infty$ contradicts the definition of $m_*$.
\end{proof}

\section*{AI use disclosure}
\addcontentsline{toc}{section}{AI use disclosure}
This paper was generated by AI with little human input.

\par\medskip
\phantomsection

\end{document}